\documentclass[11pt]{amsart}

\usepackage{amsfonts}
\usepackage{amssymb}
\usepackage{amsmath}
\usepackage{amsbsy,mathrsfs}
\usepackage{dsfont}
\usepackage{booktabs}
\usepackage[colorlinks=true,linkcolor=blue,citecolor=blue,urlcolor=blue]{hyperref}
\newtheorem{theorem}{Theorem}[section]
\newtheorem{proposition}[theorem]{Proposition}
\newtheorem{lemma}[theorem]{Lemma}

\newtheorem{introtheorem}{Theorem}

\theoremstyle{definition}
\newtheorem{definition}[theorem]{Definition}
\newtheorem{remark}[theorem]{Remark}

\newcommand{\Hom}{\operatorname{Hom}}
\newcommand{\supp}{\operatorname{supp}}
\newcommand{\Sh}{\operatorname{Sh}}
\newcommand{\ord}{\operatorname{ord}}
\newcommand{\gr}{\operatorname{gr}}
\newcommand{\ad}{\operatorname{ad}}
\newcommand{\sVec}{\operatorname{sVec}}
\newcommand{\End}{\operatorname{End}}
\newcommand{\I}{\mathbb{I}}
\newcommand{\K}{\mathbf{k}}
\newcommand{\N}{\mathds{N}}
\newcommand{\G}{\mathrm{G}}
\newcommand{\R}{\mathcal{R}}
\newcommand{\B}{\mathcal{B}}
\newcommand{\J}{\mathcal{J}}
\newcommand{\Pp}{\mathcal{P}}
\newcommand{\YD}[1]{{}^{#1}_{#1}\mathcal{YD}}
\newcommand{\id}{\operatorname{id}}
\newcommand{\co}{\operatorname{co}}
\newcommand{\eps}{\varepsilon}

\title[The Andruskiewitsch--Schneider conjecture]{On the Andruskiewitsch--Schneider conjecture}

\author{Rongchuan Xiong}
\date{\today}

\begin{document}
	\begin{abstract}
		We propose a proof of the Andruskiewitsch--Schneider conjecture that every finite-dimensional pointed Hopf algebra over an algebraically closed field of characteristic zero is generated by its group-like and skew-primitive elements. By graded duality, the problem reduces to showing that every finite-dimensional pre-Nichols algebra over a finite group is a Nichols algebra. We reduce a hypothetical counterexample to a pre-Nichols algebra of a simple Yetter--Drinfeld module with a one-dimensional space of primitive elements of degree greater than one, which is excluded by combining perverse sheaves, Hodge theory, quantum shuffle algebras and braided Hopf algebra structures on Ore extensions.
	\end{abstract}
	\maketitle
	\enlargethispage{2pt}

	\section{Introduction}
	
	Andruskiewitsch and Schneider conjectured that every
	finite-dimensional pointed Hopf algebra $H$ over an algebraically
	closed field $\K$ of characteristic zero is generated by the
	group-like and skew-primitive elements \cite[Conjecture~5.7]{AS},
	or equivalently, by the first term $H_1$ of the coradical
	filtration \cite{TaftWilson}. Via the lifting method of Andruskiewitsch
	and Schneider, an affirmative answer to this
	conjecture would reduce the classification of finite-dimensional
	pointed Hopf algebras to the classification of finite-dimensional
	Nichols algebras over finite groups and liftings of their
	bosonizations \cite{AS98,AS}.
	
	Let $G=\G(H)$ be the group of group-like elements of $H$ and let
	$\gr H$ be the graded Hopf algebra associated with the coradical
	filtration of $H$. Write $\K[G]$ for the group algebra. The canonical
	projection $\gr H\to H_0=\K[G]$ is a Hopf algebra map with
	section $H_0\hookrightarrow\gr H$.
	By Radford's biproduct theorem, $\gr H\simeq\R\sharp\K[G]$,
	where $\R=\bigoplus_{n\ge0}\R_n$ is a strictly graded Hopf algebra in the category $\YD{G}$ of
	Yetter--Drinfeld modules over $\K[G]$, called the diagram of $H$. The braided vector space $W:=\R_1$ is called
	the infinitesimal braiding of $H$ \cite{AS}. The subalgebra
	of $\R$ generated by $W$ is the Nichols algebra $\B(W)$
	\cite{Nichols,AS}.
	
	The Andruskiewitsch--Schneider conjecture (AS conjecture)
	is equivalent to the assertion that every
	finite-dimensional post-Nichols algebra over a finite group
	is a Nichols algebra \cite[Conjecture~2.7]{AS}.
	Indeed, $\R$ is a post-Nichols algebra
	of $W$, i.e., $\R_0=\K$ and $\Pp(\R)=\R_1=W$, where $\Pp(\R)$
	denotes the space of primitive elements. Any finite-dimensional post-Nichols algebra of
	$W$ occurs as the diagram of its bosonization. By graded
	left duality, $\R^\vee$ is a pre-Nichols algebra of $W^\vee$,
	and the inclusion $\B(W)\hookrightarrow\R$ is dual to the
	canonical projection $\R^\vee\twoheadrightarrow\B(W^\vee)$
	\cite{AAH}.
	
	Let $G$ be a finite group and $V\in\YD{G}$ with
	$\dim\B(V)<\infty$. Write $\B(V)=T(V)/\J(V)$, where $T(V)$ is the
	braided tensor Hopf algebra of $V$. Recall that
	a pre-Nichols algebra of $V$ is a quotient $R=T(V)/I$ by
	a homogeneous braided Hopf ideal $I\subseteq\J(V)$
	\cite{Masuoka}. Then the question is
	which of the defining relations of $\B(V)$ necessarily
	hold in every finite-dimensional pre-Nichols algebra of $V$.
	
	\begin{introtheorem}\label{thm:as-generation}
		Let $\K$ be an algebraically closed field of characteristic zero.
		\begin{enumerate}
			\item[(i)] Let $G$ be a finite group and $V\in\YD{G}$. Every
			finite-dimensional pre-Nichols algebra of $V$ is $\B(V)$.
			\item[(ii)] Every finite-dimensional pointed Hopf algebra over
			$\K$ is generated by the group-like and skew-primitive elements.
		\end{enumerate}
	\end{introtheorem}
	
	If $V$ is of diagonal type, Angiono \cite{Ang} proved that all the
	defining relations of $\B(V)$ hold in $R$ whenever
	$\dim R<\infty$. The proof uses the presentation of Nichols algebras of
	diagonal type with finite root system, Kharchenko's PBW
	theorem \cite{Kharchenko} and the classification
	of arithmetic root systems \cite{HeckARS}. As a consequence,
	the AS conjecture holds for finite abelian groups
	\cite{Ang}. Previously, Andruskiewitsch and
	Schneider \cite{ASclass} had classified finite-dimensional
	pointed Hopf algebras over $\mathbb C$ with abelian group
	of group-like elements of order relatively prime to
	$2,3,5$ and $7$.
	
	For nonabelian groups, the description of braidings in
	terms of racks and cocycles is due to Andruskiewitsch and
	Gra\~na \cite{AG}. Heckenberger, Lochmann and Vendramin
	\cite{HLV} studied Nichols algebras with many cubic relations
	by means of the Hurwitz action on triples. In the classification
	of finite-dimensional pointed Hopf algebras over $\mathbb S_4$,
	Garc\'ia and Garc\'ia Iglesias \cite{GGI} proved
	that $\R=\B(W)$ whenever $W$ arises from a principal
	Yetter--Drinfeld realization of a rack with cocycle,
	$\dim\B(W)<\infty$ and $\B(W^\vee)$ is quadratic.
	Garc\'ia Iglesias and Vay \cite{GV} studied pointed and
	copointed Hopf algebras whose Nichols algebras are associated with
	affine racks and constant cocycles.
	
	Andruskiewitsch, Heckenberger and Vendramin \cite{AHV} classified
	the Yetter--Drinfeld modules with finite-dimensional Nichols
	algebra whose support is a conjugacy class generating a finite
	noncyclic solvable group. They also proved that finite-dimensional
	Nichols algebras in the category of Yetter--Drinfeld modules over a group
	of odd order are of diagonal type and settled the AS conjecture
	for pointed Hopf algebras of odd dimension.
	
	Heckenberger and Schneider \cite{HSroots} developed the theory
	of root systems and Weyl groupoids for Nichols algebras of
	semisimple Yetter--Drinfeld modules. Among braid-indecomposable
	tuples of simple Yetter--Drinfeld modules over a nonabelian
	group generated by their supports, Heckenberger and Vendramin
	classified the pairs with finite root system \cite{HVtwo} and
	the tuples of rank at least three with finite-dimensional
	Nichols algebra \cite{HV}. Angiono, Lentner and Sanmarco
	\cite{ALS} showed that the braidings in five families of
	standard type can be reduced to diagonal type by cocycle
	twists. For these infinitesimal braidings, they proved the
	AS conjecture and classified the liftings.
	
	Let $R$ be a finite-dimensional pre-Nichols algebra of $V$,
	$B=\B(V)$ and $\pi:R\twoheadrightarrow B$ the canonical projection.
	Set $K=\langle\supp V\rangle$, where $\supp V$ is the set of
	group degrees of the nonzero homogeneous components of $V$.
	If $R\ne B$, the nonzero homogeneous elements of least degree
	in $\ker\pi$ are primitive \cite[Lemma~3.2]{Ang}.
	Write $\Pp(R)_d$ for the space of primitive elements of degree $d$.
	Suppose that $V$ is braid-indecomposable in $\YD{K}$ and
	let $X\subseteq\Pp(R)_d$ be simple with $d\ge2$.
	Since $V\oplus X\subseteq\Pp(R)$, the Nichols algebra of
	$V\oplus X$ is finite-dimensional. If $X$ did not centralize
	$V$ in the sense of Definition~\ref{def:transparent}, then $V\oplus X$ would be braid-indecomposable.
	Proposition~\ref{pro:transparent} rules out this possibility
	using the classification results in \cite{AHV,HVtwo,HV,ALS}.
	By Lemma~\ref{lem:lines}, $X$ is one-dimensional and
	$c_{X,X}=-\id_{X\otimes X}$, where $c$ denotes the braiding.
	
	Suppose that $R$ is a counterexample to Theorem~\ref{thm:as-generation}(i),
	so $R\ne B$. Write $V=\bigoplus_\alpha V_\alpha$ as a sum of
	braid-indecomposable components in $\YD{K}$.
	Set $K_\alpha=\langle\supp V_\alpha\rangle$ and
	$R_\alpha=\langle V_\alpha\rangle_R$.
	By Lemmas~\ref{lem:Nichols-block-factorization} and
	\ref{lem:block-factorization},
	\[
	\prod_\alpha\dim\B(V_\alpha)=\dim B<\dim R\le\prod_\alpha\dim R_\alpha.
	\]
	Thus $R_\alpha\ne\B(V_\alpha)$ for some $\alpha$.
	Replacing $(V,R,K)$ by $(V_\alpha,R_\alpha,K_\alpha)$ reduces
	the problem to the case of a braid-indecomposable $V$ in $\YD{K}$.
	By Lemma~\ref{lem:multigraded}, $R$ can be chosen multigraded with
	\[
	\ker\pi=zR,\qquad \Pp(R)=V\oplus\K z,\qquad H_R(t)=(1+t^d)H_B(t),
	\]
	where $d=\deg z\ge3$ and $U=\K z$ is odd and centralizes $V$.
	Suppose that $V$ has more than one simple summand.
	By the classification results in \cite{AHV,HV,ALS} and the diagonal
	and rank-two cases, $R$ and $B$ admit all reflections.
	The algebras obtained from $R$ and $B$ by the same sequence of
	reflections have the same Cartan integers and the same top degrees
	at each vertex. By \cite[Proposition~2.3.17]{Wolf}, the multigraded
	supports of $R$ and $B$ have the same convex hull.
	Hence $\deg H_R(t)=\deg H_B(t)$, whereas
	$H_R(t)=(1+t^d)H_B(t)$ yields $\deg H_R(t)=d+\deg H_B(t)$.
	Thus $V$ is simple.
	
	It remains to exclude the additional primitive element $z$ when $V$
	is simple. After embedding a finitely generated field of definition into the complex 
	numbers, the construction
	of Kapranov and Schechtman \cite{KS,PROB} turns $z$ into a nonsplit
	extension $e$ of perverse sheaves in degree $d$. Normal slices
	relate this extension to the extension in degree $d+1$. Using the
	Hodge decomposition at the origin and conjugate Verdier duality, we
	construct an extension $h$ in the opposite direction which is
	compatible with the same description of normal slice. The Yoneda
	product of $e$ and $h$ vanishes on the original configuration
	space. After twisting by $\mathcal O(1)$ over $T=\mathbb P^1$, the
	self-intersection formula and the Hodge--Riemann bilinear relations
	show that the product is nonzero.
	
	The quantum shuffle algebra realizes $h$ by an element $y$ outside
	$B$. Compatibility between degrees $d$ and $d+1$ implies that
	$[y,-]_c$ restricts to a skew derivation $\delta_y$ of $B$. We
	construct a skew derivation $D$ of $R$ satisfying
	$\pi D=\delta_y\pi$ and use $D$ to define a braided Hopf algebra
	structure on an Ore extension $H$ of $R$. A general formula
	identifies full rotation with the square of the braided antipode.
	Since $S_H^2$ is the identity on $H_d[U]$, the factorization of $h$
	induced by $H$ extends over $T$. Composition with the map in $e$
	then forces the Yoneda product to vanish. The contradiction rules
	out $z$, and hence $R=B$.

	\section{Preliminaries}\label{sec:preliminaries}
	\subsection*{Conventions}
	
	Throughout, $\K$ is an algebraically closed field of characteristic zero and $\K^\times=\K-\{0\}$. We set $\N=\{0,1,\ldots\}$.
	For a group $G$, we write $\K[G]$ for its group algebra, $\widehat G=\Hom(G,\K^\times)$ for its character group, and $Z(G)$ for its center; the order of $g\in G$ is denoted $|g|$ or $\ord(g)$.
	For integers $i\le j$, set $\I_{i,j}=\{i,i+1,\ldots,j\}$.
	
	Let $\{C_n\}_{n\ge0}$ be the coradical filtration of a coalgebra $C$, and let $\G(C)$ be its set of group-like elements. Recall that $C$ is pointed if $C_0=\bigoplus_{g\in\G(C)}\K g$ \cite[\S1.7]{AS}. For $g,h\in\G(C)$, set
	\[
	\Pp_{g,h}(C)=\{x\in C\mid \Delta(x)=g\otimes x+x\otimes h\},
	\]
	whose elements are called $(g,h)$-skew-primitive. If $C$ is a bialgebra or a braided bialgebra, write $\Pp(C)=\Pp_{1,1}(C)$ for the space of primitive elements.
	
	\subsection{Yetter--Drinfeld modules over a group}
	
	Let $G$ be a group. A left $\K[G]$-comodule $V$ is a $G$-graded vector space, with $V_g=\{v\in V\mid\delta(v)=g\otimes v\}$. For a left $\K[G]$-module $V$ and $\chi\in\widehat G$, set
	$V^\chi=\{v\in V\mid h\cdot v=\chi(h)v\text{ for all }h\in G\}$.
	\begin{definition}[{\cite[Definition~1.2 and Remark~1.4]{AS}}]\label{def:YD}
		A left-left Yetter--Drinfeld module over $\K[G]$ is a $G$-graded vector space $V=\bigoplus_{g\in G}V_g$ with a left $\K[G]$-module structure such that $h\cdot V_g\subseteq V_{hgh^{-1}}$ for all $g,h\in G$.
	\end{definition}
	
	We write $\YD{G}$ for the category of these modules, with $G$-graded and $G$-linear morphisms. The support of $V$ is $\supp V=\{g\in G\mid V_g\ne0\}$. We write $K=\langle\supp V\rangle$ for the subgroup of $G$ generated by $\supp V$.
	\begin{proposition}[{\cite{Yetter} and \cite[Definition~1.2 and Remark~1.4]{AS}}]
		The category $\YD{G}$ is braided monoidal, with braiding
		\begin{equation}\label{equbraidingYDcat}
			c_{V,W}(v\otimes w)=g\cdot w\otimes v,\qquad v\in V_g,\ w\in W.
		\end{equation}
		The full subcategory of finite-dimensional objects is rigid. In particular, $(V,c_{V,V})$ is a braided vector space for $V\in\YD{G}$.
	\end{proposition}
	
	\begin{remark}\label{rem:YD-semisimple}
		A YD-pair over $G$ is a pair $(g,\chi)\in Z(G)\times\widehat G$, which determines a one-dimensional object $\K_g^\chi=\K v$ in $\YD{G}$ by $\delta(v)=g\otimes v$ and $h\cdot v=\chi(h)v$ for $h\in G$. We say that $\K_g^\chi=\K v$ has type $(g,\chi)$. Every one-dimensional object arises in this way, and $c(v\otimes v)=\chi(g)v\otimes v$. For $V\in\YD{G}$ we write $V_g^\chi=V_g\cap V^\chi$ for its isotypic space of type $(g,\chi)$, see e.g. \cite[\S2.1]{AAGMV} for more details.
	\end{remark}
	
	\begin{remark}
		A one-dimensional object $L$ of $\YD{G}$ is odd if $c_{L,L}=-\id_{L\otimes L}$, as for the one-dimensional purely odd object of $\sVec$ \cite[Example~8.2.2]{EGNO}. A braided vector space $(V,c)$ is of diagonal type if there are a basis $x_1,\ldots,x_n$ of $V$ and $q_{ij}\in\K^\times$ such that $c(x_i\otimes x_j)=q_{ij}x_j\otimes x_i$.  The matrix $\mathbf{q} = (q_{ij})_{i,j\in \I_{1,n}}$ is called the matrix of the braiding. See e.g. \cite[\S1.2]{AS} for details.
	\end{remark}
	
	Let $G$ be a finite group. For any $g\in G$, denote by $\mathcal O_g$ its conjugacy class and by $C_G(g)$ its centralizer. Let $\mathcal O(G)$ be the set of conjugacy classes of $G$. For each $\Omega\in\mathcal O(G)$, fix $g_\Omega\in\Omega$. Thus, $G=\bigsqcup_{\Omega\in\mathcal O(G)}\mathcal O_{g_\Omega}$
	is the decomposition of $G$ into conjugacy classes. Let $\psi:\K[C_G(g_\Omega)]\to\End(V)$ be a representation, denoted by $(V,\psi)$. The induced module $M(g_\Omega,\psi):=\K[G]\otimes_{\K[C_G(g_\Omega)]}V$
	is an object of $\YD{G}$ with the action and coaction
	\[
	h\cdot(a\otimes v)=ha\otimes v,\qquad \delta(a\otimes v)=ag_\Omega a^{-1}\otimes(a\otimes v),\quad h,a\in G,\ v\in V.
	\]
	In particular, $\dim M(g_\Omega,\psi)=[G:C_G(g_\Omega)]\dim V$.
	The indecomposable objects of $\YD{G}$ are parametrized by such pairs $(\Omega,\psi)$, where $\psi:\K[C_G(g_\Omega)]\to\End(V)$ is an indecomposable representation. Since $\K$ has characteristic zero, $\YD{G}$ is semisimple. For the parametrization see, e.g., \cite{Witherspoon}.
	
	\begin{theorem}\label{thm:indecomposable-object-YD-over-groups}
		The object $M(g_\Omega,\psi)$ is indecomposable in $\YD{G}$ if and only if $(V,\psi)$ is an indecomposable $\K[C_G(g_\Omega)]$-module. For $V,V'\ne0$, we have $M(g_\Omega,\psi)\cong M(g_{\Omega'},\psi')$ in $\YD{G}$ if and only if $\Omega=\Omega'$ and $(V,\psi)\cong(V',\psi')$. Every indecomposable object in $\YD{G}$ is isomorphic to $M(g_\Omega,\psi)$ for some $\Omega\in\mathcal O(G)$ and some indecomposable $\K[C_G(g_\Omega)]$-module $(V,\psi)$.
	\end{theorem}
	
	\begin{definition}[{\cite[Definitions~2.1, 2.6 and 2.9]{Muger}}]\label{def:transparent}
		The monodromy of $U,V\in\YD{G}$ is $c_{V,U}c_{U,V}$ on $U\otimes V$. We say that $U$ centralizes $V$ if this monodromy is $\id_{U\otimes V}$. This relation is symmetric.
	\end{definition}
	
	\begin{remark}\label{rem:odd}
		Let $U\subseteq V^{\otimes n}$ be a one-dimensional
		subobject centralizing $V$. Then $c_{U,U}=\pm\id_{U\otimes U}$.
		Indeed, by the hexagon axioms, $U$ centralizes
		$V^{\otimes n}$. By naturality, $U$ centralizes
		itself, so $c_{U,U}^2=\id_{U\otimes U}$.
		The assertion follows from $\dim U=1$.
	\end{remark}
	
	\begin{definition}[{\cite[Definition~15]{Ostrik}}]
		\label{def:braided-central}
		Let $R$ be a braided algebra in $\YD{G}$.
		The left and right centers of $R$, denoted by
		$Z_\ell(R)$ and $Z_r(R)$, are the largest
		Yetter--Drinfeld subobjects $A$ of $R$ satisfying
		$m_Rc_{A,R}=m_R|_{A\otimes R}$ and
		$m_Rc_{R,A}=m_R|_{R\otimes A}$, respectively.
	\end{definition}
	\begin{lemma}[{cf. \cite[Lemma~3.11 and Theorem~3.12]{NNW};
			\cite[Lemma~5.2]{Xiong}}]
		\label{lem:transparent-line}
		Let $V\in\YD{K}$ with $K=\langle\supp V\rangle$.
		Every simple object of $\YD{K}$ centralizing $V$
		is one-dimensional.
	\end{lemma}
	
	\begin{proof}
		Let $X$ be a simple object centralizing $V$ and let $0\ne x\in X_h$.
		For $g\in\supp V$ and $0\ne v\in V_g$,
		\[
		v\otimes x=c_{X,V}c_{V,X}(v\otimes x)=(ghg^{-1})\cdot v\otimes g\cdot x.
		\]
		Thus $g\cdot x\in\K x$. Since $K=\langle\supp V\rangle$,
		$\K x$ is a subobject of $X$, whence $X=\K x$.
	\end{proof}
	
	\subsection{Pre-Nichols algebras and the twist on primitive elements}
	\begin{definition}[{\cite[Definition~1.3]{MilnorMoore} and \cite[Definition~2.1]{AS}}]\label{def:graded}
		An $\N$-graded braided Hopf algebra $R$ is connected if $R_0=\K 1$.
		We write $\Pp(R)_d=\Pp(R)\cap R_d$ for its degree-$d$ primitive space and $R_+=\ker\eps_R$ for its augmentation ideal. If $R$ is  locally finite, the Hilbert series of $R$ is $H_R(t)=\sum_{d\geq0}\dim R_d\,t^d$.
	\end{definition}
	
	\begin{definition}[{\cite[Proposition~2.11]{AS} and \cite{Schauenburg}}]
		\label{defi:Nicholsalgebra}
		Let $(V,c)$ be a braided vector space. Let $\mathbb S_n$ be the
		symmetric group, with $s_i=(i,i+1)$. For $1\le i<n$, set
		\[
		c_i=\id_V^{\otimes(i-1)}\otimes c\otimes\id_V^{\otimes(n-i-1)}.
		\]
		For $\sigma=s_{i_1}\cdots s_{i_r}\in\mathbb S_n$,
		with a reduced expression, set
		$c_\sigma=c_{i_1}\cdots c_{i_r}$. The quantum symmetrizer $\Omega_n$
		and the Nichols ideal $\J(V)$ are defined by
		\[
		\Omega_n=\sum_{\sigma\in\mathbb S_n}c_\sigma,\quad\J(V)=\bigoplus_{n\ge2}\ker\Omega_n.
		\]
		We regard $V$ as a space of primitive elements in $T(V)$.
		The Nichols algebra of $V$ is $\B(V)=T(V)/\J(V)$.
	\end{definition}
	By \cite[Proposition~2.2]{AS}, $\J(V)$ is the largest
	homogeneous braided Hopf ideal of $T(V)$ contained in
	$\bigoplus_{n\ge2}V^{\otimes n}$. Thus $\B(V)$ is
	generated by $V$ and $\Pp(\B(V))=V$.
	
	For a connected graded braided bialgebra $A$, denote by
	$\Delta_{i,j}:A_{i+j}\to A_i\otimes A_j$ the component of
	the coproduct of bidegree $(i,j)$. Set
	$\overline\Delta(a)=\Delta(a)-a\otimes1-1\otimes a$ for $a\in A_+$.
	
	\begin{definition}[{\cite{Rosso} and \cite[(3.1.1)]{KS}}]\label{def:shuffle}
		The quantum shuffle algebra $\Sh(V)$ has underlying tensor
		coalgebra $T^c(V)=\bigoplus_{n\ge0}V^{\otimes n}$ with
		deconcatenation coproduct. Its multiplication on
		$V^{\otimes i}\otimes V^{\otimes j}$ is
		\[
		\sum_{\sigma\in\mathbb S_{i,j}}c_\sigma,\qquad
		\mathbb S_{i,j}=\{\sigma\in\mathbb S_{i+j}\mid
		\sigma(1)<\cdots<\sigma(i),\;\sigma(i+1)<\cdots<\sigma(i+j)\}.
		\]
	\end{definition}
	The image of the canonical map $T(V)\to\Sh(V)$ is $\B(V)$
	\cite{Rosso}. We identify $\B(V)$ with this subalgebra.
	
	\begin{definition}
		A pre-Nichols algebra of $V$ is an algebra
		$R=T(V)/I$, where $I$ is a homogeneous braided
		Hopf ideal of $T(V)$ contained in $\J(V)$
		\cite[Definition~2.1]{Masuoka}.
		We identify $V$ with its image in $R$.
		A morphism between pre-Nichols algebras of the same $V$ is a
		braided Hopf algebra map restricting to $\id_V$.
		
		A post-Nichols algebra of $V$ is a connected graded
		braided Hopf algebra $R$ such that
		$\Pp(R)=R_1=V$. Equivalently, $R$ is a graded
		braided Hopf subalgebra of the quantum shuffle algebra
		of $V$, with $R_1=V$ \cite[\S3.2]{AAH}.
	\end{definition}
	
	\begin{remark}\label{rem:duality}
		Let $R$ be a locally finite graded braided Hopf algebra in $\YD{G}$. Write $R^\vee=\bigoplus_{d\ge0}(R_d)^*$ for the graded left dual of $R$ in $\YD{G}$. In particular,
		$(A\otimes B)^\vee\simeq B^\vee\otimes A^\vee$.
		A finite-dimensional graded braided Hopf algebra $R$ is a pre-Nichols algebra of $V$ if and only if $R^\vee$ is a post-Nichols algebra of $V^\vee$ \cite[\S3.2]{AAH}. Moreover,
		$\B(V)^\vee\simeq\B(V^\vee)$ whenever $\B(V)$ is finite-dimensional; see \cite{AS} for details.
	\end{remark}
	
	\begin{lemma}[{\cite[Theorem~4.13 and Remark~4.14]{Ang} and
			\cite[Theorem~15.5.1]{HS}}]
		\label{lem:diagonal}
		Let $M$ be a finite-dimensional braided vector space
		of diagonal type. Then every finite-dimensional
		pre-Nichols algebra of $M$ is $\B(M)$.
	\end{lemma}
	
	\begin{lemma}[{\cite[cf. Lemma~3.2]{Ang}}]\label{lem:first-kernel-primitive}
		Let $f:A\to B$ be a surjective morphism of connected graded braided Hopf algebras, and let $I=\ker f$. If $n$ is the least degree for which $I_n\ne0$, then $I_n\subseteq \Pp(A)$.
	\end{lemma}
	
	\begin{lemma}[{\cite[Proof of Lemma~2.1]{Xiong}}]\label{lem:primitive-subalgebra}
		Let $R$ be a connected graded braided Hopf algebra and let
		$M\subseteq \Pp(R)$ be a graded Yetter--Drinfeld subobject concentrated in positive degrees. Let $A$ be the subalgebra generated by $M$ with the filtration $F=(F_jA)_{j\ge0}$ defined by
		\[
		F_jA=\operatorname{span}\{m_1\cdots m_r\mid m_i\in M,\ 0\leq r\leq j\}.
		\]
		Then $\gr_F A$ is a pre-Nichols algebra of $M$. In particular, if $R$ is finite-dimensional, then $\B(M)$ is finite-dimensional.
	\end{lemma}
	
	\begin{lemma}
		\label{lem:polynomial-primitive}
		Let $R$ be a connected graded braided Hopf algebra and $x$ be a nonzero homogeneous primitive element of $R$.
		If $c(x\otimes x)=x\otimes x$, then the subalgebra
		generated by $x$ is a polynomial algebra.
	\end{lemma}
	
	\begin{proof}
		If $x^n=0$ for the least such $n$, then $n\ge2$. Since $c(x\otimes x)=x\otimes x$,  the component of $\Delta(x^n)$ of
		bidegree $(\deg x,(n-1)\deg x)$ is $n x\otimes x^{n-1}\ne0$.
		Thus all powers of $x$ are nonzero and have distinct degrees.
	\end{proof}
	
	\begin{definition}[{\cite[Definition~8.10.1]{EGNO} and \cite[equation~(2.5)]{Xiong}}]\label{def:twist}
		The Yetter--Drinfeld twist on an object $X$ of $\YD{G}$ is the natural automorphism $\Theta_X(x)=g\cdot x$ for $x\in X_g$. The twist satisfies
		$\Theta_{X\otimes Y}=c_{Y,X}c_{X,Y}(\Theta_X\otimes\Theta_Y)$.
	\end{definition}
	
	\begin{lemma}[{\cite[Lemma~2.3]{Xiong}}]\label{lem:twist}
		Let $R$ be a graded braided Hopf algebra in $\YD{G}$ with braided antipode $S_R$. Then $F=\Theta_R^{-1}S_R^2$ is an algebra endomorphism, and $F(x)=\Theta_R^{-1}(x)$ for $x\in\Pp(R)$.
	\end{lemma}
	
	\begin{remark}\label{rem:twist-eigenvalues}
		If $\Theta_R$ acts on primitive generators $x_1,\ldots,x_n$ by elements
		$\lambda_1,\ldots,\lambda_n$ in $\K$, respectively, then $F$ acts on a word
		$x_{i_1}\cdots x_{i_r}$ by
		$(\lambda_{i_1}\cdots\lambda_{i_r})^{-1}$.
	\end{remark}
	
	\begin{lemma}\label{lem:one-class}
		Let $V\in\YD{K}$, where $K=\langle\supp V\rangle$ is finite
		and solvable. Suppose that $\supp V$ is a single conjugacy
		class of $K$. Then every finite-dimensional pre-Nichols
		algebra $R$ of $V$ is $\B(V)$.
	\end{lemma}
	
	\begin{proof}
		If $K$ is abelian, then $R=\B(V)$ by
		Lemma~\ref{lem:diagonal}. Assume that $K$ is nonabelian.
		Since $\dim\B(V)<\infty$, \cite[Theorem~6.14]{AHV} implies
		that $V$ is absolutely simple and isomorphic to one of the modules
		in \cite[Examples~2.19--2.22]{AHV}. There are two cases.
		\begin{enumerate}
			\item $\Theta_V=-\id_V$ and $\J(V)$ is generated in
			even degrees \cite[\S2]{GGI}, \cite[\S\S4.1.1--4.1.6]{GV};
			\item $\supp V$ is the tetrahedral rack,
			$\dim V=4$, and $\Theta_V=\zeta\id_V$, where
			$\zeta$ has order three.
		\end{enumerate}
		
		In the first case, $R=\B(V)$ by
		\cite[Corollary~2.5]{Xiong}.
		In the second case, suppose that $R\ne\B(V)$.
		By Lemma~\ref{lem:first-kernel-primitive}, there is a
		simple subobject $W\subseteq\Pp(R)_n$ in $\YD{K}$
		for some $n\ge2$. By Lemma~\ref{lem:twist} and
		Remark~\ref{rem:twist-eigenvalues},
		$\Theta_W=\zeta^n\id_W$. If $3\mid n$, then
		$c(w\otimes w)=w\otimes w$ for any nonzero
		$w\in W_h$, contrary to Lemma~\ref{lem:polynomial-primitive}.
		Thus $3\nmid n$.
		
		Let $\tau:K\to A_4$ be the conjugation action on the
		tetrahedral rack $\supp V$
		\cite[Example~2.20]{AHV}. Write $V_4$ for the Klein
		four subgroup and $aV_4$ for the image of $\supp V$
		in $A_4/V_4$. Since $W\subseteq R_n$,
		$\tau(\supp W)\subseteq a^nV_4$. As $3\nmid n$,
		$a^nV_4$ is a conjugacy class of four three-cycles.
		Since $W$ is simple and $\tau$ is surjective, $\tau(\supp W)$
		is a conjugacy class of $A_4$. Hence
		\[
		\tau(\supp W)=a^nV_4,\qquad \dim W\ge|\supp W|\ge4.
		\]
		By Lemma~\ref{lem:transparent-line}, $W$ does not centralize $V$.
		
		By Lemma~\ref{lem:primitive-subalgebra},
		$\B(V\oplus W)$ is finite-dimensional. By \cite[Proposition~3.4]{AHV},
		$\min\{\dim V,\dim W\}\le2$, contrary to
		$\dim V=4$ and $\dim W\ge4$.
	\end{proof}
	
	\section{Quotients by ideals generated by primitive elements}
	
	Let $G$ be a finite group, $0\ne V\in\YD{G}$, and
	$R$ a finite-dimensional pre-Nichols algebra of $V$.
	Set $K=\langle\supp V\rangle$ and $E=\bigoplus_{d\ge2}\Pp(R)_d$.
	For a subobject $M$ of an algebra $A$ write $\langle M\rangle_A$ for the
	subalgebra generated by $M$. We write $R_n$ for the component of degree $n\in\N$ and $R_h$ for the
	component of group degree $h\in K$.
	We regard $V$ and $R$ as objects of $\YD{K}$.
	Write $V=\bigoplus_{i=1}^{\theta}V_i$, where $V_i$ is simple in $\YD{K}$ for $i\in\I_{1,\theta}$.
	
	\begin{definition}[{\cite[Definition~2.1]{HV}}]
		\label{def:braid-indecomposable}
		The module $V$ is called braid-indecomposable if the graph
		with vertices $1,\ldots,\theta$, in which $i$ and $j$
		are joined whenever $c_{V_j,V_i}c_{V_i,V_j}\ne\id_{V_i\otimes V_j}$,
		is connected. The sums of the $V_i$ belonging to the connected
		components of this graph are called the braid-indecomposable
		components of $V$.
	\end{definition}
	
	We denote by $V^\sigma$ and $R^\sigma$ the images of $V$ and $R$
	under the braided equivalence associated to a group $2$-cocycle
	$\sigma$ on $K$ \cite{ALS}.
	
	Finite-dimensional Nichols algebras of braid-indecomposable Yetter--Drinfeld modules
	with at least three simple summands have been studied
	in \cite{HV,ALS}. The following classification result
	is a consequence of \cite[Theorem~2.5 and Figure~2.1]{HV}
	and \cite[Theorem~3.18]{ALS}. If $(V_1,\ldots,V_\theta)$ has a skeleton in the sense of
	\cite[Definition~2.2]{HV}, then each $V_i$ is induced from
	a linear character of the centralizer in $K$ of an element
	of $\supp V_i$. The $i$-th vertex is represented by
	$|\supp V_i|=\dim V_i$ points.
	
	\begin{lemma}\label{lem:HV-classification}
		Let $M$ be a finite-dimensional braid-indecomposable
		Yetter--Drinfeld module over a finite nonabelian group
		$K=\langle\supp M\rangle$, with at least three simple
		summands. If $\B(M)$ is finite-dimensional, then there is some group 2-cocycle $\sigma$ such that
		the cocycle twist $M^\sigma$ is of diagonal
		type, or $M$ has three simple summands and its skeleton is of
		type $\beta'_3$ or $\beta''_3$ in the notation of
		\cite[Figure~2.1]{HV}.
	\end{lemma}
	
	\begin{lemma}\label{lem:theta-skeletons}
		Under the hypotheses of Lemma~\ref{lem:HV-classification},
		suppose that the skeleton of $M$ is $\beta'_3$ or $\beta''_3$.
		With the vertices numbered along the path $M_1-M_2-M_3$, we have
		\[
		\begin{array}{ccc}
			\toprule
			\text{skeleton}
			&
			(|\supp M_1|,|\supp M_2|,|\supp M_3|)
			&
			(\Theta_{M_1},\Theta_{M_2},\Theta_{M_3})
			\\
			\midrule
			\beta'_3 &(1,1,3)&(p,p,-1)\\
			\beta''_3 &(1,2,3)&(p,-1,-1)\\
			\bottomrule
		\end{array}
		\]
		where $p^2-p+1=0$.
	\end{lemma}
	
	\begin{proof}
		Write $M_i=M(s_i,\sigma_i)$. By Definition~\ref{def:twist}, $\Theta|_{M_i}=\sigma_i(s_i)\id_{M_i}$.
		For $\beta'_3$, $\supp M_1\cup\supp M_2\subseteq Z(K)$.
		If the elements of $\supp M_3$ commuted pairwise, then
		$K=\langle\supp M\rangle$ would be abelian.
		By \cite[Lemma~8.2]{HV}, the character values
		$(\sigma_1(s_1),\sigma_2(s_2),\sigma_3(s_3))$
		for $\beta'_3$ are $(p,p,-1)$, whereas by
		\cite[Lemma~8.3]{HV}, the corresponding values
		for $\beta''_3$ are $(p,-1,-1)$, where
		$p^2-p+1=0$.
		The edges and support sizes follow from
		\cite[Figure~2.1]{HV}.
	\end{proof}
	
	\begin{lemma}\label{lem:exceptional-diagrams}
		Let $V$ be a finite-dimensional braid-indecomposable
		Yetter--Drinfeld module over a finite nonabelian group
		$K=\langle\supp V\rangle$. Suppose that $R$ is a
		finite-dimensional pre-Nichols algebra of $V$, and
		$W$ is a simple subobject of $\Pp(R)_d$ with $d\ge2$.
		If $\B(V\oplus W)$ is finite-dimensional, the skeleton
		of $V\oplus W$ is neither $\beta'_3$ nor $\beta''_3$.
	\end{lemma}
	\begin{proof}
		Suppose that the skeleton is $\beta'_3$ or $\beta''_3$.
		Write $V\oplus W=M_1\oplus M_2\oplus M_3$ as in
		Lemma~\ref{lem:theta-skeletons}, with $M_i=M(s_i,\sigma_i)$
		and $\mathcal O_i=\supp M_i$.
		Since $V$ is braid-indecomposable, $W=M_1$ or $W=M_3$.
		
		If $W=M_3$, then $K=\langle\mathcal O_1\cup\mathcal O_2\rangle$
		and $\mathcal O_1\subseteq Z(K)$. Conjugation induces an embedding
		$K/Z(K)\hookrightarrow\mathbb S(\mathcal O_2)$.
		As $|\mathcal O_2|\le2$, $K/Z(K)$ is cyclic, so $K$ is abelian,
		a contradiction. Hence $W=M_1$ and $V=M_2\oplus M_3$.
		
		For $\beta''_3$, by Lemma \ref{lem:theta-skeletons}, $\Theta$ acts on
		$M_1,M_2,M_3$ by $(p,-1,-1)$.
		By Lemma~\ref{lem:twist}, $F$ acts on $M_1$
		by $p^{-1}$ and on $V$ by $-1$.
		Since $R$ is generated by $V$ and $F$ is an
		algebra endomorphism, $F|_{R_d}=(-1)^d\id_{R_d}$.
		As $M_1=W\subseteq R_d$, one has
		$p^{-1}=(-1)^d$, which is contrary to $p^2-p+1=0$.
		
		For $\beta'_3$,  $s_2\in Z(K)$ and $\sigma_2\in\widehat K$.
		For $x\in R_h$, define
		$\Phi(x)=\sigma_2(h)(s_2\cdot x)$. Then
		$\Phi(xy)=\Phi(x)\Phi(y)$ for homogeneous $x,y\in R$. By \cite[Lemma~8.2]{HV}, $\Phi$ acts on
		$M_1,M_2,M_3$ by $p^{-1},p^2,p^{-1}$, respectively. Since $p^3=-1$,
		$\Phi^3$ acts on $M_1,M_2,M_3$ by $(-1,1,-1)$.
		
		Consider the conjugation representation
		$\rho:K\to\mathbb S(\mathcal O_3)$.
		For $g\in\mathcal O_3$, $\rho(g)$ fixes $g$.
		If $\rho(g)=1$, then $g$ centralizes
		$\mathcal O_2\cup\mathcal O_3$, hence
		$g\in Z(K)$, since $K=\langle\mathcal O_2\cup
		\mathcal O_3\rangle$, which contradicts
		$|\mathcal O_3|=3$. Thus $\rho(g)$ is a
		transposition for every $g\in\mathcal O_3$.
		
		The character $\epsilon=\operatorname{sgn}\circ\rho$
		satisfies $\epsilon|_{\mathcal O_1\cup\mathcal O_2}=1$
		and $\epsilon|_{\mathcal O_3}=-1$.
		Consequently, $\Psi(x)=\epsilon(h)x$ for $x\in R_h$
		defines an algebra automorphism acting on
		$M_1,M_2,M_3$ by $(1,1,-1)$.
		Thus $\Phi^3$ and $\Psi$ agree on $V$, so agree
		on $R$. However, $\Phi^3|_W=-\id_W$ whereas
		$\Psi|_W=\id_W$, a contradiction.
	\end{proof}
	
	\begin{proposition}\label{pro:transparent}
		Let $V$ be braid-indecomposable in $\YD{K}$, where
		$K=\langle\supp V\rangle$, and let $R$ be a finite-dimensional
		pre-Nichols algebra of $V$. Then every simple subobject
		$W\subseteq\Pp(R)_d$ in $\YD{K}$ with $d\ge2$ centralizes $V$.
	\end{proposition}
	
	\begin{proof}
		Suppose that $W$ does not centralize $V$. Then
		$M=V\oplus W$ is braid-indecomposable,
		$\langle\supp M\rangle=K$ and $\dim\B(M)<\infty$
		by Lemma~\ref{lem:primitive-subalgebra}.
		Since $\Pp(R)_d\ne0$, $K$ is nonabelian by
		Lemma~\ref{lem:diagonal}.
		
		If $V$ is simple, then $\dim V\le4$ by
		\cite[Proposition~3.4]{AHV}. Since $\supp V$ generates
		$K$ and $|\supp V|\le4$, conjugation induces an embedding
		$K/Z(K)\hookrightarrow\mathbb S_4$. Thus $K$ is solvable
		and $R=\B(V)$ by Lemma~\ref{lem:one-class}, a contradiction.
		
		If $V$ is not simple, then $M$ has at least three simple
		summands. 	By Lemmas~\ref{lem:HV-classification}
		and~\ref{lem:exceptional-diagrams}, $M^\sigma$
		is of diagonal type for some group $2$-cocycle
		$\sigma$. To see that $V^\sigma$ is also of diagonal type, put
		$N=M^\sigma$ and $L=V^\sigma$. For $w\in L$ and $\varphi\in N^*$,
		the operators
		\[
		(\varphi\otimes\id)c(-\otimes w),\qquad
		(\id\otimes\varphi)c(w\otimes-)
		\]
		are diagonal in a common basis of $N$ and preserve $L$.
		Their restrictions have a common eigenbasis of $L$. For any two
		basis vectors $u,v$, contraction in the two factors implies
		\[
		c(u\otimes v)\in(N\otimes\K u)\cap(\K v\otimes N)=\K(v\otimes u).
		\]
		By Lemma~\ref{lem:diagonal},
		$R^\sigma=\B(V^\sigma)$, whence $R=\B(V)$,
		a contradiction.
	\end{proof}
	
	\begin{lemma}\label{lem:lines}
		Let $R$ be a finite-dimensional pre-Nichols algebra
		of $V$ in $\YD{K}$, where $K=\langle\supp V\rangle$.
		Suppose that every simple subobject of $\Pp(R)_d$
		centralizes $V$ for all $d\ge2$. Then
		$E\subseteq Z_\ell(R)\cap Z_r(R)$ and $E=\bigoplus_{\lambda\in\Lambda}\K w_\lambda$,
		where $\K w_\lambda$ is an odd subobject and $w_\lambda^2=0$.
	\end{lemma}
	
	\begin{proof}
		By semisimplicity of $\YD{K}$ and
		Lemma~\ref{lem:transparent-line}, $E$ is a direct sum
		of one-dimensional homogeneous subobjects.
		Let $W=\K w\subseteq\Pp(R)_d$, $d\ge2$.
		Since $V^{\otimes d}\twoheadrightarrow R_d$ splits in $\YD{K}$,
		we may regard $W$ as a subobject of $V^{\otimes d}$.
		By Remark~\ref{rem:odd} and
		Lemma~\ref{lem:polynomial-primitive},
		$c(w\otimes w)=-w\otimes w$. Thus $W$ is odd and $w^2$
		is primitive. Since $c(w^2\otimes w^2)=w^2\otimes w^2$, we have $w^2=0$.
		
		Since $W$ centralizes $V$, the braided commutator
		\[
		\phi=m_R|_{W\otimes V}-m_Rc_{W,V}:W\otimes V\longrightarrow\Pp(R)_{d+1}
		\]
		is a morphism in $\YD{K}$ by
		\cite[(2.2) and Remark~2.5]{Masuoka}.
		As every simple subobject of $\Pp(R)_{d+1}$ is odd,
		\[
		-\phi=\Theta_{\Pp(R)_{d+1}}\phi=\phi\Theta_{W\otimes V}=-\phi(\id_W\otimes\Theta_V).
		\]
		Now $\Theta_V$ preserves each $V_g$. If $v\in V_g$
		and $\Theta_V(v)=v$, then
		$c(v\otimes v)=v\otimes v$, whence $v=0$ by
		Lemma~\ref{lem:polynomial-primitive}. Thus
		$\Theta_V-\id_V$ is invertible and $\phi=0$.
		
		Since $V$ generates $R$ as an algebra, it follows that $m_Rc_{W,R}=m_R|_{W\otimes R}$ and $c_{R,W}c_{W,R}=\id_{W\otimes R}$.
		Hence $W\subseteq Z_\ell(R)\cap Z_r(R)$.
	\end{proof}
	
	\begin{remark}
		Let $T$ be a connected graded braided Hopf
		subalgebra of a finite-dimensional braided Hopf algebra
		$R$ in $\YD{K}$. Then $R$ is free as a left and right
		$T$-module \cite{Scharfschwerdt}. Indeed, by the Nichols--Zoeller
		theorem \cite{NZ}, $R\sharp\K[K]$ is free over $T\sharp\K[K]$
		on both sides. On restriction to $T$ it remains free, since
		$T\sharp\K[K]$ has basis $\{1\sharp k\mid k\in K\}$ on either side.
		In the decomposition
		\[
		R\sharp\K[K]=\bigoplus_{k\in K}R\sharp k
		\]
		each summand is a $T$-bimodule. Thus $R\sharp1$ is projective
		on either side, hence free since $T_+$ is nilpotent and
		$T/T_+=\K$.
	\end{remark}
	
	\begin{lemma}\label{lem:line-step}
		Let $R$ be a finite-dimensional pre-Nichols algebra
		of $V$ in $\YD{K}$, where $K=\langle\supp V\rangle$.
		Suppose that $W=\K w$ is an odd subobject of
		$\Pp(R)_d\cap Z_\ell(R)\cap Z_r(R)$ for some $d\ge2$, and $R'=R/(w)$. Then $W\otimes R'\simeq wR=(w)$ as graded
		objects in $\YD{K}$. In particular,
		$H_R(t)=(1+t^d)H_{R'}(t)$.
	\end{lemma}
	
	\begin{proof}
		Let $z$ be the group degree of $w$. Since $W\subseteq Z_\ell(R)$,
		$wr=(z\cdot r)w$ for $r\in R$. Hence $(w)=wR=Rw$.
		As $w$ is odd and primitive, $w^2$ is primitive.
		By Lemma~\ref{lem:polynomial-primitive}, $w^2=0$.
		Thus $A=\K1\oplus\K w$ is a graded Hopf subalgebra
		of $R$.
		
		Since $R$ is free as a left $A$-module,
		the kernel of left multiplication by $w$ on $R$
		is $wR$. Hence the multiplication map
		\[
		W\otimes R'\longrightarrow wR,\qquad w\otimes\bar r\longmapsto wr
		\]
		is an isomorphism in $\YD{K}$. The last assertion follows from $\deg w=d$.
	\end{proof}
	
	\begin{lemma}\label{lem:block-action}
		Let $V\in\YD{K}$ with $K=\langle\supp V\rangle$ and
		write $V=\bigoplus_{\alpha\in\mathcal I}V_\alpha$ as
		a direct sum of its braid-indecomposable components.
		Set $K_\alpha=\langle\supp V_\alpha\rangle$ and
		$K_{\ne\alpha}=\langle\supp V_\beta:\beta\ne\alpha\rangle$.
		Then $[K_\alpha,K_{\ne\alpha}]=1$, and every simple
		subobject of $V_\alpha$ in $\YD{K}$ is also simple in $\YD{K_\alpha}$.
	\end{lemma}
	\begin{proof}
		Let $\alpha\ne\beta$, $0\ne v\in(V_\alpha)_g$ and
		$0\ne x\in(V_\beta)_h$. Since $V_\alpha$ centralizes
		$V_\beta$, we have
		\[
		x\otimes v=(hgh^{-1})\cdot x\otimes h\cdot v.
		\]
		Thus $h\cdot v\in\K v$ and $hgh^{-1}=g$. It follows
		that $[K_\alpha,K_{\ne\alpha}]=1$ and
		$K_{\ne\alpha}\cdot v\subseteq\K v$ for every
		homogeneous $v\in V_\alpha$.
		
		Let $M$ be a simple subobject of $V_\alpha$ in
		$\YD{K}$ and $U$ a subobject of $M$ in
		$\YD{K_\alpha}$. Since $U$ is graded, it is stable
		under $K_{\ne\alpha}$ and hence under
		$K=K_\alpha K_{\ne\alpha}$. Thus $U=0$ or $U=M$.
	\end{proof}

	\begin{lemma}\label{lem:Nichols-block-factorization}
		Let $V=\bigoplus_{\alpha\in\mathcal I}V_\alpha$
		be a finite direct sum of Yetter--Drinfeld subobjects
		which centralize each other. Then
		$\B(V)\simeq\underline{\bigotimes}_{\alpha\in\mathcal I}\B(V_\alpha)$ as braided Hopf algebras.
	\end{lemma}
	
	\begin{proof}
		By induction it suffices to consider $V=V_1\oplus V_2$.
		Let $A=\B(V_1)$ and $B=\B(V_2)$. By
		\cite[Proposition~2.4]{Masuoka}, $C=A\underline{\otimes}B$
		is a pre-Nichols algebra of $V$. The coalgebra maps
		$p_A=\id_A\otimes\eps_B$ and $p_B=\eps_A\otimes\id_B$ satisfy $(p_A\otimes p_B)\Delta_C=\id_{A\otimes B}$.
		For $x\in\Pp(C)$ it follows that
		$x=p_A(x)\otimes1+1\otimes p_B(x)$.
		Thus $\Pp(C)=V_1\oplus V_2$. By Lemma~\ref{lem:first-kernel-primitive},
		the canonical projection $C\to\B(V)$ is an isomorphism.
	\end{proof}
	\begin{remark}
		If each $V_\alpha$ is simple and $\dim\B(V)<\infty$, 
		Lemma \ref{lem:Nichols-block-factorization} also follows from \cite[Theorem~2.2]{Grana}. 
	\end{remark}
	\begin{remark}\label{rem:commuting-degree-quadratic}
		Let $R$ be a finite-dimensional pre-Nichols algebra
		of $V$. For $g,h\in\supp V$ with $gh=hg$, set
		$L=\langle g,h\rangle$ and $U=V_g+V_h$.
		Since $L$ is abelian, $U$ is of diagonal type in
		$\YD{L}$. The subalgebra $\langle U\rangle_R$
		is a finite-dimensional pre-Nichols algebra of $U$,
		so $\langle U\rangle_R=\B(U)$ by
		Lemma~\ref{lem:diagonal}. In particular,
		\begin{equation}\label{eq:commuting-degree-quadratic}
			m_R\bigl(\ker(\id_{U\otimes U}+c_{U,U})\bigr)=0.
		\end{equation}
	\end{remark}
	
	\begin{lemma}\label{lem:block-factorization}
		Let $R$ be a finite-dimensional pre-Nichols algebra of $V$ in
		$\YD{K}$, where $K=\langle\supp V\rangle$. Suppose that
		$V=\bigoplus_{\alpha\in\mathcal I}V_\alpha$ is a finite direct sum of
		subobjects in $\YD{K}$ which centralize each other, and $R_\alpha$
		is the subalgebra of $R$ generated by $V_\alpha$.
		There is an epimorphism of braided Hopf algebras from
		$\mathop{\underline{\bigotimes}}_{\alpha\in\mathcal I}R_\alpha$ to $R$.
	\end{lemma}
	
	\begin{proof}
		Fix $\alpha\ne\beta$, $g\in\supp V_\alpha$ and
		$h\in\supp V_\beta$. Since $V_\alpha$ and $V_\beta$ centralize each other,
		$gh=hg$. Set $U=V_g+V_h$. For $v\in(V_\alpha)_g$ and
		$w\in(V_\beta)_h$, we have
		\begin{equation}\label{eq:mix-relations}
			(\id+c_{U,U})(\id-c_{U,U})(v\otimes w)=0.
		\end{equation}
		By \eqref{eq:commuting-degree-quadratic},
		$m_R((\id-c_{U,U})(v\otimes w))=0$. Hence
		$m_Rc_{V_\alpha,V_\beta}
		=m_R|_{V_\alpha\otimes V_\beta}$.
		Since $R_\alpha$ and $R_\beta$ are generated by
		$V_\alpha$ and $V_\beta$, respectively,
		$m_Rc_{R_\alpha,R_\beta}=m_R|_{R_\alpha\otimes R_\beta}$.
		
		The multiplication of $R$ defines a morphism of braided Hopf
		algebras
		\[
		\mu:\mathop{\underline{\bigotimes}}_{\alpha\in\mathcal I}R_\alpha\longrightarrow R,\qquad
		\bigotimes_{\alpha\in\mathcal I}r_\alpha\longmapsto\prod_{\alpha\in\mathcal I}r_\alpha,
		\]
		where the product is taken in a fixed order. Since
		$R=\langle V\rangle$, $\mu$ is surjective.
	\end{proof}
	
	\begin{lemma}\label{lem:no-quadratic-primitives}
		If $V$ is braid-indecomposable in $\YD{K}$, then $\Pp(R)_2=0$.
	\end{lemma}
	
	\begin{proof}
		Suppose that $0\ne x\in(\Pp(R)_2)_z$ for some $z\in K$. By Proposition~\ref{pro:transparent},
		$E$ centralizes $V$, so
		$z\in Z(K)$. Choose $\widetilde x\in(V\otimes V)_z$
		with $m_R(\widetilde x)=x$. Then
		$(\id+c)(\widetilde x)=0$.
		
		For $g,h\in\supp V$ with $gh=z$, one has $gh=hg$.
		Since $c$ interchanges $V_g\otimes V_h$ and $V_h\otimes V_g$,
		\[
		\widetilde x\in\ker\bigl((\id+c)|_{(V\otimes V)_z}\bigr)
		=\bigoplus_{\{g,h\}:\,gh=z}\ker\bigl((\id+c)|_{V_g\otimes V_h+V_h\otimes V_g}\bigr).
		\]
		By \eqref{eq:commuting-degree-quadratic}, $x=m_R(\widetilde x)=0$, a contradiction.
	\end{proof}
	
	\begin{lemma}\label{lem:multigraded}
		Let $V=\bigoplus_{i=1}^{\theta}V_i$ be braid-indecomposable in
		$\YD{K}$, where each $V_i$ is simple and $K=\langle\supp V\rangle$.
		If $R\ne B=\B(V)$, there is a finite-dimensional
		$\N^\theta$-graded pre-Nichols algebra $Q$ of $V$, with
		$\deg V_i=e_i$ for the standard basis vectors $e_i$, such that
		\begin{equation}\label{eq:double}
			\ker(Q\twoheadrightarrow B)=zQ,\quad
			\Pp(Q)=V\oplus\K z,\quad H_Q(t)=(1+t^d)H_B(t),
		\end{equation}
		where $z$ is multihomogeneous of total degree $d\ge3$,
		$\K z$ is odd and centralizes $V$, and
		$z\in Z_\ell(Q)\cap Z_r(Q)$.
		If $R$ is already multigraded, $Q$ can be taken to be a
		multigraded quotient of $R$.
	\end{lemma}
	
	\begin{proof}
		Let $p:T(V)\to R$ be the projection. For $\alpha\in\N^\theta$,
		write $|\alpha|=\sum_i\alpha_i$. In degree $n$, filter $R_n$ by
		\[
		F_\alpha R_n=p\Big(\bigoplus_{\substack{|\beta|=n\\
				\beta\le_{\rm lex}\alpha}}T(V)_\beta\Big),\qquad |\alpha|=n,
		\]
		where $T(V)_\beta$ is spanned by the words with $\beta_i$ letters
		in $V_i$ for each $i$. Since the lexicographic order is compatible
		with addition and each $V_i$ is a subobject, multiplication and
		comultiplication preserve the filtration, with the sum filtration
		on $R\otimes R$. Thus $T(V)\twoheadrightarrow\gr_F R$ is a
		multigraded braided Hopf algebra map inducing the identity on $V$.
		In particular, $\gr_F R$ is a pre-Nichols algebra of $V$ and
		$\dim\gr_F R=\dim R>\dim B$. If $R$ is multigraded, then
		$\gr_F R\simeq R$.
		
		Among the multigraded pre-Nichols quotients of $\gr_F R$
		distinct from $B$, choose $Q$ of least dimension.
		Let $\pi:Q\twoheadrightarrow B$ and $d=\min\{n\mid(\ker\pi)_n\ne0\}$.
		By Lemmas~\ref{lem:first-kernel-primitive} and~\ref{lem:no-quadratic-primitives},
		\[
		0\ne(\ker\pi)_d=\bigoplus_{|\alpha|=d}(\ker\pi)_\alpha
		\subseteq\Pp(Q)_d,\qquad d\ge3.
		\]
		Let $U$ be a simple subobject of some nonzero $(\ker\pi)_\alpha$.
		By Proposition~\ref{pro:transparent} and Lemma~\ref{lem:lines},
		$U$ is one-dimensional, say $U=\K z$. Moreover, $U$ is odd,
		centralizes $V$ and is contained in $Z_\ell(Q)\cap Z_r(Q)$.
		By minimality, $Q/(z)=B$.
		Lemma~\ref{lem:line-step} implies that $\ker\pi=zQ$ and
		$H_Q(t)=(1+t^d)H_B(t)$.
		
		Every primitive element of degree greater than one belongs
		to $\ker\pi$. For $r\in Q_m$, $m>0$, we have
		\[
		(\id\otimes\pi)\Delta_{d,m}(zr)=z\otimes\pi(r).
		\]
		If $zr$ is primitive, then $r\in zQ$ and $zr=0$ since $z^2=0$, which proves \eqref{eq:double}.
	\end{proof}
	
	\section{Reduction to a simple Yetter--Drinfeld module}\label{sec:as-reduction}
	
	\subsection{Reflections of Nichols systems}
	Let $K$ be a finite group and $M=M_1\oplus\cdots\oplus M_\theta$, where $M_i$ for $i\in\I_{1,\theta}$ is simple in $\YD{K}$. Let $Q$ be a finite-dimensional
	pre-Nichols algebra of $M$, with an $\N^\theta$-grading
	$\deg M_i=e_i$, and $Q_i=\langle M_i\rangle_Q$ the subalgebra of $Q$
	generated by $M_i$.
	Write $\ad_c$ for the braided adjoint action of $Q$ on itself.
	For $x\in\Pp(Q)$ and $y\in Q$,
	$(\ad_c x)(y)=[x,y]_c=xy-m_Qc(x\otimes y)$.
	For $i\ne j$,  $Q_{ij}:=\langle M_i\oplus M_j\rangle_Q$. Then
	$(\ad_c Q_i)(M_j)\subseteq Q_{ij}\cap\bigoplus_{n\ge0}Q_{ne_i+e_j}$.
	By \cite[Proposition~2.1.9 and Definition~2.1.10]{Wolf}, $Q$ is a
	Nichols system at $i$ if and only if
	\begin{equation}\label{eq:reflection-test}
		Q_i=\B(M_i),\qquad\Pp(Q)\cap(\ad_c Q_i)(M_j)=M_j, \quad j\ne i.
	\end{equation}
	
	If $Q_{ij}=\B(M_i\oplus M_j)$, then $Q_i=\B(M_i)$ and
	\[
	\Pp(Q)\cap(\ad_c Q_i)(M_j)=\Pp(Q_{ij})\cap(\ad_c Q_i)(M_j)=(M_i\oplus M_j)\cap(\ad_c Q_i)(M_j)=M_j.
	\]
	
	We write $r_i(M)$ for the reflection at $i$ of the tuple
	$(M_1,\ldots,M_\theta)$ \cite[Theorem~6.7]{HSroots}.
	Its reflection orbit consists of the tuples obtained by successive
	reflections, including $M$ itself.
	
	\begin{proposition}\label{prop:reflection-criterion}
		Assume that $M$ is braid-indecomposable and $K=\langle\supp M\rangle$. Suppose that \eqref{eq:reflection-test}
		holds at every vertex for every finite-dimensional multigraded
		pre-Nichols algebra $Q'$ of a tuple $M'$ in the Nichols reflection
		orbit of $M$ with $\dim Q'=2\dim\B(M')$. Then $Q=\B(M)$.
	\end{proposition}
	
	\begin{proof}
		Write $B_M=\B(M)$ and suppose $Q\ne B_M$. By
		Lemma~\ref{lem:multigraded}, after passing to a multigraded
		quotient we may assume that
		\[
		H_Q(t)=(1+t^d)H_{B_M}(t),\qquad \dim Q=2\dim B_M,\qquad d\ge3.
		\]
		Let $\pi:Q\twoheadrightarrow B_M$ be the canonical projection.
		
		By \eqref{eq:reflection-test}, $Q_i=\B(M_i)$. For $j\ne i$,
		$\pi$ commutes with the braided adjoint action and restricts to a surjective map
		\[
		(\ad_c Q_i)(M_j)\xrightarrow{\ \pi\ }(\ad_c\B(M_i))(M_j)
		\]
		in $\YD{Q_i}(\YD{K})$.
		Since $(\ad_c Q_i)(M_j)$ is simple by \cite[Lemma~2.1.12]{Wolf}
		and $\pi|_{M_j}=\id_{M_j}$, the restriction is an isomorphism.
		There is $n\in\N$ such that $Q_{ne_i+e_j}=0$ and
		so $(\ad_c M_i)^n(M_j)=0$. Thus $Q$ is $i$-finite
		\cite[Definition~2.2.1]{Wolf}.
		
		Let $M'=r_i(M)$, and let $Q'$ be the reflection of $Q$ at $i$.
		By \cite[Definition~2.2.4, Lemma~2.2.5 and Proposition~2.2.8]{Wolf},
		$Q'$ is a pre-Nichols algebra of $M'$. For $X\in\{Q,B_M\}$,
		let $p_i^X:X\twoheadrightarrow\B(M_i)$ be the projection with
		\[
		p_i^X|_{X_{ne_i}}=\id_{X_{ne_i}}\quad(n\ge0),\qquad
		p_i^X|_{X_\alpha}=0\quad(\alpha\notin\N e_i),
		\]
		where $X_{ne_i}=\B(M_i)_n$. Write
		$X^{\co p_i^X}=\{x\in X\mid(\id\otimes p_i^X)\Delta x=x\otimes1\}$
		and let $X'$ be the reflection of $X$.
		By \cite[Definition~2.2.4]{Wolf} and \cite[Theorem~6.7]{HSroots},
		\[
		X\simeq X^{\co p_i^X}\otimes\B(M_i),\qquad X'\simeq X^{\co p_i^X}\otimes\B(M_i^\vee)
		\]
		as vector spaces, which implies that $\dim X'=\dim X$. In particular, $\dim Q'=2\dim\B(M')$.
		
		Since $Q'$ satisfies \eqref{eq:reflection-test} at every vertex
		by hypothesis, $Q$ and $B_M$ admit all reflections by induction.
		After any sequence of reflections, the graded isomorphisms
		of the adjoint modules show that the two reflected algebras
		have the same tuple $N$ and the same Cartan integers.
		For each $i$, $N_i$ generates $\B(N_i)$ in both algebras
		by \eqref{eq:reflection-test}.
		
		The vector $\beta_{\boldsymbol i}$ associated to a reflection
		sequence $\boldsymbol i$ depends only on the successive
		Cartan integers and the degrees $\deg H_{\B(N_i)}(t)$
		\cite[Notation~2.3.3 and~2.3.9]{Wolf}.
		By \cite[Proposition~2.3.17]{Wolf}, the sets
		$\{\alpha\in\N^\theta\mid Q_\alpha\ne0\}$ and
		$\{\alpha\in\N^\theta\mid (B_M)_\alpha\ne0\}$ have the same
		convex hull. Maximizing $\alpha_1+\cdots+\alpha_\theta$
		on this convex hull, we obtain $\deg H_Q(t)=\deg H_{B_M}(t)$.
		This contradicts $\deg H_Q(t)=d+\deg H_{B_M}(t)$.
	\end{proof}
	
	For $M'=r_i(M)$, the summands of $M'$ are subquotients of tensor
	products of the $M_j$ and $M_i^\vee$. Since $r_i^2(M)=M$ \cite[Theorem~6.7]{HSroots},
	\[
	\langle\supp M'\rangle\subseteq\langle\supp M\rangle=\langle\supp r_i(M')\rangle\subseteq\langle\supp M'\rangle.
	\]
	If $M_I=\bigoplus_{j\in I}M_j$ centralizes
	$M_J=\bigoplus_{j\in J}M_j$ for a partition $\{1,\ldots,\theta\}=I\sqcup J$
	and $i\in I$, then $(\ad_c M_i)(M_j)=0$ in $\B(M)$ and $M_j'=M_j$ for $j\in J$.
	The summands $M_j'$ for $j\in I$ centralize $M_J$ by the hexagon
	axioms and naturality. By $r_i^2(M)=M$, $M$ is
	braid-indecomposable if and only if $M'$ is braid-indecomposable.

	\begin{lemma}\label{lem:solvable-rank-two}
		Let $K$ be a finite group and $M=M_1\oplus M_2$ braid-indecomposable, where
		$M_1,M_2$ are simple objects in $\YD{K}$ and $K=\langle\supp M\rangle$.
		Every finite-dimensional bigraded pre-Nichols algebra $Q$ of $M$
		is $\B(M)$.
	\end{lemma}
	
	\begin{proof}
		If $K$ is abelian, Lemma~\ref{lem:diagonal} yields $Q=\B(M)$.
		Assume that $K$ is nonabelian. Since $\B(M)$ is finite-dimensional,
		$\dim M_i\le4$ by \cite[Proposition~3.4]{AHV}. The supports
		are conjugacy classes and generate $K$, so conjugation embeds
		\[
		K/Z(K)\hookrightarrow\mathbb S_{|\supp M_1|}\times\mathbb S_{|\supp M_2|}\subseteq\mathbb S_4\times\mathbb S_4.
		\]
		Thus $K$ is solvable. Every pair $M'$ in the reflection orbit is
		braid-indecomposable and satisfies $\langle\supp M'\rangle=K$
		and $\dim\B(M')<\infty$. By Proposition~\ref{prop:reflection-criterion},
		it suffices to verify \eqref{eq:reflection-test} for an arbitrary such
		pair $M$ and a bigraded $Q$ with $\dim Q=2\dim\B(M)$.
		We use the group presentations and representations of
		\cite[\S1]{HVtwo}. Up to exchanging $M_1$ and $M_2$, the cases in characteristic zero are
		$\Gamma_2,\Gamma_4,T,\Gamma_3$
		\cite[Theorem~2.1, Table~1, Examples~1.2, 1.5, 1.7 and
		Theorems~8.1--8.4]{HVtwo}.
		
		By Proposition~\ref{pro:transparent} and Lemma~\ref{lem:lines},
		$\Pp(Q)_{a,b}$ is a direct sum of one-dimensional subobjects
		for $a+b\ge2$. For $\K w\subseteq\Pp(Q)_{a,b}$ of type $(z_0,\chi)$,
		\[
		z_0\in Z(K),\qquad \chi(z_0)=-1,\qquad\chi(s)(z_0\cdot-)|_{M_i}=\id_{M_i}\quad(s\in\supp M_i).
		\]
		By Lemma~\ref{lem:twist}, $F(w)=-w$ for
		$F=\Theta_Q^{-1}S_Q^2$.
		
		\medskip
		\noindent\textit{The cases $\Gamma_2$ and $\Gamma_4$.}
		For $\Gamma_2$, conjugation acts on each support of size two.
		For $\Gamma_4$, conjugation acts on
		$\{h,\epsilon^{-1}h\}$ and on the two subsets of
		$\{\epsilon^jg\mid j\in\mathbb Z/4\mathbb Z\}$ indexed by the
		parity of $j$. In both cases, the two permutation actions yield
		a homomorphism $\varphi:K\to(\mathbb Z/2\mathbb Z)^2$ with
		$\varphi(\supp M_1)=\{(0,1)\}$ and
		$\varphi(\supp M_2)=\{(1,0)\}$
		\cite[Examples~1.2 and 1.5 and Remark~1.6]{HVtwo}.
		The central element $z_0$ has $\varphi(z_0)=0$. Since
		$\varphi(z_0)=(b,a)\bmod2$, both $a$ and $b$ are even.
		The identities $\Theta_{M_i}=-\id_{M_i}$ for $i=1,2$ imply
		$F(w)=(-1)^{a+b}w=w$ by Remark~\ref{rem:twist-eigenvalues}.
		Hence $w=0$. By Lemma~\ref{lem:first-kernel-primitive},
		$Q=\B(M)$, contrary to $\dim Q=2\dim\B(M)$.
		
		\medskip
		\noindent\textit{The case $T$.}
		Let $M_1=M(z,\rho)$ and $M_2=M(x_1,\sigma)$ as in
		\cite[Example~1.7]{HVtwo}. For $p=\rho(x_1)\sigma(z)$,
		\[
		\ord(p)=6,\qquad \rho(z)=p^{-1},\qquad \sigma(x_1)=-1.
		\]
		By Remark~\ref{rem:twist-eigenvalues},
		$-w=F(w)=p^a(-1)^b w$, so $p^{2a}=1$.
		On $Q_{a,b}$, $z$ acts by $\rho(z)^a\sigma(z)^b$, and
		$\rho(z_0)=\rho(z)^a\rho(x_1)^b$ since $\rho$ is constant on
		$\supp M_2$. As $\K w$ centralizes $M_1$,
		\[
		1=\chi(z)\rho(z_0)=\rho(z)^{2a}(\rho(x_1)\sigma(z))^b=p^{b-2a}=p^b.
		\]
		Thus $3\mid a$ and $6\mid b$. In particular,
		$\Pp(Q)_{a,1}=\Pp(Q)_{1,b}=0$ for $a,b\ge1$.
		
		Since $K=\langle z,\supp M_2\rangle$ and $z\in Z(K)$,
		$\supp M_2$ is a conjugacy class of $\langle\supp M_2\rangle$.
		By Lemmas~\ref{lem:diagonal} and \ref{lem:one-class},
		$Q_1=\B(M_1)$ and $Q_2=\B(M_2)$.
		
		\medskip
		\noindent\textit{The cases $\Gamma_3$.}
		Here $M_1=M(g,\rho)$ with $\rho(g)=-1$ and
		\[
		\epsilon^3=1,\quad \epsilon\ne1,\quad
		g\epsilon g^{-1}=\epsilon^{-1},\quad z,g^2\in Z(K),\qquad
		\supp M_1=\{\epsilon^ig:0\le i<3\}.
		\]
		The support of $M_2$ is $\{z\}$ or $\{\epsilon z,\epsilon^{-1}z\}$.
		The support of $M_1$ is a conjugacy class in $\langle\supp M_1\rangle$,
		and $\langle\supp M_2\rangle$ is abelian. By
		Lemmas~\ref{lem:one-class} and \ref{lem:diagonal},
		$Q_1=\B(M_1)$ and $Q_2=\B(M_2)$. A group degree in $Q_{a,b}$
		has the form $\epsilon^jg^az^b$. If $z_0=\epsilon^jg^az^b$
		is central, then $\epsilon=z_0\epsilon z_0^{-1}=\epsilon^{(-1)^a}$,
		so $a$ is even.
		Then $g^az^b$ is central. Since $g\epsilon^jg^{-1}=\epsilon^{-j}$,
		centrality of $\epsilon^j$ requires $\epsilon^j=1$, so $z_0=g^az^b$.
		In particular, no primitive of total degree at least two has
		bidegree $(1,b)$.
		
		In the cases of \cite[Theorems~8.1 and 8.2]{HVtwo}, let $r=\rho(z)$ and
		$z\cdot-|_{M_2}=s\,\id_{M_2}$. The parameters satisfy $\sigma(\epsilon)s=-1$, $\ord(\sigma(\epsilon))=3$ in \cite[Theorem~8.1]{HVtwo}
		and $s=(r\sigma(g))^{-1}$, $\ord(r\sigma(g))=6$ in \cite[Theorem 8.2]{HVtwo}.
		Since $a$ is even, $z_0=g^az^b$ acts on $M_1$ by $r^b$.
		The subobject $\K w$ centralizes $M_1$, and $z$ acts on
		$Q_{a,b}$ by $r^as^b$. Hence
		\[
		\chi(g)=r^{-b},\qquad \chi(z)=r^as^b,\qquad
		\chi(z_0)=\chi(g)^a\chi(z)^b=s^{b^2}.
		\]
		For $b=1$, $\chi(z_0)=s\ne-1$, so $\Pp(Q)_{a,1}=0$ for $a\ge1$.
		
		In \cite[Theorems~8.3 and 8.4]{HVtwo}, $\dim M_2=2$. The braided adjoint action induces
		\[
		\B(M_1)_a\otimes M_2\twoheadrightarrow\bigl((\ad_c Q_1)(M_2)\bigr)_{a,1}.
		\]
		The Nichols algebra $\B(M_1)$ studied by Milinski and
		Schneider \cite{MS} has Hilbert series
		$H_{\B(M_1)}(t)=(1+t)^2(1+t+t^2)$ \cite[Table~4]{HVtwo}.
		Thus $a=2,4$ are the only positive even degrees to check. Since $\dim\B(M_1)_4=1$,
		$\B(M_1)_4\otimes M_2$ is simple of dimension two.
		For $a=2$, let $v_i=\epsilon^iv_0$ for $0\ne v_0\in(M_1)_g$
		and $i\in\mathbb Z/3\mathbb Z$. By \cite[\S4.1.1]{GV},
		\[
		v_i^2=0,\qquad \sum_i v_iv_{i+1}=\sum_i v_iv_{i-1}=0.
		\]
		In Theorem~8.3, $\epsilon$ acts trivially on $M_2$ and
		\[
		(1+\epsilon+\epsilon^2)\cdot(v_i v_{i\pm1})=\sum_j v_jv_{j\pm1}=0.
		\]
		Thus $1+\epsilon+\epsilon^2$ annihilates
		$\B(M_1)_2\otimes M_2$ and hence $\bigl((\ad_c Q_1)(M_2)\bigr)_{2,1}$. Since
		$\epsilon\in[K,K]$ acts trivially on every one-dimensional
		subobject, $1+\epsilon+\epsilon^2$ acts by $3$ on each
		one-dimensional subobject. In Theorem~8.4, $M_2$ has group
		degree $z$, and
		\[
		\supp\bigl(\B(M_1)_2\otimes M_2\bigr) \subseteq\{\epsilon g^2z,\epsilon^{-1}g^2z\},\qquad
		\{\epsilon g^2z,\epsilon^{-1}g^2z\}\cap Z(K)=\varnothing .
		\]
		Thus
		\[
		\Pp(Q)_{a,1}\cap(\ad_c Q_1)(M_2)=0\qquad(a=2,4).
		\]
		
		\medskip
		For $T$ and $\Gamma_3$, $Q_i=\B(M_i)$ for $i=1,2$,
		$\Pp(Q)_{1,b}=0$ for $b\ge1$ and
		$\Pp(Q)_{a,1}\cap(\ad_c Q_1)(M_2)=0$ for $a\ge1$.
		Thus \eqref{eq:reflection-test} holds at both vertices.
	\end{proof}
	
	\subsection{The reduction}
	
	\begin{proposition}\label{prop:reduction}
		Let $V\in\YD{K}$, where $K=\langle\supp V\rangle$ is finite,
		and let $R$ be a finite-dimensional pre-Nichols algebra of $V$.
		If $R\ne\B(V)$, then $V$ has a braid-indecomposable component
		$W$ such that $W$ is a simple object in $\YD{L}$ and $\langle W\rangle_R\ne\B(W)$, 
		where $L=\langle\supp W\rangle$.
	\end{proposition}
	
	\begin{proof}
		Let $V=\bigoplus_{\alpha\in\mathcal I}V_\alpha$ be a direct
		sum of its braid-indecomposable components, 
		$R_\alpha=\langle V_\alpha\rangle_R$ and
		$K_\alpha=\langle\supp V_\alpha\rangle$. By Lemmas~\ref{lem:Nichols-block-factorization}
		and~\ref{lem:block-factorization},
		\[
		\prod_{\alpha\in\mathcal I}\dim\B(V_\alpha)=\dim\B(V)<\dim R\le\prod_{\alpha\in\mathcal I}\dim R_\alpha.
		\]
		Hence $R_\alpha\ne\B(V_\alpha)$ for some $\alpha\in\mathcal I$.
		By Lemma~\ref{lem:block-action}, $V_\alpha$  is also
		braid-indecomposable in $\YD{K_\alpha}$.
		Replacing $(V,R,K)$ by $(V_\alpha,R_\alpha,K_\alpha)$,
		we may assume that $V$ is braid-indecomposable in $\YD{K}$.
		
		Write $V=\bigoplus_{i=1}^\theta M_i$ with $M_i$ simple in
		$\YD{K}$. Suppose that $\theta\ge2$. By
		Lemma~\ref{lem:multigraded}, we may assume that $R$ is
		multigraded. By Lemmas~\ref{lem:diagonal}
		and~\ref{lem:solvable-rank-two}, $K$ is nonabelian and
		$\theta\ge3$.
		
		By Proposition~\ref{prop:reflection-criterion}, it suffices
		to verify \eqref{eq:reflection-test} at every vertex for
		each multigraded pre-Nichols algebra $Q$ of a tuple
		$N=\bigoplus_{i=1}^\theta N_i$ in the reflection orbit of $V$
		such that $\dim Q=2\dim\B(N)$.
		
		Recall that $N$ is braid-indecomposable,
		$\langle\supp N\rangle=K$ and $\dim\B(N)<\infty$.
		If $N^\sigma$ is of diagonal type for some group $2$-cocycle
		$\sigma$, then $Q^\sigma=\B(N^\sigma)$ by
		Lemma~\ref{lem:diagonal}, a contradiction.
		By Lemmas~\ref{lem:HV-classification} and~\ref{lem:theta-skeletons},
		$\theta=3$ and the skeleton of $N$ is of type
		$\beta'_3$ or $\beta''_3$. Numbering the vertices along
		the path $N_1-N_2-N_3$, we have
		\[
		\supp N_1=\{s_1\}\subseteq Z(K),\qquad |\supp N_2|\le2.
		\]
		Set $K_{ij}=\langle\supp N_i,\supp N_j\rangle$.
		
		Since the elements of a conjugacy class of size at most two
		commute pairwise, $K_{12}$ is abelian. By Lemma~\ref{lem:diagonal}, $Q_{12}=\B(N_1\oplus N_2)$.

		By Schur's lemma, $s_1$ acts by a scalar on each of $N_2$
		and $N_3$. As $K=\langle K_{23},s_1\rangle$, both are
		simple in $\YD{K_{23}}$. Since $N_2\oplus N_3$ is
		braid-indecomposable, it follows by Lemma~\ref{lem:solvable-rank-two} that $Q_{23}=\B(N_2\oplus N_3)$.
		In particular, $Q_i=\B(N_i)$ for $i=1,2,3$.
		Since $N_1$ centralizes $N_3$, Lemmas~\ref{lem:Nichols-block-factorization}
		and~\ref{lem:block-factorization} yield
		\[
		\dim\B(N_1\oplus N_3)\le\dim Q_{13}\le\dim Q_1\dim Q_3=\dim\B(N_1\oplus N_3).
		\]
		Thus $Q_{ij}=\B(N_i\oplus N_j)$ for all $i\ne j$,
		so \eqref{eq:reflection-test} holds at every vertex, which contradicts $R\ne\B(V)$.
	\end{proof}
	
	By Proposition~\ref{prop:reduction}, we may assume that $V$ is
	simple in $\YD{K}$, where $K=\langle\supp V\rangle$ is finite.
	Let $B=\B(V)$.
	
	\begin{lemma}\label{lem:as-line}
		Let $R\ne B$ be a finite-dimensional pre-Nichols algebra of $V$
		and $\pi:R\twoheadrightarrow B$ the canonical projection.
		Replacing $R$ by a graded quotient if necessary, we have
		\begin{equation}\label{eq:as-line}
			\Pp(R)=V\oplus\K z,\qquad \ker\pi=zR,\qquad
			z^2=0,\qquad \dim R=2\dim B,
		\end{equation}
		where $0\ne z\in R_d$, $d\ge3$, and $U=\K z$ is of type
		$(g,\chi)$. Moreover, $g|_V=\lambda\id_V$ for some
		$\lambda\in\K^\times$ with $\lambda^d=\chi(g)=-1$ and
		$\chi(h)=\lambda^{-1}$ for all $h\in\supp V$.
	\end{lemma}
	
	\begin{proof}
		By Lemma~\ref{lem:multigraded} with $\theta=1$, we may assume
		\eqref{eq:double} with $Q=R$, $U\subseteq Z_\ell(R)$,
		$c_{U,U}=-\id$ and $c_{V,U}c_{U,V}=\id$.
		Thus $z^2=m_Rc(z\otimes z)=-z^2$ and
		$\dim R=H_R(1)=2\dim B$.
		
		Write $U=\K_g^\chi$. Since $g\in Z(K)$, Schur's lemma implies
		$g|_V=\lambda\id_V$. For $0\ne x\in V_h$,
		\[
		z\otimes x=c_{V,U}c_{U,V}(z\otimes x)=\lambda\chi(h)z\otimes x,\qquad
		\lambda^d z=g\cdot z=\chi(g)z=-z.\qedhere
		\]
	\end{proof}

	Keep the notation of Lemma~\ref{lem:as-line} in what follows. Let
	$\sigma=g\cdot(-)$ and $\Theta_V=q\id_V$.
	Since $U\subseteq Z_\ell(R)$, we have
	$zr=\sigma(r)z=\lambda^n rz$ for $r\in R_n$.
	As $\Delta_{d,1}(zx)=z\otimes x$ for $x\in V$, multiplication
	induces an isomorphism $U\otimes V\simeq zV=(\ker\pi)_{d+1}$.
	By Lemma~\ref{lem:twist} and Remark~\ref{rem:twist-eigenvalues},
	\begin{equation}\label{eq:as-twist}
		S_R^2|_{R_n}=q^{-n}\Theta_R|_{R_n},\qquad q^d=-1,
	\end{equation}
	where the second equality follows from
	$z=S_R^2(z)=q^{-d}\Theta_R(z)=-q^{-d}z$.
	
	We may assume that $\K=\mathbb C$. Indeed, all the above data
	are defined over a finitely generated subfield $k_0$ of $\K$.
	Fix an embedding $k_0\hookrightarrow\mathbb C$.
	Since scalar extension preserves the ranks of the quantum
	symmetrizers and the dimensions of $\Pp(R)_n$ and
	$\End_{\YD{K}}(V)$, we still have $B=\B(V)$,
	$V$ simple and \eqref{eq:as-line} over $\mathbb C$.
	
	\section{The square of the braided antipode}\label{sec:as-rotation}
	
	Let $A=\bigoplus_{n\ge0}A_n$ be a locally finite connected
	graded braided bialgebra in $\YD{K}$. For $n\ge1$, set
	\[
	X_n=\left\{\sum_{j=1}^n[x_j]\in\operatorname{Sym}^n\mathbb C
	\ \bigg|\ \sum_{j=1}^n x_j=0\right\},
	\]
	where $[x]$ denotes the divisor of degree one supported at $x$.
	We endow $\operatorname{Sym}^n\mathbb C$ with the stratification
	by multiplicities and $X_n$ with the induced stratification.
	
	We write $D^b_c$ for the bounded derived category of
	constructible complexes and use the middle perversity
	\cite[\S\S2.3, 2.7, 5.3]{dCM}. The convention for shifts is
	$H^j(F[r])=H^{j+r}(F)$. Denote by $\underline W$ the
	constant sheaf with fiber $W$ and by $\boxtimes$ the external
	tensor product. Since $\YD{K}$ is semisimple, sheaves with
	coefficients in $\YD{K}$ may be treated on the multiplicity
	spaces of the simple objects, cf.~\cite[\S1.4]{KS}.
	
	\subsection{Perverse sheaves on symmetric products}
	
	Translation induces a stratified isomorphism
	\[
	\mathbb C\times X_n\xrightarrow{\sim}\operatorname{Sym}^n\mathbb C,
	\qquad \Big(s,\sum_j[x_j]\Big)\longmapsto\sum_j[x_j+s].
	\]
	Under this identification, the equivalence
	\cite[(5.1.1)]{KS} sends a perverse sheaf $F$ on $X_n$ to
	$\widetilde F=\underline{\mathbb C}[1]\boxtimes F$.
	Let $\mathcal F_n(A)$ be the perverse sheaf associated to $A$
	by \cite[Theorem~3.3.1]{KS} and  
	$\mathcal L_n(A)=\mathcal F_n(A)|_{X_n}[-1]$.
	Thus $\mathcal F_n(A)\simeq
	\underline{\mathbb C}[1]\boxtimes\mathcal L_n(A)$.
	
	For an ordered partition $\alpha=(n_1,\ldots,n_r)$ of $n$,
	written $\alpha\models n$, put
	$A_\alpha=A_{n_1}\otimes\cdots\otimes A_{n_r}$ and denote by
	$\Delta_\alpha:A_n\to A_\alpha$ the corresponding component
	of the iterated coproduct.
	
	We use the description of perverse sheaves on
	$\operatorname{Sym}^n\mathbb C$ in
	\cite[\S1B and Theorem~1.3]{PROB}, with objects indexed by
	all ordered partitions of $n$. For a perverse sheaf $F$ on
	$X_n$, denote by $F_\alpha$ the value at $\mathbf a_\alpha$
	of the functor corresponding to $\widetilde F$.
	The functors $F\mapsto F_\alpha$ are exact and jointly faithful.
	
	Let $p,q\ge1$ with $p+q=n$ and let $D_1,D_2$ be disjoint
	open disks with centers $s_1<s_2$ on the real axis.
	Let
	$b:\operatorname{Sym}^p D_1\times\operatorname{Sym}^q D_2\hookrightarrow\operatorname{Sym}^n\mathbb C$
	be the addition of divisors.
	Under the restriction equivalence of \cite[Remark~1.4]{PROB},
	$b^*\widetilde F$ corresponds to precomposition with the
	tensor product functor. On ordered partitions,
	\[
	(\beta,\gamma)\longmapsto F_{\beta\Vert\gamma},\qquad \beta\models p,\quad\gamma\models q,
	\]
	where $\beta\Vert\gamma$ denotes concatenation.
	
	\begin{proposition}[Kapranov--Schechtman]\label{prop:localization}
		\begin{enumerate}
			\item[(i)]For $\alpha\models n$, $\mathcal L_n(A)_\alpha\simeq A_\alpha$.
			With the conventions of Remark~\ref{rem:localization-arrows},
			the product, coproduct and braid arrows act by
			$m_{a,b}$, $\Delta_{a,b}$ and $c_{A_a,A_b}$,
			respectively, with the identity on the remaining factors.
			
			Let $\iota:\operatorname{Sym}^n\mathbb R
			\hookrightarrow\operatorname{Sym}^n\mathbb C$
			be the inclusion. Then $\iota^!\mathcal F_n(A)$ is
			concentrated in degree zero, and the generalization
			from $(n)$ to $\alpha$ is
			$\Delta_\alpha:A_n\to A_\alpha$
			\cite[Proposition~2.3.1 and Theorem~3.3.1(b),(c)]{KS}.
			By \cite[Definition~3.2.5 and Theorem~3.3.1]{KS},
			\[
			b^*\mathcal F_n(A)\simeq\mathcal F_p(A)|_{\operatorname{Sym}^p D_1}
			\boxtimes\mathcal F_q(A)|_{\operatorname{Sym}^q D_2}.
			\]
			
			\item[(ii)] Let $\xi=\sum_{j=1}^r n_j[x_j]$ with
			$x_1,\ldots,x_r$ distinct.
			The stalk $\mathcal F_n(A)_\xi$ is quasi-isomorphic
			to the tensor product of the bar complexes of $A$
			in internal degrees $n_1,\ldots,n_r$, with $A_{n_j}$
			in cohomological degree $-1$ in the $j$-th factor
			\cite[Theorem~3.3.1(d) and Proposition~4.2.9]{KS}.
			In particular, for $i:\{0\}\hookrightarrow X_n$,
			\[
			H^0i^*\mathcal L_n(A)\simeq H^{-1}(\mathcal F_n(A)_{n[0]})\simeq A_n/(A_+^2)_n.
			\]
			
			\item[(iii)] Let $j:X_n^\circ\hookrightarrow X_n$
			be the inclusion of the open stratum and $\mathcal V_n$
			the local system with fiber $V^{\otimes n}$ and
			braid operators $-c_i$.
			By \cite[Remark~3.3.2 and Theorem~3.3.3]{KS},
			\[
			\mathcal L_n(\B(V))\simeq j_{!*}(\mathcal V_n[n-1]),
			\qquad
			\mathcal L_n(\Sh(V))\simeq Rj_*(\mathcal V_n[n-1]),
			\]
			where $j_{!*}$ denotes intermediate extension.
		\end{enumerate}
	\end{proposition}
	For a morphism $f:F\to F'$ of perverse sheaves on $X_n$,
	write $f_\alpha:F_\alpha\to F'_\alpha$ for its evaluation
	at $\alpha$. If $F=i_*W$, where $i:\{0\}\hookrightarrow X_n$,
	then $F_{(n)}\simeq W$ and $F_\alpha=0$ for $\alpha\ne(n)$.
	
	\begin{remark}\label{rem:localization-arrows}
		Under the equivalence of \cite[\S\S4A, 4C]{PROB},
		$F_\alpha$ is the value of the corresponding functor at
		$D_\alpha=\operatorname{diag}(n_1,\ldots,n_r)$.
		Successive contractions of the first two rows reduce
		$D_\alpha$ to the row $(n_1,\ldots,n_r)$.
		Each contraction is an isomorphism since the two rows
		have disjoint supports \cite[\S3A]{PROB}.
		The identification is natural in $F$.
		
		In the Cousin complex of $\mathcal F_n(A)$, a horizontal
		splitting acts by coproducts and a vertical contraction
		by products in column order
		\cite[\S4.1 and Proposition~4.2.2]{KS}.
		For vertical contractions we omit the incidence signs,
		as in \cite[(3.3) and \S4B]{MB}.
		
		For $a,b\ge1$, the product and coproduct arrows are
		represented by
		\[
		\begin{aligned}
			D_{(a,b)}&\xleftarrow{\sim}\begin{pmatrix}a\\ b\end{pmatrix}\longrightarrow(a+b),\\
			(a+b)&\longrightarrow(a,b)\xleftarrow{\sim}D_{(a,b)},
		\end{aligned}
		\]
		respectively \cite[\S4A]{PROB}.
		On $\mathcal L_{a+b}(A)$ these maps are
		$m_{a,b}$ and $\Delta_{a,b}$.
		
		For the braid arrow $c^F_{a,b}$ we use the composite
		\[
		D_{(a,b)}\xleftarrow{\sim}\begin{pmatrix}a\\ b\end{pmatrix}
		\xrightarrow{\sim}\begin{pmatrix}0&a\\ b&0\end{pmatrix}
		\xrightarrow{\sim}(b,a)\xleftarrow{\sim}D_{(b,a)},
		\]
		with the left-pointing arrows inverted.
		In the notation of \cite[\S3D]{PROB}, this is
		$R_{[b],[a]}^{-1}$.
		In row order, the first, second and fourth arrows act
		by the identity on the corresponding tensor products.
		For the third arrow, the term of \cite[(2.9)]{PROB}
		indexed by $\left(\begin{smallmatrix}0&a\\b&0\end{smallmatrix}\right)$
		is
		\[
		(m_{0,b}\otimes m_{a,0})(\id\otimes c_{A_a,A_b}\otimes\id)(\Delta_{0,a}\otimes\Delta_{b,0})=c_{A_a,A_b},
		\]
		since $A_0=\K$.
		The partial maps act as the identity on the remaining
		tensor factors.
		
		For the ordered disks $D_1,D_2$, the equality
		$D_{\beta\Vert\gamma}=D_\beta\oplus D_\gamma$
		identifies evaluation at $(\beta,\gamma)$ under
		factorization with evaluation at $\beta\Vert\gamma$
		\cite[Remark~1.4]{PROB}, \cite[\S4.3B]{KS}.
	\end{remark}
	
	\begin{definition}\label{def:rotation}
		Let $M_F$ denote the automorphism of a perverse sheaf $F$
		on $X_n$ or $\operatorname{Sym}^n\mathbb C$ induced by
		the rotation $\rho_t(x)=e^{2\pi\mathrm i t}x$, $0\le t\le1$.
		Write $M=M_F$ when $F$ is understood and set
		$M_n(A)=(M_{\mathcal L_n(A)})_{(n)}\in\End_{\YD{K}}(A_n)$.
		
		At a crossing of two imaginary parts, label the points
		$1,2$ in increasing order of their real parts.
		The crossing is positive if the order of the imaginary
		parts changes from $(2,1)$ to $(1,2)$.
		
		For $m\ge1$ and $\alpha=(n_1,\ldots,n_r)\models n$, set
		\[
		Q_m=Q_m(A)=A_m/(A_+^2)_m,\qquad
		Q_\alpha=\bigotimes_{j=1}^r Q_{n_j},\qquad
		p_\alpha=\bigotimes_{j=1}^r p_{n_j},
		\]
		where $p_m:A_m\twoheadrightarrow Q_m$ is the canonical
		projection. Let $T_\alpha\in\End_{\YD{K}}(Q_\alpha)$
		be the action of the positive full twist
		$(\sigma_1\cdots\sigma_{r-1})^r$ by the braiding $c$.
		For $r=1$, put $T_\alpha=\id$.
	\end{definition}
	
	Let $C^\bullet(F)$ denote the Cousin complex of a perverse
	sheaf $F$ on $\operatorname{Sym}^n\mathbb C$
	\cite[Proposition~2.3.7]{KS}.
	The rows are ordered by increasing imaginary part and the
	entries in each row by increasing real part.
	The contraction of rows $j$ and $j+1$ carries the sign
	$(-1)^{j-1}$.
	\begin{lemma}\label{lem:evaluation-stalk}
		Let $\alpha=(n_1,\ldots,n_r)\models n$ and
		$\xi=\sum_{j=1}^r n_j[z_j]$, where
		$\operatorname{Re}z_1<\cdots<\operatorname{Re}z_r$
		and $\operatorname{Im}z_1<\cdots<\operatorname{Im}z_r$.
		Then $H^{-r}(\mathcal F_n(A)_\xi)\simeq Q_\alpha$.
		For every $f\in\End(\mathcal L_n(A))$,
		\begin{equation}\label{eq:as-stalk}
			H^{-r}(\widetilde f_\xi)p_\alpha=p_\alpha f_\alpha.
		\end{equation}
	\end{lemma}
	
	\begin{proof}
		Put $C^\bullet=C^\bullet(\mathcal F_n(A))$.
		Since the $z_j$ have distinct imaginary parts,
		$C^{-s}_\xi=0$ for $s<r$. In degree $-r$ the only
		contingency matrix is $\operatorname{diag}(n_1,\ldots,n_r)$.
		Hence $C^{-r}_\xi=A_\alpha$ and
		$C^{-r}(\widetilde f)_\xi=f_\alpha$
		by \cite[\S4B, Proposition~4.4]{MB} and
		\cite[\S4C]{PROB}.
		
		Choose open disks $D_j$ centered at $z_j$ such that
		$\operatorname{Im}u<\operatorname{Im}v$ for
		$u\in D_j$, $v\in D_{j+1}$.
		By \cite[Proposition~4.2.8]{KS}, $C^\bullet_\xi$
		is the tensor product of the bar complexes of $A$
		in degrees $n_1,\ldots,n_r$. Thus
		\[
		\operatorname{im}(d^{-r-1}_\xi)=\sum_{j=1}^r A_{n_1}\otimes\cdots\otimes
		(A_+^2)_{n_j}\otimes\cdots\otimes A_{n_r}=\ker p_\alpha.
		\]
		Consequently, $H^{-r}(C^\bullet_\xi)\simeq Q_\alpha$
		with quotient map $p_\alpha$.
		Equation~\eqref{eq:as-stalk} follows from the functoriality
		of the Cousin complex.
	\end{proof}
	
	\begin{lemma}\label{lem:as-cuts}
		For every $\alpha\models n$,
		\begin{equation}\label{eq:as-cuts}
			p_\alpha\Delta_\alpha M_n=T_\alpha p_\alpha\Delta_\alpha,
		\end{equation}
		where $M_n=M_n(A)$.
	\end{lemma}
	
	\begin{proof}
		Let $\xi=\sum_{j=1}^r n_j[z_j]$ be as in
		Lemma~\ref{lem:evaluation-stalk}. Write
		$M_\alpha=(M_{\mathcal L_n(A)})_\alpha$ and denote by
		$m_\xi$ the monodromy of $H^{-r}(\mathcal F_n(A)_\xi)$
		along $t\mapsto\rho_t(\xi)$.
		Since $\mathcal F_n(A)\simeq
		\underline{\mathbb C}[1]\boxtimes\mathcal L_n(A)$,
		we have $M_{\mathcal F_n(A)}=\widetilde{M_{\mathcal L_n(A)}}$.
		By Proposition~\ref{prop:localization}(i) and
		Lemma~\ref{lem:evaluation-stalk},
		\[
		M_\alpha\Delta_\alpha=\Delta_\alpha M_n,\qquad
		m_\xi p_\alpha=p_\alpha M_\alpha.
		\]
		It remains to prove that $m_\xi=T_\alpha$.
		
		Choose the $z_j$ so that no two crossings occur
		simultaneously. Between consecutive crossings the
		identification of the stalk cohomology with the tensor
		product of the $Q_{n_j}$ in increasing order of imaginary
		parts is constant. At a crossing, the two points involved
		and the remaining points lie in pairwise vertically
		disjoint neighborhoods, with the two crossing points
		in the same neighborhood. By
		\cite[Proposition~4.2.8]{KS}, it suffices to compute
		the monodromy for two points.
		
		Let $\eta=a[u]+b[v]$, where
		$\operatorname{Re}u<\operatorname{Re}v$ and
		$\operatorname{Im}u=\operatorname{Im}v$.
		Put $C^\bullet=C^\bullet(\mathcal F_{a+b}(A))$.
		By \cite[Propositions~4.1.12 and~4.2.5]{KS},
		\[
		C^{-2}_\eta=\bigoplus_{\mathbf m}A_{m_{11}}\otimes A_{m_{12}}\otimes A_{m_{21}}\otimes A_{m_{22}},\qquad
		C^{-1}_\eta=A_a\otimes A_b,
		\]
		where $\mathbf m=(m_{ij})\in\N^{2\times2}$ has column
		sums $a,b$ and positive row sums. Write
		$m_{p,q}:A_p\otimes A_q\to A_{p+q}$ for multiplication.
		By \cite[(4.2.4) and the proof of Proposition~4.2.2]{KS},
		the restriction of $d^{-2}_\eta$ to the summand indexed
		by $\mathbf m$ is
		\[
		(m_{m_{11},m_{21}}\otimes m_{m_{12},m_{22}})
		(\id\otimes c_{A_{m_{12}},A_{m_{21}}}\otimes\id).
		\]
		
		If either column has two positive entries, the image
		of this map lies in $\ker(p_a\otimes p_b)$.
		The remaining matrices are
		\[
		\mathbf m_+=\begin{pmatrix}a&0\\0&b\end{pmatrix},
		\qquad
		\mathbf m_-=\begin{pmatrix}0&b\\a&0\end{pmatrix}.
		\]
		Denote the corresponding projections by $\pi_+$ and
		$\pi_-$. Since $A_0=\K$, we obtain
		\[
		(p_a\otimes p_b)d^{-2}_\eta=(p_a\otimes p_b)\pi_++c_{Q_b,Q_a}(p_b\otimes p_a)\pi_-.
		\]
		
		Let $\eta_+$ and $\eta_-$ be small displacements of $\eta$
		with the imaginary parts in the orders $(1,2)$ and $(2,1)$,
		respectively, preserving both multiplicities.
		In degree $-2$ the generalization maps to $\eta_\pm$
		are $\pi_\pm$. Indeed, each displacement lies in the
		component indexed by $\mathbf m_\pm$, and the restriction
		of the direct image to that component is evaluation
		on its minimal face
		\cite[Propositions~4.1.12 and~4.1.14]{KS}.
		
		Since $\eta,\eta_+,\eta_-$ belong to the same multiplicity
		stratum, the induced maps
		\[
		g_+:H^{-2}(C^\bullet_\eta)\xrightarrow{\sim}Q_a\otimes Q_b,
		\qquad
		g_-:H^{-2}(C^\bullet_\eta)\xrightarrow{\sim}Q_b\otimes Q_a
		\]
		are isomorphisms by \cite[Proposition~4.2.9]{KS}.
		Restricting $(p_a\otimes p_b)d^{-2}_\eta$ to
		$\ker d^{-2}_\eta$ and passing to cohomology, we obtain
		\begin{equation}\label{eq:as-crossing}
			g_++c_{Q_b,Q_a}g_-=0.
		\end{equation}
		Thus the positive crossing acts by
		$g_+g_-^{-1}=-c_{Q_b,Q_a}$.
		
		During each half-turn every pair of points crosses
		exactly once, with positive sign. The resulting braid
		is the positive full twist $(\sigma_1\cdots\sigma_{r-1})^r$.
		Since $(-1)^{r(r-1)}=1$, we have $m_\xi=T_\alpha$.
		Consequently,
		\[
		p_\alpha\Delta_\alpha M_n
		=p_\alpha M_\alpha\Delta_\alpha
		=m_\xi p_\alpha\Delta_\alpha
		=T_\alpha p_\alpha\Delta_\alpha.\qedhere
		\]
	\end{proof}
	
	\subsection{The action of the full twist}
	
	For a locally finite connected graded braided bialgebra $A$
	and $n\ge1$, put
	\[
	\Psi_n(A):A_n\longrightarrow\bigoplus_{\alpha\models n}Q_\alpha(A),
	\qquad x\longmapsto(p_\alpha\Delta_\alpha(x))_{\alpha\models n}.
	\]
	
	Let $\mathscr C$ be the category of pairs $(X,J_X)$, where
	$X$ is an $\N$-graded object in $\YD{K}$ and $J_X$ is a
	graded automorphism of $X$ in $\YD{K}$. A morphism
	$f:(X,J_X)\to(Y,J_Y)$ is a graded morphism in $\YD{K}$
	satisfying $fJ_X=J_Yf$. Set
	\[
	J_{X\otimes Y}=J_X\otimes J_Y,\qquad
	\widetilde c_{X,Y}(x\otimes y)=c_{X,Y}(J_X^b x\otimes y),\quad y\in Y_b.
	\]
	The hexagon identities follow from
	$J_X^{a+b}=J_X^aJ_X^b$ and
	$J_{X\otimes Y}^a=J_X^a\otimes J_Y^a$.
	Thus $\mathscr C$ is a braided abelian category with
	biexact tensor product.
	
	For $m\ge0$, put
	\[
	W_m=A_+\otimes\K[t]/(t^{m+1}),\qquad
	C_m=T^c(W_m),\qquad L_m=(C_m)_+,\qquad F_m=T(L_m),
	\]
	where $t$ has degree zero and trivial $K$-action and coaction.
	Define $J_{W_m}(x\otimes f)=x\otimes(1+t)f$.
	All tensor powers carry the diagonal action of $J$.
	
	Identify $C_m=\K1\oplus L_m$ with its image in $F_m$.
	The deconcatenation coproduct of $C_m$ extends uniquely
	to an algebra map
	$\Delta:F_m\to F_m\underline{\otimes}F_m$,
	where the braided tensor product is taken with respect to
	$\widetilde c$. Coassociativity follows from that of $C_m$,
	since $L_m$ generates $F_m$. With the canonical augmentation,
	$F_m$ is a connected graded braided bialgebra in $\mathscr C$.
	Truncation induces surjective morphisms of graded braided
	bialgebras $F_{m+1}\twoheadrightarrow F_m$.
	
	\begin{lemma}\label{lem:permuted-variables}
		Let $E$ be a finite-dimensional vector space,
		$\mathbf t=(t_1,\ldots,t_k)$ and
		$\mathbf s=(s_1,\ldots,s_k)$.
		Let $\mathbb S_k$ act on the variables by
		$\pi(t_j)=t_{\pi(j)}$ and $\pi(s_j)=s_{\pi(j)}$,
		trivially on $E$.
		Suppose that $B_\pi\in\End_\K(E)[\mathbf s]$ satisfies
		$B_\pi(0)=\delta_{\pi,\id}\id_E$ for all $\pi\in\mathbb S_k$.
		Then the $\K$-linear map
		\[
		E[[\mathbf t]]\longrightarrow E[[\mathbf t]],\qquad v\longmapsto\sum_{\pi\in\mathbb S_k}B_\pi(1+\mathbf t)\pi(v)
		\]
		is injective.
	\end{lemma}
	
	\begin{proof}
		Let $v$ belong to the kernel. Applying
		$\tau\in\mathbb S_k$ and putting $\rho=\tau\pi$, we obtain
		\[
		\sum_{\rho\in\mathbb S_k}(\tau B_{\tau^{-1}\rho})(1+\mathbf t)\rho(v)=0.
		\]
		Relative to a basis of $E$, put
		\[
		D(\mathbf s)=\big((\tau B_{\tau^{-1}\rho})(\mathbf s)\big)_{\tau,\rho\in\mathbb S_k}.
		\]
		Since $D(0)=I$, we have $\det D(\mathbf s)\ne0$.
		The substitution $s_j\mapsto1+t_j$ defines an embedding
		$\K[\mathbf s]\hookrightarrow\K[[\mathbf t]]$.
		Hence $D(1+\mathbf t)$ is invertible over the fraction
		field of $\K[[\mathbf t]]$. Thus $\rho(v)=0$ for all
		$\rho\in\mathbb S_k$, in particular $v=0$.
	\end{proof}
	
	\begin{lemma}\label{lem:limit}
		For every $n\ge1$, the map
		$\varprojlim_m\Psi_n(F_m)$ is injective.
	\end{lemma}
	
	\begin{proof}
		All inverse limits are taken in vector spaces.
		Since $F_m=T(L_m)$, the canonical projection
		$(F_m)_+\twoheadrightarrow (F_m)_+/(F_m)_+^2$
		is the projection onto $L_m$. Hence
		\[
		(F_m)_n=\bigoplus_{r=1}^n(L_m^{\otimes r})_n\simeq\bigoplus_{\alpha\models n}Q_\alpha(F_m).
		\]
		With respect to the decomposition by word length, write
		$\Psi_n(F_m)=(\Psi_{s,r}^{(m)})_{1\le s,r\le n}$.
		
		Let $u_1,\ldots,u_r\in L_m$ be nonempty tensors in $W_m$.
		In the iterated coproduct of $u_1\cdots u_r$, each $u_i$
		contributes at least one nonempty tensor.
		The projection onto $L_m^{\otimes s}$ annihilates every
		term unless each tensor factor contains exactly one
		nonempty tensor. Thus $\Psi_{s,r}^{(m)}=0$ for $s<r$.
		For $s=r$, no $u_i$ is split, and the surviving terms
		are indexed by $\mathbb S_r$. Consequently,
		\[
		\Psi_{r,r}^{(m)}=\left.\sum_{\sigma\in\mathbb S_r}\widetilde c_\sigma\right|_{(L_m^{\otimes r})_n}.
		\]
		Since truncation preserves word length, it suffices to
		prove that $\varprojlim_m\Psi_{r,r}^{(m)}$ is injective
		for $1\le r\le n$.
		
		Fix $r\le k\le n$. Denote by $(L_m^{\otimes r})_{n,k}$
		the subspace of degree $n$ with a total of $k$ tensor
		factors from $W_m$. This subspace is invariant under
		$\widetilde c_\sigma$ for all $\sigma\in\mathbb S_r$.
		Put
		\[
		E=\bigoplus_{\substack{\beta\models k\\\ell(\beta)=r}}(A_+^{\otimes k})_n,
		\]
		where $\ell(\beta)$ denotes the number of parts of $\beta$.
		The summand indexed by $\beta=(b_1,\ldots,b_r)$ corresponds
		to $W_m^{\otimes b_1}\otimes\cdots\otimes W_m^{\otimes b_r}$
		in $L_m^{\otimes r}$. Hence
		\[
		(L_m^{\otimes r})_{n,k}\simeq E\otimes_\K\frac{\K[t_1,\ldots,t_k]}{(t_1^{m+1},\ldots,t_k^{m+1})},
		\qquad
		\varprojlim_m(L_m^{\otimes r})_{n,k}\simeq E[[\mathbf t]].
		\]
		
		Put $s_j=1+t_j$. Consider two adjacent blocks, the first
		consisting of the tensor factors indexed by $I$ and the
		second of total degree $b$. The braiding $\widetilde c$
		acts by multiplication by $\prod_{j\in I}s_j^b$,
		followed by the original braiding $c$ and the corresponding
		permutation of the variables. Since $b\ge1$, every
		nontrivial positive braid contributes a monomial of
		positive degree in $\mathbf s$.
		
		Thus the restriction of $\varprojlim_m\Psi_{r,r}^{(m)}$
		to $E[[\mathbf t]]$ has the form
		\[
		v\longmapsto\sum_{\pi\in\mathbb S_k}B_\pi(1+\mathbf t)\pi(v),\qquad
		B_\pi\in\End_\K(E)[\mathbf s],\quad
		B_\pi(0)=\delta_{\pi,\id}\id_E.
		\]
		Indeed, the constant term comes only from
		$\widetilde c_{\id}=\id$.
		Since $A$ is locally finite, $\dim E<\infty$.
		The assertion follows from
		Lemma~\ref{lem:permuted-variables}.
	\end{proof}
	
	\begin{proposition}\label{prop:as-rotation}
		For every $n\ge1$,
		\begin{equation}\label{eq:as-rotation}
			M_n(A)=S_A^2|_{A_n}.
		\end{equation}
	\end{proposition}
	
	\begin{proof}
		Regard $A$ as a graded braided bialgebra in $\mathscr C$
		by placing $A_j$ in degree $j$ and taking $J_A=\id_A$.
		Since $\widetilde c=c$ on objects with trivial automorphism,
		the Cousin complex of $A$ and the action of the full
		rotation are unchanged.
		
		For a locally finite connected graded braided bialgebra
		$H$ in $\mathscr C$, set $D_n(H)=M_n(H)-S_H^2|_{H_n}$.
		For any morphism $f:H\to H'$ of graded braided bialgebras,
		the morphism $\mathcal L_n(f)$ commutes with the full
		rotation and has evaluation $f_n$ at $(n)$. Hence
		\begin{equation}\label{eq:rotation-naturality}
			f_nD_n(H)=D_n(H')f_n.
		\end{equation}
		
		Let $w_r$ be the longest element of $\mathbb S_r$ and
		$\Delta^{[r]}:H\to H^{\otimes r}$ the iterated coproduct.
		By induction on $r$, the identity
		$\Delta S_H=(S_H\otimes S_H)\widetilde c\Delta$
		implies
		\[
		\Delta^{[r]}S_H=S_H^{\otimes r}\widetilde c_{w_r}\Delta^{[r]},
		\qquad
		\Delta^{[r]}S_H^2=(S_H^2)^{\otimes r}\widetilde c_{w_r}^2\Delta^{[r]}.
		\]
		Since $\widetilde c_{w_r}^2$ is the positive full twist
		and $S_H(a)\equiv-a\pmod{H_+^2}$ for $a\in H_+$,
		for $\alpha=(n_1,\ldots,n_r)\models n$ we have
		\[
		p_\alpha\Delta_\alpha S_H^2=T_\alpha p_\alpha\Delta_\alpha=p_\alpha\Delta_\alpha M_n(H),
		\]
		where the last equality follows from the proof of
		Lemma~\ref{lem:as-cuts} with $\widetilde c$ in place of $c$.
		Hence $\Psi_n(H)D_n(H)=0$.
		
		In particular, $\Psi_n(F_m)D_n(F_m)=0$ for all $m\ge0$.
		By \eqref{eq:rotation-naturality}, for
		$(v_m)_m\in\varprojlim_m(F_m)_n$,
		\[
		\big(D_n(F_m)v_m\big)_m\in\ker\big(\varprojlim_m\Psi_n(F_m)\big)=0,
		\]
		where the last equality follows from Lemma~\ref{lem:limit}.
		Since the transition maps are surjective, so is
		$\varprojlim_m(F_m)_n\to(F_0)_n$. Hence $D_n(F_0)=0$.
		
		Define $\gamma:A\to C_0=T^c(A_+)$ by
		\[
		\gamma(1)=1,\qquad
		\gamma(a)=\sum_{\alpha\models d}\Delta_\alpha(a),
		\quad a\in A_d,\quad d\ge1.
		\]
		By coassociativity and the definition of deconcatenation,
		$\Delta_{C_0}\gamma=(\gamma\otimes\gamma)\Delta_A$.
		Since $\Delta_{(d)}=\id_{A_d}$, $\gamma$ is injective.
		
		Let $P=\langle\gamma(A_+)\rangle_{F_0}$.
		Then $P$ is a graded subbialgebra of $F_0$.
		As $\gamma(A_+)\subseteq L_0$ and $F_0=T(L_0)$, $P$ is
		freely generated by $\gamma(A_+)$.
		The algebra epimorphism $\varphi:P\twoheadrightarrow A$
		defined by $\varphi\gamma(a)=a$ for $a\in A_+$
		preserves the coproduct on generators and hence is a
		graded bialgebra homomorphism.
		
		For the inclusion $\iota:P\hookrightarrow F_0$,
		\eqref{eq:rotation-naturality} implies
		\[
		\iota_nD_n(P)=D_n(F_0)\iota_n=0,\qquad
		D_n(A)\varphi_n=\varphi_nD_n(P).
		\]
		Since $\iota_n$ is injective and $\varphi_n$ is surjective,
		$D_n(A)=0$.
	\end{proof}
	
	\section{Extensions in degrees \texorpdfstring{$d$ and $d+1$}{d and d+1}}
	\label{sec:as-extension}
	
	\subsection{Restriction to a normal slice}\label{subsec:as-slice}
	
	Let $i:\{0\}\hookrightarrow X_n$ denote the inclusion of the origin.
	Write $P_n=\mathcal L_n(B)$ and $W=U\otimes V$.
	On $X_d$ put $\delta=i_*U$.
	Let
	\[
	a:\mathbb A^1\longrightarrow X_{d+1},\qquad
	s\longmapsto d[s]+[-ds],\qquad C=a_*\underline W[1].
	\]
	Put $Z=a(\mathbb A^1)$ and $Z^\circ=Z\setminus\{0\}$.
	Since $d>1$, $a$ is injective. The second power sum pulls back
	to $d(d+1)s^2$, so $a$ is finite. In particular, $a$ is a
	homeomorphism onto $Z$ in the analytic topology.
	
	The map
	\[
	\nu:X_d\times\mathbb A^1\longrightarrow X_{d+1},\qquad\Big(\sum_j[x_j],s\Big)\longmapsto\sum_j[x_j+s]+[-ds]
	\]
	is \'etale at $(0,s)$ for $s\ne0$, since $-ds$ has multiplicity
	one in $a(s)$. In this chart $Z$ is locally
	$\{0\}\times\mathbb A^1$. For $s\ne0$ put $\nu_s=\nu(-,s)$ and
	$\operatorname{res}_s F=\nu_s^*F[-1]$ as a germ at $0$.
	
	Fix $s_0<0$ and disjoint disks centered at $s_0$ and $-ds_0$,
	in this order. Write $\operatorname{res}=\operatorname{res}_{s_0}$.
	By Proposition~\ref{prop:localization}(i), near $(0,s_0)$,
	\[
	\nu^*\mathcal L_{d+1}(A)\simeq\mathcal L_d(A)\boxtimes\underline V[1]\quad(A_1=V),
	\qquad
	\nu^*C\simeq\delta\boxtimes\underline V[1].
	\]
	
	\begin{lemma}\label{lem:as-extensions}
		The projection $\pi:R\twoheadrightarrow B$ induces exact sequences
		of perverse sheaves
		\begin{equation}\label{eq:as-extension}
			0\longrightarrow\delta\longrightarrow\mathcal L_d(R)\longrightarrow P_d\longrightarrow0,
		\end{equation}
		\[
		0\longrightarrow C\longrightarrow\mathcal L_{d+1}(R)\longrightarrow P_{d+1}\longrightarrow0.
		\]
		Let $e$ and $e'$ be their respective classes.
		Then $e\ne0$ and $\operatorname{res}_s e'=e\otimes\id_V$
		under the factorization isomorphisms transported along any
		path from $s_0$ to $s$ in $\mathbb C^\times$.
	\end{lemma}
	
	\begin{proof}
		Put $\pi_j=\pi|_{R_j}$ and $E_n=\ker\mathcal L_n(\pi)$.
		For every $\alpha=(n_1,\ldots,n_r)\models n$,
		$\mathcal L_n(\pi)_\alpha=\bigotimes_j\pi_{n_j}$ is surjective.
		Since the evaluations are exact and jointly faithful,
		$\mathcal L_n(\pi)$ is an epimorphism.
		
		For $j<d$, $\mathcal L_j(\pi)$ is an isomorphism.
		Factorization over disjoint disks therefore implies
		$\supp E_d\subseteq\{0\}$ and $\supp E_{d+1}\subseteq Z$.
		As $(E_d)_{(d)}=\ker\pi_d=U$, we have $E_d\simeq\delta$.
		Since $R$ is generated by $V$,
		$H^0i^*\mathcal L_d(R)=R_d/(R_+^2)_d=0$
		by Proposition~\ref{prop:localization}(ii).
		Thus \eqref{eq:as-extension} does not split.
		
		Let $E=E_{d+1}$. The only nonzero evaluations of $E$ are
		\[
		E_{(d,1)}=U\otimes V,\qquad E_{(1,d)}=V\otimes U,\qquad
		E_{(d+1)}=zV.
		\]
		Since $\Delta_{d,1}(zx)=z\otimes x$ for $x\in V$, the maps
		$m_R:U\otimes V\to zV$ and $\Delta_{d,1}:zV\to U\otimes V$
		are inverse isomorphisms. Injectivity of $\Delta_{d,1}$ excludes
		nonzero subobjects of $E$ supported at $0$, and surjectivity
		of $m_R$ excludes nonzero quotients supported at $0$.
		
		Since $Z^\circ$ is a one-dimensional stratum,
		$E|_{Z^\circ}\simeq\mathscr E[1]$ for a local system $\mathscr E$.
		Let $\phi_0:\mathscr E_{a(s_0)}\xrightarrow{\sim}W$ be the
		identification induced by factorization at $s_0$.
		By Proposition~\ref{prop:as-rotation}, for $x\in V$,
		\[
		(M_E)_{(d+1)}(zx)=S_R^2(zx)=m_Rc_{V,U}c_{U,V}(z\otimes x)=zx.
		\]
		By naturality of $\Delta_{d,1}$ and $c_{U,V}$, the rotation
		also acts trivially on $E_{(d,1)}$ and $E_{(1,d)}$.
		Hence $M_E=\id_E$. On $\mathscr E_{a(s_0)}$ the full
		rotation is the monodromy along $t\mapsto a(e^{2\pi\mathrm i t}s_0)$,
		a generator of $\pi_1(Z^\circ,a(s_0))$.
		Thus $\phi_0$ extends uniquely to
		$\mathscr E\simeq\underline W_{Z^\circ}$.
		
		As $a$ is a homeomorphism onto $Z$, we have
		$i^*C\simeq W[1]$ and $i^!C\simeq W[-1]$.
		Thus both $E$ and $C$ are intermediate extensions of
		$\underline W_{Z^\circ}[1]$ \cite[\S2.7]{dCM}.
		Fix the unique isomorphism $E\simeq C$ extending $\phi_0$.
		
		Let $\gamma$ be a path from $s_0$ to $s$ in $\mathbb C^\times$
		and let $\tau_\gamma$ denote parallel transport in $\mathscr E$
		along $a\circ\gamma$. Move the ordered disks with centers
		$\gamma(t)$ and $-d\gamma(t)$, shrinking them if necessary.
		By naturality of factorization, the isomorphisms
		$\Phi_\gamma^A:\operatorname{res}_s\mathcal L_{d+1}(A)
		\xrightarrow{\sim}\mathcal L_d(A)\otimes V$ for $A=R,B$ satisfy
		\[
		\Phi_\gamma^B\circ\operatorname{res}_s(\mathcal L_{d+1}(\pi))=(\mathcal L_d(\pi)\otimes\id_V)\circ\Phi_\gamma^R.
		\]
		On the kernel, $\Phi_\gamma^R$ induces
		$\phi_0\circ\tau_\gamma^{-1}:\mathscr E_{a(s)}\to W$.
		Since $\mathscr E$ has trivial monodromy, this map agrees
		with the fixed identification $E\simeq C$ for every $\gamma$.
		Hence $\operatorname{res}_s e'=e\otimes\id_V$.
	\end{proof}
	
	For perverse sheaves $F,G$, we identify
	$\operatorname{Ext}^1(F,G)$ with $\Hom_{D^b_c}(F,G[1])$
	\cite[Remark~3.1.17(ii)]{BBD}.
	Put $D=H^{-1}i^*P_d$. By adjunction and semisimplicity of $\YD{K}$,
	\begin{equation}\label{eq:vertex-adjunction}
		\operatorname{Ext}^1(P_d,\delta)\simeq\Hom_{\YD{K}}(D,U),
		\qquad
		\operatorname{Ext}^1(\delta,P_d)\simeq\Hom_{\YD{K}}(U,H^1i^!P_d).
	\end{equation}
	More generally, if either $F$ or $G$ is supported at $0$,
	$\operatorname{Ext}^1(F,G)$ depends only on the germs of $F$ and $G$
	at $0$.

	\begin{definition}\label{def:extension-spaces}
		Let
		\[
		\begin{aligned}
			\mathcal E&=\{f\in\operatorname{Ext}^1(P_d,\delta)\mid f\otimes\id_V\in
			\operatorname{res}\operatorname{Ext}^1(P_{d+1},C)\},\\
			\mathcal E'&=\{h\in\operatorname{Ext}^1(\delta,P_d)\mid
			h\otimes\id_V\in\operatorname{res}\operatorname{Ext}^1(C,P_{d+1})\}.
		\end{aligned}
		\]
	\end{definition}
	
	By Lemma~\ref{lem:as-extensions}, $0\ne e\in\mathcal E$.
	
	\subsection{The stalk and costalk at the origin}
	
	Fix a $K$-invariant positive definite Hermitian form on $V$
	with $V_g\perp V_h$ for $g\ne h$.
	All sesquilinear pairings are linear in the first variable.
	On multiplicity spaces, set $\mathbb D_hF=\mathbb D(\overline F)$,
	where $\mathbb D$ denotes Verdier duality.
	
	\begin{lemma}\label{lem:finite-braid-image}
		The monodromy representation $\rho_n$ of $\mathcal V_n$
		is unitary and has finite image.
	\end{lemma}
	
	\begin{proof}
		Put $X=(\supp V)^n$ and
		$V_{\mathbf g}=V_{g_1}\otimes\cdots\otimes V_{g_n}$
		for $\mathbf g=(g_1,\ldots,g_n)\in X$.
		For $x\in V_g$ and $y\in V_h$,
		\[
		\begin{aligned}
			-c(x\otimes y)&=-(g\cdot y)\otimes x\in V_{ghg^{-1}}\otimes V_g,\\
			-c^{-1}(x\otimes y)&=-y\otimes(h^{-1}\cdot x)\in V_h\otimes V_{h^{-1}gh}.
		\end{aligned}
		\]
		Since $V^{\otimes n}=\bigoplus_{\mathbf g\in X}V_{\mathbf g}$
		is an orthogonal decomposition and $K$ acts unitarily on $V$,
		$\rho_n$ is unitary.
		
		For $\beta\in\mathbb B_n$ and $\mathbf g\in X$,
		\[
		\rho_n(\beta)(x_1\otimes\cdots\otimes x_n)
		=\varepsilon\,h_1\cdot x_{\sigma(1)}\otimes\cdots\otimes h_n\cdot x_{\sigma(n)},\qquad x_i\in V_{g_i},
		\]
		for some $(\varepsilon,\mathbf h,\sigma)\in\{\pm1\}\times K^n\times\mathbb S_n$.
		Hence $|\operatorname{im}\rho_n|\le(2|K|^n n!)^{|X|}<\infty$.
	\end{proof}
	
	\begin{remark}\label{rem:finite-monodromy-hodge}
		Let $\mathcal L$ be a complex local system with fiber $E$
		and finite monodromy group $\Gamma$.
		Fix a $\Gamma$-invariant positive definite Hermitian form on $E$.
		Put $E_0=\mathbb Q[\Gamma]^{\oplus\dim E}$ and
		$E_{0,\mathbb C}=\mathbb C\otimes_{\mathbb Q}E_0$.
		An orthonormal basis of $E$ identifies $E_{0,\mathbb C}$
		with $\mathbb C[\Gamma]\otimes E$, where
		$h\cdot(\gamma\otimes v)=h\gamma\otimes v$.
		The map
		\[
		\iota:E\longrightarrow E_{0,\mathbb C},\qquad
		v\longmapsto|\Gamma|^{-1/2}\sum_{\gamma\in\Gamma}\gamma\otimes\gamma^{-1}v
		\]
		is a $\Gamma$-equivariant isometry.
		
		Let $\mathcal L_0$ be the rational local system associated
		to $E_0$ via the monodromy representation of $\mathcal L$.
		Equip $\mathcal L_0$ with the polarizable variation of Hodge
		structure of type $(0,0)$.
		For $p=\iota\iota^*$ we have
		$\mathcal L\simeq p(\mathbb C\otimes_{\mathbb Q}\mathcal L_0)$.
		Since
		$\End_\Gamma(E_{0,\mathbb C})=\mathbb C\otimes_{\mathbb Q}\End_\Gamma(E_0)$, write
		\[
		p=\sum_j a_jp_j,\qquad
		a_j\in\mathbb C,\quad p_j\in\End_\Gamma(E_0).
		\]
		
		Each $p_j$ is an endomorphism of the rational variation
		of Hodge structure $\mathcal L_0$.
		By functoriality of intermediate extension and the six
		operations on mixed Hodge modules
		\cite[Theorem~15.1 and \S\S23, 30]{Sch},
		each $p_j$ acts on the cohomology groups below by a
		morphism of rational mixed Hodge structures.
		Hence $p$ preserves the three filtrations
		$W_\bullet,F^\bullet,\overline F^\bullet$
		on their complexifications.
		Since $p^2=p$, the restrictions of these filtrations
		to $\operatorname{im}p$ define a complex mixed Hodge structure.
		
		The Tate twist $(-1)$ sends type $(r,s)$ to $(r+1,s+1)$
		\cite[Example~7.4]{Sch}.
	\end{remark}
	
	For a simple $S\in\YD{K}$, write
	$\Theta_S=\theta_S\id_S$ and $P(S)=\Hom_{\YD{K}}(S,P_d)$.
	Thus $P_d\simeq\bigoplus_S S\otimes P(S)$, with $S$ running
	over representatives of the simple objects.
	Put $P=P(U)$. On the $U$-multiplicity space, $\delta$ stands
	for $i_*\K$. By \eqref{eq:vertex-adjunction}, only the summand
	$U\otimes P$ contributes to either extension group.
	
	\begin{proposition}\label{prop:vertex-rotation}
		For every simple $S$, $M_{P(S)}=q^{-d}\theta_S\id_{P(S)}$.
		If $\theta_S\ne q^d$, then $i^*P(S)=0$.
		The full rotation acts trivially on $P$ and on every extension
		of $P$ by $\delta$ or of $\delta$ by $P$.
	\end{proposition}
	
	\begin{proof}
		By Definition~\ref{def:twist},
		\[
		\bigl((-c_1)\cdots(-c_{d-1})\bigr)^d
		=(-1)^{d(d-1)}q^{-d}\Theta_{V^{\otimes d}}
		=q^{-d}\Theta_{V^{\otimes d}}.
		\]
		Restriction to the $S$-multiplicity space and intermediate
		extension imply $M_{P(S)}=q^{-d}\theta_S\id_{P(S)}$.
		At the origin $i^*M_{P(S)}=\id$, whence $i^*P(S)=0$
		if $\theta_S\ne q^d$.
		
		Since $\theta_U=\chi(g)=-1=q^d$ by \eqref{eq:as-twist},
		$M_P=\id_P$. Also $M_\delta=\id_\delta$.
		Let $0\to F\xrightarrow{u}N\xrightarrow{v}G\to0$ be exact,
		with $(F,G)=(P,\delta)$ or $(\delta,P)$.
		By naturality, $(M_N-\id_N)u=0$ and $v(M_N-\id_N)=0$.
		Thus $M_N-\id_N=u f v$ for some $f:G\to F$.
		Since $P$ is an intermediate extension, $\Hom(G,F)=0$.
	\end{proof}
	
	\begin{definition}\label{def:vertex-cohomology}
		Put $H=\{(x_1,\ldots,x_d)\in\mathbb C^d\mid\sum_jx_j=0\}$,
		$Y=\mathbb P(H)$ and $m=\dim Y=d-2$.
		Let $H^\circ$ be the complement of the diagonals in $H$
		and $Y^\circ=\mathbb P(H^\circ)$.
		Denote by $\kappa:H\to X_d$ the quotient by $\mathbb S_d$
		and by $r:H^\circ\to Y^\circ$ the projection.
		
		Let $\mathcal V=\Hom_{\YD{K}}(U,\mathcal V_d)$.
		The fiber loop $t\mapsto e^{2\pi\mathrm i t}x$, $x\in H^\circ$,
		acts on $\kappa^*\mathcal V$ by $M_P=\id_P$.
		By the homotopy exact sequence of $r$, $\kappa^*\mathcal V$
		descends to a local system $\mathcal W$ on $Y^\circ$.
		The $\mathbb S_d$-action descends by uniqueness.
		For $j_Y:Y^\circ\hookrightarrow Y$, put
		\[
		\mathcal Q=(j_Y)_{!*}(\mathcal W[m]),\qquad
		K^j=H^j(Y,\mathcal Q)^{\mathbb S_d},\qquad
		A_0=\ker(L:K^0\to K^2),
		\]
		where $L$ denotes cup product with $c_1(\mathcal O_Y(1))$.
		Write $K^\bullet$ for the complex of vector spaces with terms
		$K^j$ and zero differentials.
	\end{definition}
	
	\begin{lemma}\label{lem:vertex}
		The complex Hodge structure on $D=H^{-1}i^*P_d$ is pure
		of weight $d-2$. There are canonical identifications
		\begin{equation}\label{eq:vertex}
			H^{-1}i^*P\simeq K^0/LK^{-2},\qquad
			H^1i^!P\simeq A_0(-1),\qquad
			K^0=LK^{-2}\oplus A_0.
		\end{equation}
	\end{lemma}
	
	\begin{proof}
		Let $p:\mathcal O_Y(-1)\to Y$ be the tautological line bundle,
		$s$ the zero section and $b:\mathcal O_Y(-1)\to X_d$ the
		composite of the blowdown to $H$ and $\kappa$. Put
		\[
		\mathcal D=(Rb_*p^*\mathcal Q[1])^{\mathbb S_d},\qquad j:X_d\setminus\{0\}\hookrightarrow X_d.
		\]
		Over $X_d\setminus\{0\}$ the map $b$ is finite, and
		$p^*\mathcal Q[1]$ is the intermediate extension of
		$\kappa^*\mathcal V[d-1]$ from $H^\circ$.
		Finite direct image is $t$-exact for the perverse $t$-structure
		and commutes with intermediate extension
		\cite[\S\S2.7, 5.3]{dCM}.
		Since $(\kappa_*\kappa^*\mathcal V)^{\mathbb S_d}\simeq\mathcal V$
		on the open stratum, $j^*\mathcal D\simeq j^*P$.
		
		Along the zero section,
		$s^!p^*\mathcal Q[1]\simeq\mathcal Q[-1](-1)$ and
		$s^*p^*\mathcal Q[1]\simeq\mathcal Q[1]$.
		For the Thom class $\tau$ of $\mathcal O_Y(-1)$,
		$s^*\tau=c_1(\mathcal O_Y(-1))=-c_1(\mathcal O_Y(1))$
		\cite[Proposition~6.41 and \S20]{BT}.
		Thus, by proper base change \cite[\S5.8]{dCM},
		the map $i^!\mathcal D\to i^*\mathcal D$ in degree $a$ is
		\[
		H^ai^!\mathcal D\simeq K^{a-1}(-1)\xrightarrow{\ -L\ }K^{a+1}\simeq H^ai^*\mathcal D.
		\]
		
		Put $F=j^*P$ and $T^a=H^ai^*Rj_*F$.
		For $N=P$ or $N=\mathcal D$, the localization triangle at $0$ is
		\[
		i^!N\longrightarrow i^*N\longrightarrow i^*Rj_*F
		\longrightarrow i^!N[1].
		\]
		Since $i^*P\in D^{\le-1}$ and $i^!P\in D^{\ge1}$,
		$T^{-1}\simeq H^{-1}i^*P$ and $T^0\simeq H^1i^!P$.
		For $N=\mathcal D$ the corresponding exact sequence is
		\[
		K^{a-1}(-1)\xrightarrow{-L}K^{a+1}\longrightarrow T^a
		\longrightarrow K^a(-1)\xrightarrow{-L}K^{a+2}.
		\]
		By hard Lefschetz \cite[Theorem~16.1(2)]{Sch},
		$L:K^{-1}(-1)\to K^1$ is an isomorphism.
		For $a=-1,0$ the exact sequences reduce to
		\[
		\begin{aligned}
			K^{-2}(-1)&\xrightarrow{-L}K^0\xrightarrow{\pi_0}H^{-1}i^*P\longrightarrow0,\\
			0&\longrightarrow H^1i^!P\xrightarrow{j_0}K^0(-1)\xrightarrow{-L}K^2.
		\end{aligned}
		\]
		Since $L^2:K^{-2}(-2)\xrightarrow{\sim}K^2$,
		$K^0=LK^{-2}\oplus A_0$.
		
		For any $\rho:\mathcal D\to P$ and $\iota:P\to\mathcal D$
		with $j^*\rho=j^*\iota=\id_F$, naturality of the localization
		triangles implies
		\[
		H^{-1}i^*\rho=\pi_0,\qquad H^1i^!\iota=j_0.
		\]
		In particular, $\pi_0$ and $j_0$ are independent of any
		choice of splitting.
		
		The local system $\mathcal W$ has finite monodromy and type
		$(0,0)$. Thus $\mathcal Q$ is pure of weight $m$ and $K^j$
		of weight $m+j$ by \cite[Theorems~15.1 and 16.1(1)]{Sch}.
		All maps in the localization sequences respect the complex
		mixed Hodge structures \cite[\S23]{Sch}.
		Hence $H^{-1}i^*P$ and $H^1i^!P$ are pure of weights $m$ and
		$m+2$, respectively.
		
		By Proposition~\ref{prop:vertex-rotation},
		$D\simeq\bigoplus_{\theta_S=q^d}S\otimes H^{-1}i^*P(S)$.
		For each such $S$, the fiber monodromy of
		$\kappa^*\Hom_{\YD{K}}(S,\mathcal V_d)$ is trivial.
		Replacing $U$ by $S$ in the calculation above proves that
		$H^{-1}i^*P(S)$ is pure of weight $m$.
		Each $S$ has type $(0,0)$, so $D$ is pure of weight $m$.
	\end{proof}
	
	\begin{definition}\label{def:vertex-pairings}
		Let $I_Y$ be the sesquilinear intersection pairing on
		$K^a\times K^{-a}$ induced by the unitary form on $\mathcal W$.
		On $K^0$, $I_Y(v,u)=(-1)^m\overline{I_Y(u,v)}$.
		Put $Q_Y=\mathrm i^m I_Y$ on $K^0$.
		The unitary form on $\mathcal V$ identifies $P$ with
		$\mathbb D_hP$. Denote the local Verdier pairing on
		$H^{-1}i^*P\times H^1i^!P$ by $Q_P$.
	\end{definition}
	
	In the pairings below, $j_0$ denotes the inclusion
	$H^1i^!P\hookrightarrow K^0$ on the underlying complex vector spaces.
	
	\begin{proposition}\label{prop:vertex-pairing}
		For some $c_0\in\K^\times$,
		\begin{equation}\label{eq:as-polarization}
			Q_P(\pi_0v,w)=c_0Q_Y(v,j_0w),
			\qquad v\in K^0,\quad w\in H^1i^!P.
		\end{equation}
		Moreover, $(LK^{-2})^\perp=A_0$ in $K^0$.
		The Hodge summands of $A_0$ are mutually orthogonal,
		and $Q_Y$ is definite on each $A_0^{p,q}$.
	\end{proposition}
	
	\begin{proof}
		In the notation of Lemma~\ref{lem:vertex}, $b$ is projective
		and $p^*\mathcal Q[1]$ is pure of weight $m+1$.
		By the decomposition theorem
		\cite[Theorem~16.1 and Corollary~16.3]{Sch},
		\[
		\mathcal D\simeq P\oplus\bigoplus_a i_*E_a[-a]
		\]
		for finite-dimensional spaces $E_a$.
		Indeed, $j^*\mathcal D\simeq F$ and $P=j_{!*}F$.
		
		Normalize the direct image pairing on the invariant summand
		by $1/d!$. Over the open stratum the squared norm of an
		invariant tuple is $d!$ times that of any entry.
		Let $\rho:\mathcal D\to P$ be a projection with $j^*\rho=\id_F$.
		With the normalized pairing, $\iota=\mathbb D_h\rho$
		satisfies $j^*\iota=\id_F$, hence $\rho\iota=\id_P$.
		By Lemma~\ref{lem:vertex} and Verdier duality,
		\[
		Q_P(\pi_0v,w)=Q_{\mathcal D}(v,j_0w),
		\]
		where $Q_{\mathcal D}$ denotes the normalized local pairing.
		Under the Thom isomorphism, $u\in K^0(-1)$ corresponds
		to the costalk class $\tau\cup p^*u$.
		Since $p_!\tau=1$ \cite[\S6]{BT}, the projection formula
		for the trace pairing reads
		\[
		Q_{\mathcal D}(v,u)
		=\frac{\varepsilon}{d!}I_Y\bigl(v,p_!(\tau\cup p^*u)\bigr)
		=\frac{\varepsilon}{d!}I_Y(v,u),
		\]
		where $\varepsilon$ is the sign from the cohomological shifts.
		This proves \eqref{eq:as-polarization}.
		
		For $x\in K^{-2}$ and $y\in K^0$,
		$I_Y(Lx,y)=I_Y(x,Ly)$.
		Nondegeneracy on $K^{-2}\times K^2$ implies
		$(LK^{-2})^\perp=\ker L=A_0$.
		The orthogonal projection of Remark~\ref{rem:finite-monodromy-hodge}
		is self-adjoint for the induced pairing and commutes with $L$.
		The same holds for the averaging operator on $H^\bullet(Y,\mathcal Q)$,
		since $\mathbb S_d$ preserves the form on $\mathcal W$ and
		$c_1(\mathcal O_Y(1))$. Both projections preserve the Hodge decomposition.
		Orthogonality and definiteness on the primitive Hodge
		summands follow from the Hodge--Riemann bilinear relations
		\cite[Theorem~16.1(3)]{Sch}.
	\end{proof}

	\subsection{Hodge decomposition and duality for extension classes}
	
	Recall that $\delta=i_*U$ and $W=U\otimes V$.
	Put $G=a^*P_{d+1}$ and let $u:\{s_0\}\hookrightarrow\mathbb A^1$.
	Choose a ball $\mathcal U\subset X_d$ about $0$ and a disk
	$I\subset\mathbb A^1$ about $s_0$ such that $\nu$ identifies
	$\Omega=\mathcal U\times I$ with a neighborhood of $a(s_0)$
	as in \S\ref{subsec:as-slice}. Let $\Omega^\circ\subset\Omega$
	be the locus of $d+1$ distinct points.
	Write $k(x)=(x,s_0)$ for $x\in\mathcal U$, so that
	$\operatorname{res}=k^*\nu^*[-1]$.
	
	\begin{lemma}\label{lem:as-slice-hodge}
		The factorization isomorphism of \S\ref{subsec:as-slice}
		induces isomorphisms of complex Hodge structures
		\[
		H^{-2}u^*G\simeq D\otimes V,\qquad H^0u^!G\simeq(D\otimes V)(-1).
		\]
	\end{lemma}
	
	\begin{proof}
		Fix a real configuration $x_0\in\Omega^\circ$ in the prescribed order.
		By Lemma~\ref{lem:finite-braid-image}, the factorization
		\[
		\alpha:\nu^*\mathcal V_{d+1}\xrightarrow{\sim}\mathcal V_d\boxtimes\underline V_I,\qquad
		\alpha_{x_0}=\id_{V^{\otimes d}\otimes V},
		\]
		is unitary on $\Omega^\circ$. For the two fibers $L_j$ at $x_0$,
		take $\iota_j:L_j\hookrightarrow E_{j,\mathbb C}$ as in
		Remark~\ref{rem:finite-monodromy-hodge}. For the monodromy group
		$\Gamma$ on $E_1\oplus E_2$,
		\[
		\iota_2\alpha_{x_0}\iota_1^*\in\Hom_{\mathbb C[\Gamma]}(E_{1,\mathbb C},E_{2,\mathbb C})
		=\mathbb C\otimes_{\mathbb Q}\Hom_{\mathbb Q[\Gamma]}(E_1,E_2).
		\]
		The rational intertwiners preserve the variations of type $(0,0)$.
		By uniqueness of analytic intermediate extension
		\cite[Theorem~15.1]{Sch}, the induced map on the summands
		cut out by $\iota_j\iota_j^*$ is the factorization on $\Omega$.
		Since $a\circ u=\nu\circ k\circ i$, analytic locality of
		cohomological inverse images \cite[\S30]{Sch} implies, as complex
		Hodge structures,
		\[
		H^{-2}u^*G\simeq H^{-2}i^*k^*\nu^*P_{d+1}\simeq H^{-2}(i^*P_d\otimes V[1])
		\simeq H^{-1}i^*P_d\otimes V=D\otimes V.
		\]
		
		Let $G_0$ be the pullback by $a$ of the rational model of $P_{d+1}$.
		By purity at $s_0$,
		\[
		u^*G_0(-1)[-2]\simeq u^*G_0\otimes u^!\mathbb Q_{\mathbb A^1}^{H}\xrightarrow{\sim}u^!G_0,
		\qquad \operatorname{rat}(\mathbb Q_{\mathbb A^1}^{H})=\mathbb Q_{\mathbb A^1}.
		\]
		The last arrow is an isomorphism since $\operatorname{rat}$ is
		conservative and $\mathcal H^j(\operatorname{rat}G_0)|_I$ is
		locally constant for every $j$. Passing to the complex summand yields
		\[
		H^0u^!G\simeq H^{-2}u^*G(-1)\simeq(D\otimes V)(-1).\qedhere
		\]
	\end{proof}
	
	Denote $H_G=H_c^0(\mathbb A^1,G)$.
	For a complex $A$ on $\mathbb A^1$, let
	$\epsilon_A:u_*u^!A\to A$ be the counit of adjunction.
	By the six-functor formalism for algebraic mixed Hodge
	modules \cite[\S23]{Sch}, the counit of adjunction
	and compactly supported cohomology are compatible with
	the mixed Hodge structures on the rational models.
	By naturality, they are also compatible with the
	projections of Remark~\ref{rem:finite-monodromy-hodge}.
	Thus, by Lemma~\ref{lem:as-slice-hodge},
	\[
	\gamma=H_c^0(\epsilon_G):(D\otimes V)(-1)\simeq H^0u^!G\longrightarrow H_G
	\]
	is a morphism of complex mixed Hodge structures.
	
	\begin{proposition}\label{prop:as-slice-image}
		Under \eqref{eq:vertex-adjunction} for $P_d\otimes V$
		and $\delta\otimes V$,
		\[
		\operatorname{res}\operatorname{Ext}^1(P_{d+1},C)
		=\{h\in\Hom_{\YD{K}}(D\otimes V,W)\mid\ker\gamma\subseteq\ker(h(-1))\}.
		\]
	\end{proposition}
	
	\begin{proof}
		Let $t:\mathbb A^1\to\mathrm{pt}$ be the structure morphism.
		As $C=a_*\underline W[1]$ and $t^!(W(-1))\simeq\underline W[2]$,
		we have by adjunction \cite[\S5.8]{dCM}
		\[
		\begin{aligned}
			\operatorname{Ext}^1(P_{d+1},C)&\simeq\Hom_{D^b_c}(G,\underline W[2])\\
			&\simeq\Hom_{D^b(\YD{K})}(Rt_!G,W(-1))\simeq\Hom_{\YD{K}}(H_G,W(-1)).
		\end{aligned}
		\]
		The last isomorphism follows from semisimplicity of $\YD{K}$.
		Here $\Hom$ denotes morphisms after forgetting the Hodge structures.
		
		Let $\xi:P_{d+1}\to C[1]$ correspond to
		$\varphi:G\to\underline W[2]$ and $\ell:H_G\to W(-1)$.
		Then $\ell=\operatorname{tr}\circ H_c^0(\varphi)$, where
		$\operatorname{tr}:H_c^2(\mathbb A^1,\underline W)
		\xrightarrow{\sim}W(-1)$ is the trace map.
		Since $t\circ u=\id$, $\operatorname{tr}\circ
		H_c^0(\epsilon_{\underline W[2]})=\id_{W(-1)}$.
		By naturality of the counit,
		\[
		\ell\gamma
		=\operatorname{tr}\circ H_c^0(\epsilon_{\underline W[2]})\circ H^0u^!\varphi
		=H^0u^!\varphi
		=(H^{-2}u^*\varphi)(-1).
		\]
		The last equality uses local constancy on $I$.
		
		In the chart $\Omega$, the curve meets the slice at $(0,s_0)$.
		By proper base change for $a$, the adjoint of
		$(k^*\nu^*\xi)[-1]$ at $0$ is
		$(u^*\varphi)[-1]:i^*P_d\otimes V\to W[1]$.
		The connecting morphism of the restricted extension is
		$-(k^*\nu^*\xi)[-1]$. Since $\varphi$ ranges over a vector
		space, the image of $\operatorname{res}$ consists of the maps
		$h=H^{-2}u^*\varphi:D\otimes V\to W$.
		Consequently,
		\[
		h\in\operatorname{res}\operatorname{Ext}^1(P_{d+1},C)
		\iff h(-1)=\ell\gamma
		\quad\text{for some }\ell\in\Hom_{\YD{K}}(H_G,W(-1)).
		\]
		Since $\operatorname{im}\gamma$ is a direct summand of $H_G$
		in $\YD{K}$, the factorization exists if and only if
		$\ker\gamma\subseteq\ker(h(-1))$.
	\end{proof}
	
	\begin{lemma}\label{lem:as-hodge}
		Let $\operatorname{pr}^{p,q}\in\End_{\YD{K}}(D)$ denote the
		projection onto $D^{p,q}$. Under \eqref{eq:vertex-adjunction},
		\[
		\mathcal E=\bigoplus_{p+q=d-2}\mathcal E\circ\operatorname{pr}^{p,q},\qquad
		\mathbb D_h\mathcal E=\mathcal E'.
		\]
	\end{lemma}
	
	\begin{proof}
		By Lemma~\ref{lem:vertex}, $D$ is pure of weight $d-2$.
		Since $V$ has type $(0,0)$ and $\gamma$ respects the mixed
		Hodge structures,
		\[
		\ker\gamma=\bigoplus_{p+q=d-2}\bigl(\ker\gamma\cap(D^{p,q}\otimes V)(-1)\bigr).
		\]
		Thus $(\operatorname{pr}^{p,q}\otimes\id_V)(-1)$ preserves
		$\ker\gamma$. By Proposition~\ref{prop:as-slice-image},
		$f\in\mathcal E$ implies $f\circ\operatorname{pr}^{p,q}\in\mathcal E$.
		The direct sum decomposition follows since the projections
		are pairwise orthogonal idempotents with sum $\id_D$.
		
		Equip $U$ with the Hermitian form for which $\|z\|=1$ and
		$W=U\otimes V$ with the product form.
		The unitary forms on $\mathcal V_n$, $U$ and $W$ identify
		$P_n$, $\delta$ and $C$ with their conjugate Verdier duals.
		For $P_{d+1}$ the slice identification respects the forms by
		unitarity on $\Omega^\circ$ and uniqueness of intermediate
		extension. For $C$ the identification uses the product form.
		
		The product stratification on $\Omega$ implies $k^!\simeq k^*[-2]$
		on the underlying constructible complexes \cite[\S5.3]{dCM}.
		Thus $\operatorname{res}\,\mathbb D_h
		\simeq k^![1]\mathbb D_h\nu^*
		\simeq\mathbb D_h\operatorname{res}$.
		Passing to Yoneda extensions, we obtain
		\[
		\mathbb D_h\bigl(\operatorname{res}\operatorname{Ext}^1(P_{d+1},C)\bigr)
		=\operatorname{res}\operatorname{Ext}^1(C,P_{d+1}).
		\]
		For a morphism $r$ of unitary Yetter--Drinfeld modules,
		$r^*$ is $K$-linear and preserves the grading by orthogonality
		of the homogeneous components. Moreover,
		$(r\otimes\id_V)^*=r^*\otimes\id_V$.
		Thus $\mathbb D_h(F\otimes V)\simeq(\mathbb D_hF)\otimes V$
		naturally in $F$. By Definition~\ref{def:extension-spaces},
		$f\in\mathcal E$ if and only if $\mathbb D_hf\in\mathcal E'$.
	\end{proof}

	\subsection{The product of the extensions}
	
	Put $T=\mathbb P^1$, $\mathscr L=\mathcal O_T(1)$ and
	$\eta=c_1(\mathscr L)$, so that $H^*(T,\K)=\K[\eta]/(\eta^2)$.
	Let $\mathscr L^\times$ be the complement of the zero section.
	For the scalar action $\lambda\cdot\sum_j[x_j]=\sum_j[\lambda x_j]$,
	set
	\[
	X_{d,T}=(\mathscr L^\times\times X_d)/{\sim},\qquad
	(v\lambda,x)\sim(v,\lambda\cdot x).
	\]
	Write $X_{d,t}$ for the fiber over $t\in T$ and
	$i_T:T\hookrightarrow X_{d,T}$ for the zero section.
	
	\begin{lemma}\label{lem:gluing}
		Let $F$ be perverse on $X_d$ with $M_F=\id_F$.
		The sheaves $\underline{\K}_B[1]\boxtimes F$ over trivializing
		open sets $B\subset T$ glue to a perverse sheaf $F_T$ on $X_{d,T}$.
		The functor $F\mapsto F_T$ is exact, and
		$F_T|_{X_{d,t}}[-1]\simeq F$ in any trivialization at $t$.
	\end{lemma}
	
	\begin{proof}
		Let $p_r:\mathbb C^r\times X_d\to X_d$ be the projection with $r=1,2$. For the product stratification,
		$p_r^*:D^b_c(X_d)\to D^b_c(\mathbb C^r\times X_d)$
		is an equivalence.
		Indeed, $p_r^!\simeq p_r^*[2r]$ and
		$R\Gamma_c(\mathbb C^r,\K)\simeq\K[-2r]$.
		By the projection formula $Rp_{r!}p_r^!\simeq\id$,
		so $p_r^*$ is fully faithful \cite[\S\S5.3, 5.8]{dCM}.
		For each stratum $S\subset X_d$, every local system on
		$\mathbb C^r\times S$ is pulled back from $S$.
		Since $p_r^*$ commutes with extension by zero, essential
		surjectivity follows by induction on the number of strata
		using the localization triangles.
		
		Set $m_z(x)=e^{2\pi\mathrm i z}\cdot x$ and
		$\widetilde\mu(z,x)=m_z(x)$.
		As scalar multiplication preserves each stratum,
		$\widetilde\mu^*F$ is constructible for the product stratification.
		Since restriction to $\{0\}\times X_d$ is inverse to $p_1^*$,
		there is a unique isomorphism
		$\widetilde\theta:\widetilde\mu^*F\xrightarrow{\sim}p_1^*F$
		with $\widetilde\theta_0=\id_F$.
		By uniqueness over $\mathbb C^2\times X_d$,
		\[
		\widetilde\theta_{z+w}=\widetilde\theta_w\circ m_w^*\widetilde\theta_z\qquad(z,w\in\mathbb C)
		\]
		since both sides restrict to $\id_F$ at $(0,0)$.
		The path $z\in[0,1]$ projects to a full positive rotation.
		Hence $\widetilde\theta_1=M_F^{-1}=\id_F$ and
		$\widetilde\theta_{z+1}=\widetilde\theta_z$.
		
		Let $\mu,p:\mathbb C^\times\times X_d\to X_d$ be the action
		and the projection, respectively. By descent for perverse
		sheaves \cite[\S3.2]{BBD}, $\widetilde\theta[1]$ descends to
		$\theta:\mu^*F[1]\xrightarrow{\sim}p^*F[1]$.
		For transition functions $g_{ij}$ of $\mathscr L$, pull back
		$\theta$ along $(t,x)\mapsto(g_{ij}(t),x)$.
		The identity for $\widetilde\theta_{z+w}$ implies the cocycle
		condition on triple overlaps. The local sheaves therefore glue,
		functorially in $F$ by uniqueness of $\widetilde\theta$.
		Locally the functor is smooth pullback followed by $[1]$,
		which is $t$-exact \cite[\S5.3]{dCM}.
	\end{proof}
	
	Work on the $U$-multiplicity spaces, so that $P=P(U)$,
	$\delta=i_*\K$ and $\delta_T=i_{T*}\underline{\K}_T[1]$.
	Tate twists are suppressed on the underlying complex vector spaces.
	
	\begin{definition}\label{def:relative-vertex}
		With the notation of Definition~\ref{def:vertex-cohomology},
		let $p_T:E_T\to Y\times T$ be the line bundle
		$E_T=\mathcal O_Y(-1)\boxtimes\mathscr L$.
		The total space of $E_T$ is the blowup of $H\otimes\mathscr L$
		along its zero section. Let $b_T$ be the composite
		\[
		E_T\longrightarrow H\otimes\mathscr L\longrightarrow (H\otimes\mathscr L)/\mathbb S_d\simeq X_{d,T}
		\]
		of the blowdown and the quotient map. Put
		\[
		\mathcal D_T=\bigl(Rb_{T*}p_T^*(\mathcal Q\boxtimes\underline{\K}_T)[2]\bigr)^{\mathbb S_d},\qquad
		\mathcal K=\bigoplus_j\underline{K^j}_T[-j].
		\]
	\end{definition}
	
	\begin{lemma}\label{lem:relative-vertex}
		There are morphisms
		$P_T\xrightarrow{\iota_T}\mathcal D_T\xrightarrow{\rho_T}P_T$
		with $\rho_T\iota_T=\id_{P_T}$, restricting to the canonical
		identifications off $i_T(T)$.
		Under proper base change, the natural map
		$i_T^!\mathcal D_T\to i_T^*\mathcal D_T$ is
		\[
		i_T^!\mathcal D_T\simeq\mathcal K\xrightarrow{\ -L+\eta\ }\mathcal K[2]\simeq i_T^*\mathcal D_T.
		\]
	\end{lemma}
	
	\begin{proof}
		Over a trivializing open set $B\subset T$,
		$\mathcal D_T\simeq\underline{\K}_B[1]\boxtimes\mathcal D$.
		On $H^\circ$, the isomorphism
		$\kappa^*\mathcal V\simeq r^*\mathcal W$ identifies transport
		along scalar orbits with the identity on the fibers of
		$\mathcal W$. Hence the local identifications of $\mathcal D_T$
		with $P_T$ agree on the open stratum.
		By uniqueness of intermediate extension the identification
		holds on $X_{d,T}\setminus i_T(T)$.
		The map $b_T$ is projective and
		$p_T^*(\mathcal Q\boxtimes\underline{\K}_T)[2]$ is pure.
		By the decomposition theorem
		\cite[Theorem~16.1 and Corollary~16.3]{Sch}, the intermediate
		extension $P_T$ is a direct summand of $\mathcal D_T$.
		Indeed, apply the decomposition theorem first to the rational
		model of Remark~\ref{rem:finite-monodromy-hodge} and complexify.
		In the resulting direct image take the inclusion and projection
		of $P_T$ extending those of its local system on the open stratum.
		Compose the inclusion with the projection onto $\mathcal D_T$
		and restrict the former projection to $\mathcal D_T$ to obtain
		$\iota_T$ and $\rho_T$, respectively. Since $\rho_T\iota_T$ is the identity on the open
		stratum, $\rho_T\iota_T=\id_{P_T}$. On each fiber, after the
		shift $[-1]$, the induced maps on $H^1i^!$ and $H^{-1}i^*$
		are $j_0$ and $\pi_0$, respectively, by Lemma~\ref{lem:vertex}.
		
		Let $s_T:Y\times T\hookrightarrow E_T$ be the zero section
		and $q_T:Y\times T\to T$ the projection.
		Put $A=\mathcal Q\boxtimes\underline{\K}_T$.
		Then $s_T^!p_T^*A[2]\simeq A$ and
		$s_T^*p_T^*A[2]\simeq A[2]$.
		The natural map $A\to A[2]$ is cup product with
		$c_1(E_T)=-L+\eta$ by the self-intersection formula
		\cite[Proposition~6.41 and \S20]{BT}.
		By proper base change \cite[\S5.8]{dCM},
		$i_T^!\mathcal D_T\to i_T^*\mathcal D_T$ is obtained by applying
		$(Rq_{T*}(-))^{\mathbb S_d}$ to $A\to A[2]$.
		Under the K\"unneth isomorphism
		\[
		(Rq_{T*}A)^{\mathbb S_d}
		\simeq R\Gamma(Y,\mathcal Q)^{\mathbb S_d}\otimes\underline{\K}_T\simeq\mathcal K,
		\]
		$L$ acts on $K^\bullet$ and $\eta$ on $\underline{\K}_T$.
	\end{proof}
	
	Let $e\in\operatorname{Ext}^1(P,\delta)$ and
	$h\in\operatorname{Ext}^1(\delta,P)$.
	By Proposition~\ref{prop:vertex-rotation}, the full rotation
	acts trivially on the middle terms of both extensions.
	Denote the classes obtained by Lemma~\ref{lem:gluing}
	by $e_T$ and $h_T$.
	Under \eqref{eq:vertex-adjunction} and \eqref{eq:vertex}, put
	\[
	e_0=e\pi_0:K^0\longrightarrow\K,\qquad
	h_0=j_0h:\K\longrightarrow K^0.
	\]
	In particular, $e_0L=0$ on $K^{-2}$ and $Lh_0=0$.
	
	\begin{lemma}\label{lem:product-formula}
		The image of the Yoneda product of $e_T$ and $h_T$ in
		$\Hom_{D^b_c(X_{d,T})}(\delta_T,\delta_T[2])
		\simeq H^2(T,\K)$ is
		\[
		e_T[1]\circ h_T=\eta\,e_0h_0.
		\]
	\end{lemma}
	
	\begin{proof}
		Let $\alpha$ and $\beta$ be the adjoints of
		$\iota_T\circ(h_T[-1])$ and $e_T\circ\rho_T$, respectively.
		Since $\rho_T\iota_T=\id_{P_T}$, the product corresponds to
		the composite
		\[
		\underline{\K}_T\xrightarrow{\alpha}i_T^!\mathcal D_T
		\xrightarrow{\mathrm{can}}i_T^*\mathcal D_T
		\xrightarrow{\beta}\underline{\K}_T[2].
		\]
		By Lemma~\ref{lem:relative-vertex},
		$\mathrm{can}=-L+\eta$ on $\mathcal K$.
		Since $\Hom(\underline{\K}_T,\underline{K^j}_T[-j])
		\simeq H^{-j}(T,\K)\otimes K^j$,
		\[
		\alpha=\alpha_0+\eta\alpha_{-2},\qquad
		\alpha_j:\K\to K^j\quad(j=0,-2).
		\]
		Write $\beta_0:K^0\to\K$ for the restriction of $\beta$
		to $\underline{K^0}_T[2]$.
		
		On each fiber, $\rho_T$ and $\iota_T$ induce $\pi_0$ and
		$j_0$ after the shift $[-1]$ by Lemma~\ref{lem:vertex}.
		Locally $e_T$ and $h_T$ are represented by the pullbacks
		of the two short exact sequences shifted by $[1]$.
		With the convention $\partial\mapsto-\partial[1]$ for the
		connecting morphism of a shifted triangle,
		$\alpha_0=-h_0$ and $\beta_0=-e_0$.
		
		As $L\alpha_0=0$ and $\eta^2=0$,
		\[
		(-L+\eta)\alpha=\eta(\alpha_0-L\alpha_{-2})
		\]
		factors through $\underline{K^0}_T[2]$. Since $\beta_0L=0$,
		\[
		e_T[1]\circ h_T
		=\eta\beta_0(\alpha_0-L\alpha_{-2})
		=\eta\beta_0\alpha_0
		=\eta\,e_0h_0.\qedhere
		\]
	\end{proof}
	
	\begin{proposition}\label{prop:as-product}
		For every $0\ne e\in\mathcal E$ there exists $h\in\mathcal E'$
		such that
		\begin{equation}\label{eq:as-product}
			e_T[1]\circ h_T\ne0
			\quad\text{in}\quad
			\Hom_{D^b_c(X_{d,T})}(\delta_T,\delta_T[2])\simeq\K\eta.
		\end{equation}
	\end{proposition}
	
	\begin{proof}
		By Lemma~\ref{lem:vertex},
		$\pi_0|_{A_0}:A_0\xrightarrow{\sim}H^{-1}i^*P$
		is an isomorphism of Hodge structures.
		Choose $(p,q)$ with $e_0|_{A_0^{p,q}}\ne0$.
		By Lemma~\ref{lem:as-hodge},
		\[
		0\ne f=e\circ\operatorname{pr}^{p,q}\in\mathcal E,\qquad
		h=\mathbb D_h f\in\mathcal E'.
		\]
		Put $v=j_0h(1)\in A_0$. By Verdier duality and
		\eqref{eq:as-polarization},
		\[
		f(\pi_0w)=c\,Q_Y(w,v)\qquad(w\in K^0)
		\]
		for some $c\in\K^\times$.
		Since $f\pi_0$ vanishes on $A_0^{r,s}$ for $(r,s)\ne(p,q)$,
		\[
		0\ne v\in A_0\cap
		\Bigl(\bigoplus_{(r,s)\ne(p,q)}A_0^{r,s}\Bigr)^\perp=A_0^{p,q}
		\]
		by Proposition~\ref{prop:vertex-pairing}.
		Hence $e_0(v)=f(\pi_0v)$ and $Q_Y(v,v)\ne0$.
		By Lemma~\ref{lem:product-formula},
		\[
		e_T[1]\circ h_T=\eta\,e_0(v)=\eta\,f(\pi_0v)=c\,\eta\,Q_Y(v,v)\ne0.\qedhere
		\]
	\end{proof}

	\subsection{An element of the quantum shuffle algebra}
	
	Let $e$ be the class of \eqref{eq:as-extension} and choose
	$h\in\mathcal E'$ as in Proposition~\ref{prop:as-product}.
	Here $\delta=i_*U$ and $h\in\operatorname{Ext}^1(\delta,P_d)$,
	with the split extension on each isotypic component other than $U$.
	Choose exact sequences
	\[
	\begin{aligned}
		0&\longrightarrow P_d\longrightarrow N_d\xrightarrow{\ \rho_d\ }\delta\longrightarrow0,\\
		0&\longrightarrow P_{d+1}\longrightarrow N_{d+1}\xrightarrow{\ \rho_{d+1}\ }C\longrightarrow0
	\end{aligned}
	\]
	representing $h$ and $\widetilde h$, respectively, with
	$\operatorname{res}\widetilde h=h\otimes\id_V$.
	
	For $n=d,d+1$, let $j_n:X_n^\circ\hookrightarrow X_n$ be the
	inclusion of the open stratum and 
	$\mathcal S_n=\mathcal L_n(\Sh(V))$.
	
	\begin{lemma}\label{lem:as-shuffle-embedding}
		The adjunction morphism
		$\iota_n:N_n\to Rj_{n*}j_n^*N_n\simeq\mathcal S_n$
		is a monomorphism extending $P_n\hookrightarrow\mathcal S_n$.
	\end{lemma}
	
	\begin{proof}
		By Proposition~\ref{prop:localization}(iii),
		$P_n=j_{n,!*}(\mathcal V_n[n-1])$ and
		$\mathcal S_n=Rj_{n*}(\mathcal V_n[n-1])$.
		Thus $\iota_n|_{P_n}$ is the canonical inclusion and
		$\ker\iota_n\cap P_n=0$.
		
		By \eqref{eq:as-product}, $h\ne0$.
		Under \eqref{eq:vertex-adjunction},
		$\operatorname{res}\widetilde h$ corresponds to the nonzero map
		$h\otimes\id_V:U\otimes V\to H^1i^!P_d\otimes V$.
		Thus neither sequence splits.
		
		Since $U$ is invertible, $U\otimes V$ is simple.
		Hence both $\delta$ and the intermediate extension $C$ from
		the punctured curve are simple (Lemma~\ref{lem:as-extensions}).
		If $\ker\iota_n\ne0$, then $\rho_n$ maps $\ker\iota_n$
		isomorphically onto $N_n/P_n$, splitting the sequence.
	\end{proof}
	
	\begin{lemma}\label{lem:as-shuffle-slice}
		Under the embeddings of Lemma~\ref{lem:as-shuffle-embedding},
		\[
		(N_{d+1})_{(d,1)}=(N_d)_{(d)}\otimes V\subseteq\Sh(V)_d\otimes V.
		\]
	\end{lemma}
	
	\begin{proof}
		Since $\operatorname{res}\widetilde h=h\otimes\id_V$, there is
		an isomorphism of germs
		$\psi:\operatorname{res}N_{d+1}\xrightarrow{\sim}N_d\otimes V$
		inducing the identity on $P_d\otimes V$ and $\delta\otimes V$.
		The maps $\operatorname{res}\iota_{d+1}$ and
		$(\iota_d\otimes\id_V)\psi$ agree on the open stratum of the
		slice, hence coincide by adjunction for $j_d$.
		Thus, as germs at $0$,
		\[
		\operatorname{res}N_{d+1}=N_d\otimes V\subseteq\mathcal S_d\otimes V.
		\]
		
		Let $b:\operatorname{Sym}^dD_1\times D_2\to
		\operatorname{Sym}^{d+1}\mathbb C$ be addition on the ordered
		disks of \S\ref{subsec:as-slice}. In translation coordinates,
		for $\xi=\sum_j[x_j]\in X_d$,
		\[
		b\Bigl(\sum_j[x_j+u],v\Bigr)=\Bigl(\frac{du+v}{d+1},\, \nu\Bigl(\xi,\frac{u-v}{d+1}\Bigr)\Bigr).
		\]
		Near $(0,s_0)$ the stratification in the chart $\nu$ is a product.
		As in the proof of Lemma~\ref{lem:gluing},
		$\nu^*F\simeq\operatorname{res}F\boxtimes\underline{\K}[1]$
		functorially for $F$ perverse on $X_{d+1}$.
		Write $\widetilde F=\underline{\K}_{\mathbb C}[1]\boxtimes F$.
		Under the factorization isomorphism for $\Sh(V)$, the equality
		on the slice extends, after shrinking the disks, to
		\[
		b^*\widetilde N_{d+1}=\widetilde N_d|_{\operatorname{Sym}^dD_1}\boxtimes\underline V_{D_2}[1]
		\quad\text{inside } b^*\mathcal F_{d+1}(\Sh(V)).
		\]
		Inside $D_1,D_2$ take smaller disks centered at
		$s_0-\mathrm i\varepsilon$ and $-ds_0+d\mathrm i\varepsilon$,
		respectively, with $\varepsilon>0$ small, so that the first
		lies strictly below the second. Keeping the real parts in the
		same order, we use the factorization transported from these disks.
		By \cite[Proposition~4.2.8]{KS}, the Cousin complex on the smaller
		disks is the external product term by term. The value at
		$\operatorname{diag}(d,1)$ is therefore identified with
		$\Sh(V)_d\otimes V$ for both embeddings \cite[\S4B]{MB}.
		By naturality of the ordered disk identification in
		Remark~\ref{rem:localization-arrows} \cite[Remark~1.4]{PROB}, the two sides
		evaluated at $((d),(1))$ are $(N_{d+1})_{(d,1)}$ and
		$(N_d)_{(d)}\otimes V$, respectively.
	\end{proof}
	
	\begin{lemma}\label{lem:as-shuffle}
		There exists $y\in\Sh(V)_d\setminus B_d$ of type $(g,\chi)$
		with $\overline\Delta y\in B_+\otimes B_+$ and
		\begin{equation}\label{eq:as-shuffle}
			\delta_y(x):=[y,x]_c=yx-\lambda xy\in B_{d+1},\qquad x\in V.
		\end{equation}
		Moreover, $\mathcal L_d(\langle B,y\rangle)=N_d$ inside
		$\mathcal S_d$, with $(\rho_d)_{(d)}(y)=z$.
	\end{lemma}
	
	\begin{proof}
		By semisimplicity of $\YD{K}$, $(\rho_d)_{(d)}$ admits a
		section $s:U\to(N_d)_{(d)}$. Put $y=s(z)$. Then $\K y\simeq U$ and
		\[
		(N_d)_\alpha=
		\begin{cases}
			B_d\oplus\K y,&\alpha=(d),\\
			B_\alpha,&\alpha\ne(d).
		\end{cases}
		\]
		For $0<i<d$, the coproduct arrow $(d)\to(i,d-i)$ maps $y$
		into $B_i\otimes B_{d-i}$. Thus $\overline\Delta y\in B_+\otimes B_+$
		and $A=\langle B,y\rangle$ is a graded braided subbialgebra of
		$\Sh(V)$. Since $A_i=B_i$ for $i<d$ and $A_d=B_d\oplus\K y$,
		the subobjects $\mathcal L_d(A)$ and $N_d$ of $\mathcal S_d$
		agree at every ordered partition. Hence $\mathcal L_d(A)=N_d$
		by \cite[Theorem~1.3]{PROB}.
		
		For a perverse sheaf $F$ on $X_{d+1}$, let
		\[
		\partial_F=m^F_{d,1}-m^F_{1,d}c^F_{d,1}: F_{(d,1)}\longrightarrow F_{(d+1)},
		\]
		where $m^F_{i,j}$ and $c^F_{i,j}$ denote the product and braid
		arrows of Proposition~\ref{prop:localization}(i).
		For any graded braided bialgebra $H$ as in
		\S\ref{sec:as-rotation}, $\partial_{\mathcal L_{d+1}(H)}$
		is the braided commutator on $H_d\otimes H_1$.
		By Lemma~\ref{lem:as-extensions},
		$C\subseteq\mathcal L_{d+1}(R)$ and $C_{(d,1)}=U\otimes V$.
		Since $zx=\lambda xz$ for $x\in V$, $\partial_C=0$.
		
		For $x\in V$, Lemma~\ref{lem:as-shuffle-slice} implies
		$y\otimes x\in(N_{d+1})_{(d,1)}$. By naturality of $\partial$,
		\[
		(\rho_{d+1})_{(d+1)}(yx-\lambda xy)
		=\partial_C\bigl((\rho_{d+1})_{(d,1)}(y\otimes x)\bigr)=0.
		\]
		Thus $yx-\lambda xy\in\ker\bigl((\rho_{d+1})_{(d+1)}\bigr)=B_{d+1}$.
	\end{proof}
	
	\section{Proof of Theorem~\texorpdfstring{\ref{thm:as-generation}}{A}}\label{sec:as-end}
	
	\begin{definition}[{\cite[\S2.1]{BOZZ}}]
		Let $A$ be an algebra and $\sigma\in\operatorname{Aut}(A)$.
		A linear map $D:A\to A$ is a left $\sigma$-derivation if
		$D(rs)=D(r)s+\sigma(r)D(s)$ for all $r,s\in A$.
		The Ore extension $A[X;\sigma,D]$ is free as a left $A$-module
		with basis $\{X^n\mid n\ge0\}$ and multiplication determined by
		$Xr=\sigma(r)X+D(r)$ for $r\in A$.
	\end{definition}
	
	Write $\sigma=g\cdot(-)$ on $T(V)$, $R$, $B$ and $\Sh(V)$.
	Let $y$ be as in Lemma~\ref{lem:as-shuffle}.
	Since $B=\langle V\rangle$ and $\delta_y(V)\subseteq B$
	by \eqref{eq:as-shuffle}, the $\sigma$-derivation
	$\delta_y(b)=yb-\sigma(b)y$ of $\Sh(V)$ restricts to $B$.
	
	Let $p_R:T(V)\twoheadrightarrow R$ be the canonical projection.
	Identifying $R_j$ with $B_j$ via $\pi$ for $j<d$, put
	\[
	t=\overline\Delta y\in\bigoplus_{j=1}^{d-1}R_j\otimes R_{d-j},
	\qquad \Phi=\Delta p_R,\qquad Y|_{R_n}=n\id_{R_n}.
	\]
	
	\begin{lemma}\label{lem:tensor-lift}
		There exist $Z=\kappa z\in U$ and a morphism
		$U\otimes T(V)\to R$, $z\otimes r\mapsto D(r)$, in $\YD{K}$
		such that $\deg D=d$, $\pi D=\delta_y\pi p_R$ and
		\begin{equation}\label{eq:as-derivation}
			\begin{aligned}
				D(rs)&=D(r)p_R(s)+\sigma p_R(r)D(s),\\
				\Delta D(r)&=(D\otimes p_R+\sigma p_R\otimes D)\Delta r+t\Phi(r)-\Phi(\sigma r)t
				+(Z\otimes1)(\id\otimes Y)\Phi(r)
			\end{aligned}
		\end{equation}
		for all $r,s\in T(V)$.
	\end{lemma}
	
	\begin{proof}
		For $x\in V$, $c(y\otimes x)=\lambda x\otimes y$ and
		$c(x\otimes y)=\lambda^{-1}y\otimes x$. Hence
		\[
		\overline\Delta\delta_y(x)=t\Delta x-\lambda\Delta x\,t.
		\]
		By semisimplicity of $\YD{K}$, choose a morphism
		$U\otimes V\to R_{d+1}$, $z\otimes x\mapsto w(x)$,
		with $\pi w(x)=\delta_y(x)$. Put
		$E(x)=\overline\Delta w(x)-t\Delta x+\lambda\Delta x\,t$.
		The map $z\otimes x\mapsto E(x)$ is a morphism in $\YD{K}$
		since $z\mapsto t$ is a morphism and
		$c(z\otimes x)=\lambda x\otimes z$.
		By \eqref{eq:as-line},
		\[
		E(x)\in\ker(\pi\otimes\pi)\cap(R_+\otimes R_+)_{d+1}=(U\otimes V)\oplus(V\otimes U).
		\]
		Since $U\otimes V\simeq V\otimes U$ is simple, Schur's lemma
		implies $E(x)=a\otimes x+x\otimes b$ for fixed $a,b\in U$.
		Replace $w(x)$ by $w(x)-\lambda^{-1}bx$.
		Since $\overline\Delta(bx)=b\otimes x+\lambda x\otimes b$,
		\[
		\overline\Delta w(x)=t\Delta x-\lambda\Delta x\,t+Z\otimes x,
		\qquad Z=a-\lambda^{-1}b.
		\]
		
		Extend $w$ to $D:T(V)\to R$ by the first identity in
		\eqref{eq:as-derivation}. Then $\deg D=d$ and
		$\pi D=\delta_y\pi p_R$ since both sides agree on $V$
		and satisfy the same product rule.
		Since $c(z\otimes r)=\sigma(r)\otimes z$, induction on tensor
		length shows that $z\otimes r\mapsto D(r)$ is a morphism in $\YD{K}$.
		
		Put $D_2=D\otimes p_R+\sigma p_R\otimes D$.
		Let $u=r\otimes s$, $v=r'\otimes s'$ in
		$T(V)\underline{\otimes}T(V)$, with $s$ of group degree $h$.
		Then $uv=r(h\cdot r')\otimes ss'$ and $D(s)$ has group degree $gh$.
		Since $U$ centralizes $T(V)$, $\sigma(s)=\chi(h)^{-1}s$.
		Also $D(h\cdot r')=\chi(h)^{-1}h\cdot D(r')$. Thus
		\[
		\begin{aligned}
			D_2(uv)
			&=D(r(h\cdot r'))\otimes p_R(ss')+\sigma p_R(r(h\cdot r'))\otimes D(ss')\\
			&=D_2(u)(p_R\otimes p_R)(v)+(\sigma p_R\otimes\sigma p_R)(u)D_2(v).
		\end{aligned}
		\]
		By multiplicativity of $\Delta$, $F=\Delta D-D_2\Delta$ satisfies
		\[
		F(rs)=F(r)\Phi(s)+\Phi(\sigma r)F(s).
		\]
		
		For $a,b\in R$, $Za=\sigma(a)Z$ and
		$c(\sigma(b)\otimes Z)=Z\otimes b$, whence
		$\Phi(\sigma r)(Z\otimes1)=(Z\otimes1)\Phi(r)$.
		Since $\id\otimes Y$ is a derivation of $R\underline{\otimes}R$,
		the same product rule holds for
		\[
		G(r)=t\Phi(r)-\Phi(\sigma r)t+(Z\otimes1)(\id\otimes Y)\Phi(r).
		\]
		For $x\in V$, $F(x)=\overline\Delta w(x)=G(x)$. Hence $F=G$.
	\end{proof}

	\begin{lemma}\label{lem:as-derivation}
		In Lemma~\ref{lem:tensor-lift}, $Z=0$ and $D$ induces a
		$\sigma$-derivation $D:R\to R$ of degree $d$ with
		$\pi D=\delta_y\pi$, $D(z)=0$ and
		\[
		\Delta D(r)=(D\otimes\id+\sigma\otimes D)\Delta r+t\Delta r-\Delta(\sigma r)t\qquad(r\in R).
		\]
		The map $U\otimes R\to R$, $z\otimes r\mapsto D(r)$,
		is a morphism in $\YD{K}$.
	\end{lemma}
	
	\begin{proof}
		Put $I=\ker p_R$. If $D(I)\ne0$, choose $r\in I_n$ with
		$D(r)\ne0$ and $n$ minimal. Then $\Phi(r)=0$ and
		\[
		\overline\Delta r\in\sum_{j=1}^{n-1}\bigl(I_j\otimes T(V)_{n-j}+T(V)_j\otimes I_{n-j}\bigr).
		\]
		By \eqref{eq:as-derivation} and minimality of $n$,
		$\overline\Delta D(r)=0$, contrary to
		$\Pp(R)_{n+d}=0$ in \eqref{eq:as-line}.
		Thus $D$ descends to $R$ and $\pi D=\delta_y\pi$.
		In \eqref{eq:as-derivation} on $R$, $p_R$ and $\Phi$
		are replaced by $\id_R$ and $\Delta$, respectively.
		
		Since $D(z)\in(\ker\pi)_{2d}=zR_d$, write $D(z)=zr$,
		$r\in R_d$. As $z$ is primitive and $t\in R_+\otimes R_+$,
		only the last term in the coproduct formula at $z$ contributes
		in bidegree $(d,d)$. Hence
		\[
		dZ\otimes z=\Delta_{d,d}(zr)=z\otimes r+\sigma(r)\otimes z.
		\]
		Applying $\id\otimes\pi$, we obtain $z\otimes\pi(r)=0$.
		Thus $r\in\K z$ and $D(z)=0$ since $z^2=0$.
		It follows that $dZ\otimes z=0$, whence $Z=0$.
	\end{proof}
	
	\begin{lemma}\label{lem:as-antipode-order}
		Let $K$ be finite and $A$ a connected graded braided Hopf
		algebra in $\YD{K}$. If $\mathcal A=A\sharp\K[K]$ is affine,
		noetherian and PI with only finitely many one-dimensional
		modules up to isomorphism, then $S_A$ has finite order.
	\end{lemma}
	
	\begin{proof}
		By \cite[\S6.2, first paragraph]{BZ}, $\mathcal A$ is
		Artin--Schelter Gorenstein and $S_{\mathcal A}$ is bijective.
		By \cite[Proposition~4.6(d)]{BZ}, there exist $m\ge1$ and
		$a\in\mathcal A^\times$ such that
		$S_{\mathcal A}^{2m}(u)a=au$ for all $u\in\mathcal A$.
		
		Identify $A$ and $\K[K]$ with their images in $\mathcal A$.
		For $u\in A$ of group degree $h$, the bosonization formulas
		\cite[(1.17)]{AS} imply
		\[
		S_{\mathcal A}(u)=h^{-1}S_A(u),\qquad
		S_{\mathcal A}^2(u)=h^{-1}\cdot S_A^2(u).
		\]
		In particular, $S_{\mathcal A}^2(A_n)\subseteq A_n$.
		Write $a_0=\sum_{k\in K}c_k k\in\K[K]^\times$ for the
		degree-zero component of $a$ and fix $k$ with $c_k\ne0$.
		For $u\in A_n$, comparison of the $A_n k$-components of
		$S_{\mathcal A}^{2m}(u)a=au$ yields
		\[
		c_k S_{\mathcal A}^{2m}(u)=c_k(k\cdot u).
		\]
		Thus $S_{\mathcal A}^{2m}|_A=k\cdot(-)$ and
		$S_{\mathcal A}^{2m|K|}|_A=\id_A$.
		Since $S_A$ preserves group degrees and commutes with
		the $K$-action, $S_A^{2m|K|}=\id_A$.
	\end{proof}
	
	For $A\in\YD{K}$, write $A[U]$ for the $U$-isotypic component of $A$.
	
	\begin{lemma}\label{lem:as-ore}
		Let $D$ be as in Lemma~\ref{lem:as-derivation}.
		The braided Hopf algebra structure of $R$ extends to the
		Ore extension $H=R[X;\sigma,D]$ in $\YD{K}$ by
		\[
		\Delta X=X\otimes1+1\otimes X+t,\qquad \eps(X)=0,
		\]
		where $X$ has type $(g,\chi)$ and degree $d$.
		The map $\pi$ extends to a graded braided Hopf algebra
		epimorphism $H\twoheadrightarrow\langle B,y\rangle$ with
		$X\mapsto y$. Moreover,
		\[
		H_j=R_j\quad(j<d),\qquad H_d=R_d\oplus\K X,\qquad
		S_H^2|_{H_d[U]}=\id.
		\]
	\end{lemma}
	
	\begin{proof}
		Since $\K X\simeq U$ and $Xr-\sigma(r)X=[X,r]_c$,
		the Ore relations generate a homogeneous ideal in $\YD{K}$
		by Lemma~\ref{lem:as-derivation}. The map $X\mapsto t$
		is a morphism in $\YD{K}$. Using
		$c(r\otimes X)=X\otimes\sigma^{-1}(r)$, we obtain
		\[
		\begin{aligned}
			\Delta X\Delta r-\Delta(\sigma r)\Delta X
			&=(D\otimes\id+\sigma\otimes D)\Delta r+t\Delta r-\Delta(\sigma r)t\\
			&=\Delta D(r).
		\end{aligned}
		\]
		Thus $\Delta$ extends to an algebra map
		$H\to H\underline{\otimes}H$.
		Coassociativity at $X$ amounts to
		\[
		t\otimes1+(\Delta\otimes\id)t=1\otimes t+(\id\otimes\Delta)t.
		\]
		The equality holds in $B^{\otimes3}$ by coassociativity at $y$
		and hence in $R^{\otimes3}$, since all tensor factors have
		degree less than $d$. The counit identities follow from
		$t\in R_+\otimes R_+$. Thus $H$ is a connected graded braided
		bialgebra, hence a braided Hopf algebra.
		Since $\pi D=\delta_y\pi$ and $(\pi\otimes\pi)t=\overline\Delta y$,
		the assignment $X\mapsto y$ extends $\pi$ as claimed.
		The Ore basis implies $H_j=R_j$ for $j<d$ and $H_d=R_d\oplus\K X$.
		
		Put $\mathcal H=H\sharp\K[K]$ and fix a basis $\{r_i\}$ of $R$.
		Since $\sigma$ is invertible and $kX=\chi(k)Xk$ for $k\in K$,
		\[
		\mathcal H=\bigoplus_{i,k}r_i k\,\K[X]=\bigoplus_{i,k}\K[X]\,r_i k.
		\]
		Thus $\mathcal H$ is affine and noetherian.
		Left multiplication on the free right $\K[X]$-module $\mathcal H$
		embeds $\mathcal H$ in $M_{|K|\dim R}(\K[X])$, so $\mathcal H$ is PI.
		Since $gxg^{-1}=\lambda x$ for $x\in V$, $\lambda\ne1$ and
		$gXg^{-1}=-X$, every algebra map $\mathcal H\to\K$ vanishes
		on $V$ and $X$ and is determined by its restriction to $K$.
		As $\widehat K$ is finite, $S_H$ has finite order by
		Lemma~\ref{lem:as-antipode-order}.
		
		By \eqref{eq:as-twist}, $S_R^2|_{R_d[U]}=q^{-d}\chi(g)\id=\id$.
		Since $S_H(X)+X=-m_R(S_R\otimes\id)t\in R_d[U]$,
		\[
		(S_H^2-\id)H_d[U]\subseteq R_d[U]\subseteq\ker(S_H^2-\id).
		\]
		Hence $S_H^2|_{H_d[U]}=\id$ by semisimplicity of $S_H^2$
		in characteristic zero.
	\end{proof}
	
	\begin{proof}[Proof of Theorem~\ref{thm:as-generation}]
		\textup{(i)} Suppose that $R\ne\B(V)$ for some finite-dimensional
		pre-Nichols algebra $R$ of $V$. By Proposition~\ref{prop:reduction},
		Lemma~\ref{lem:as-line} and the change of field following
		\eqref{eq:as-twist}, we may assume that $\K=\mathbb C$,
		$V$ is simple in $\YD{K}$ and \eqref{eq:as-line} holds.
		
		For the class $0\ne e\in\mathcal E$ of \eqref{eq:as-extension},
		choose $h\in\mathcal E'$ as in Proposition~\ref{prop:as-product}.
		Let $y$ and $H$ be as in Lemmas~\ref{lem:as-shuffle}
		and~\ref{lem:as-ore}, respectively.
		Consider the maps
		\[
		\mathcal L_d(R)\longrightarrow\mathcal L_d(H)\longrightarrow\mathcal L_d(\langle B,y\rangle)=N_d
		\xrightarrow{\ \rho_d\ }i_*U.
		\]
		The first two maps are isomorphisms at every ordered partition
		other than $(d)$. At $(d)$ the maps are
		\[
		R_d\hookrightarrow R_d\oplus\K X\twoheadrightarrow B_d\oplus\K y\longrightarrow U,\qquad
		r+aX\longmapsto\pi(r)+ay\longmapsto az.
		\]
		
		Write $J,F,N$ for the $U$-multiplicity spaces of
		$\mathcal L_d(R),\mathcal L_d(H),N_d$, respectively,
		and put $\delta=i_*\K$. By Proposition~\ref{prop:localization}(i),
		the maps $\pi$ and $H\twoheadrightarrow\langle B,y\rangle$
		induce a commutative diagram with exact rows
		\[
		\begin{array}{ccccccccc}
			0&\longrightarrow&J&\longrightarrow&F&\longrightarrow&\delta&\longrightarrow&0\\
			&&\big\downarrow\rlap{$\scriptstyle\,v$}
			&&\big\downarrow\rlap{$\scriptstyle\,w$}
			&&\big\Vert\\
			0&\longrightarrow&P&\longrightarrow&N&\longrightarrow&\delta&\longrightarrow&0
		\end{array}
		\]
		The sequence $0\to\delta\to J\xrightarrow{v}P\to0$ represents
		$e$ and the bottom row represents $h$.
		
		Since $M_N=\id_N$ by Proposition~\ref{prop:vertex-rotation},
		$wM_F=w$, whence $\operatorname{im}(M_F-\id_F)\subseteq
		\ker w=\ker v=\delta$. By Proposition~\ref{prop:as-rotation}
		and Lemma~\ref{lem:as-ore}, $(M_F)_{(d)}$ is induced by
		$S_H^2|_{H_d[U]}=\id$.
		Since $\delta$ is simple and $\delta_{(d)}=\K$, exactness of
		evaluation at $(d)$ implies $M_F=\id_F$.
		
		By Lemma~\ref{lem:gluing}, the diagram extends over $T$.
		Let $\xi:\delta_T\to J_T[1]$ be the connecting morphism of
		the top row over $T$. By naturality, $h_T=v_T[1]\circ\xi$.
		The triangle
		$\delta_T\to J_T\xrightarrow{v_T}P_T\xrightarrow{e_T}\delta_T[1]$
		implies $e_T\circ v_T=0$. Hence
		\[
		e_T[1]\circ h_T=(e_T\circ v_T)[1]\circ\xi=0,
		\]
		contrary to \eqref{eq:as-product}.
		
		\textup{(ii)} Let $H$ be a finite-dimensional pointed Hopf algebra,
		$G=\G(H)$, $\R$ its diagram and $W=\R_1$.
		Since $\Pp(\R)=W$ \cite[\S1.7]{AS}, $\R^\vee$ is a pre-Nichols
		algebra of $W^\vee$ by Remark~\ref{rem:duality}.
		By \textup{(i)}, $\R^\vee=\B(W^\vee)$, whence $\R=\B(W)$.
		Thus $\gr H\simeq\B(W)\sharp\K[G]$ is generated in degrees
		zero and one, so $H_n=H_{n-1}+(H_1)^n$ for $n\ge1$.
		By induction, $H=\langle H_1\rangle$. The assertion follows from
		$H_1=\K[G]+\sum_{g,h\in G}\Pp_{g,h}(H)$
		\cite[Proposition~2]{TaftWilson}.
	\end{proof}

	\section*{Declaration of AI use}
	
	Much of this paper is based on its first version,
	\emph{Finite-dimensional pre-Nichols algebras over finite groups}
	(arXiv:2612.22198v1). AI tools were used in the investigation of
	infinite-dimensional Hopf algebras that led to that work, and
	for literature searches, language editing and checking proofs.
	
	On the basis of the algebraic reductions in that work, AI suggested
	the use of perverse sheaves and proposed the argument in
	Sections~\ref{sec:as-rotation}--\ref{sec:as-end} for the
	general case of the Andruskiewitsch--Schneider conjecture.
	AI also assisted in drafting these sections.
	
	In revising the manuscript, the author has used AI to look for
	errors in the proofs and to check the references. The author has
	so far found no substantive errors in the revised version.

	\raggedbottom
	

\begin{thebibliography}{99}
		
		\bibitem{AAGMV}
		N.~Andruskiewitsch, I.~Angiono, A.~Garc\'ia Iglesias, A.~Masuoka and C.~Vay,
		\emph{Lifting via cocycle deformation},
		J. Pure Appl. Algebra \textbf{218} (2014), 684--703.
		DOI~\href{https://doi.org/10.1016/j.jpaa.2013.08.008}{\nolinkurl{10.1016/j.jpaa.2013.08.008}}.
		\href{https://arxiv.org/abs/1212.5279}{arXiv:1212.5279}.
		
		\bibitem{AAH}
		N.~Andruskiewitsch, I.~Angiono and I.~Heckenberger,
		\emph{Liftings of Jordan and super Jordan planes},
		Proc. Edinb. Math. Soc. \textbf{61} (2018), 661--672.
		DOI~\href{https://doi.org/10.1017/S0013091517000402}{\nolinkurl{10.1017/S0013091517000402}}.
		\href{https://arxiv.org/abs/1512.09271v2}{arXiv:1512.09271v2}.
		
		\bibitem{AG}
		N.~Andruskiewitsch and M.~Gra\~na,
		\emph{From racks to pointed Hopf algebras},
		Adv. Math. \textbf{178} (2003), 177--243.
		DOI~\href{https://doi.org/10.1016/S0001-8708(02)00071-3}{\nolinkurl{10.1016/S0001-8708(02)00071-3}}.
		
		\bibitem{AHV}
		N.~Andruskiewitsch, I.~Heckenberger and L.~Vendramin,
		\emph{Pointed Hopf algebras of odd dimension and Nichols algebras over solvable groups},
		\href{https://arxiv.org/abs/2411.02304v1}{arXiv:2411.02304v1}, 2024.
		arXiv DOI~\href{https://doi.org/10.48550/arXiv.2411.02304}{\nolinkurl{10.48550/arXiv.2411.02304}}.
		
		\bibitem{AS98}
		N.~Andruskiewitsch and H.-J.~Schneider,
		\emph{Lifting of quantum linear spaces and pointed Hopf algebras of order $p^3$},
		J. Algebra \textbf{209} (1998), 658--691.
		DOI~\href{https://doi.org/10.1006/jabr.1998.7643}{\nolinkurl{10.1006/jabr.1998.7643}}.
		\href{https://arxiv.org/abs/math/9803058}{arXiv:math/9803058}.
		
		\bibitem{AS}
		N.~Andruskiewitsch and H.-J.~Schneider,
		\emph{Pointed Hopf algebras},
		in \emph{New Directions in Hopf Algebras}, Math. Sci. Res. Inst. Publ.,
		vol.~43, Cambridge Univ. Press, Cambridge, 2002, pp.~1--68.
		DOI~\href{https://doi.org/10.1017/9781009701396.002}{\nolinkurl{10.1017/9781009701396.002}}.
		\href{https://arxiv.org/abs/math/0110136}{arXiv:math/0110136}.
		
		\bibitem{ASclass}
		N.~Andruskiewitsch and H.-J.~Schneider,
		\emph{On the classification of finite-dimensional pointed Hopf algebras},
		Ann. of Math. (2) \textbf{171} (2010), 375--417.
		DOI~\href{https://doi.org/10.4007/annals.2010.171.375}{\nolinkurl{10.4007/annals.2010.171.375}}.
		
		\bibitem{Ang}
		I.~Angiono,
		\emph{On Nichols algebras of diagonal type},
		J. Reine Angew. Math. \textbf{683} (2013), 189--251.
		DOI~\href{https://doi.org/10.1515/crelle-2011-0008}{\nolinkurl{10.1515/crelle-2011-0008}}.
		Theorem numbers are those of \href{https://arxiv.org/abs/1104.0268v4}{arXiv:1104.0268v4}.
		
		\bibitem{ALS}
		I.~Angiono, S.~Lentner and G.~Sanmarco,
		\emph{Pointed Hopf algebras over nonabelian groups with nonsimple standard braidings},
		Proc. Lond. Math. Soc. (3) \textbf{127} (2023), 1185--1245.
		DOI~\href{https://doi.org/10.1112/plms.12559}{\nolinkurl{10.1112/plms.12559}}.
		\href{https://arxiv.org/abs/2206.10726}{arXiv:2206.10726}.
		
		\bibitem{BBD}
		A.~A.~Beilinson, J.~Bernstein and P.~Deligne,
		\emph{Faisceaux pervers},
		in \emph{Analyse et topologie sur les espaces singuliers, I},
		Ast\'erisque \textbf{100} (1982), 5--171.
		2018 edition with O.~Gabber, DOI~\href{https://doi.org/10.24033/ast.1042}{\nolinkurl{10.24033/ast.1042}}.
		
		\bibitem{BT}
		R.~Bott and L.~W.~Tu, \emph{Differential Forms in Algebraic Topology},
		Graduate Texts in Mathematics, vol.~82, Springer, New York, 1982.
		DOI~\href{https://doi.org/10.1007/978-1-4757-3951-0}{\nolinkurl{10.1007/978-1-4757-3951-0}}.
		
		\bibitem{BOZZ}
		K.~A.~Brown, S.~O'Hagan, J.~J.~Zhang and G.~Zhuang,
		\emph{Connected Hopf algebras and iterated Ore extensions},
		J. Pure Appl. Algebra \textbf{219} (2015), 2405--2433.
		DOI~\href{https://doi.org/10.1016/j.jpaa.2014.09.007}{\nolinkurl{10.1016/j.jpaa.2014.09.007}}.
		Numbering as in \href{https://arxiv.org/abs/1308.1998v2}{arXiv:1308.1998v2}.
		
		\bibitem{BZ}
		K.~A.~Brown and J.~J.~Zhang,
		\emph{Dualising complexes and twisted Hochschild (co)homology for
			noetherian Hopf algebras},
		J. Algebra \textbf{320} (2008), 1814--1850.
		DOI~\href{https://doi.org/10.1016/j.jalgebra.2007.03.050}{\nolinkurl{10.1016/j.jalgebra.2007.03.050}}.
		Numbering as in \href{https://arxiv.org/abs/math/0603732v2}{arXiv:math/0603732v2}.
		
		\bibitem{dCM}
		M.~A.~A.~de Cataldo and L.~Migliorini,
		\emph{The decomposition theorem, perverse sheaves and the topology of
			algebraic maps},
		Bull. Amer. Math. Soc. (N.S.) \textbf{46} (2009), 535--633.
		DOI~\href{https://doi.org/10.1090/S0273-0979-09-01260-9}{\nolinkurl{10.1090/S0273-0979-09-01260-9}}.
		\href{https://arxiv.org/abs/0712.0349v2}{arXiv:0712.0349v2}.
		
		\bibitem{EGNO}
		P.~Etingof, S.~Gelaki, D.~Nikshych and V.~Ostrik,
		\emph{Tensor Categories},
		Math. Surveys Monogr., vol.~205, Amer. Math. Soc., Providence, RI, 2015.
		DOI~\href{https://doi.org/10.1090/surv/205}{\nolinkurl{10.1090/surv/205}}.
		\href{https://math.mit.edu/~etingof/egnobookfinal.pdf}{Author version}.
		
		\bibitem{GGI}
		G.~A.~Garc\'ia and A.~Garc\'ia Iglesias,
		\emph{Finite-dimensional pointed Hopf algebras over $\mathbb S_4$},
		Israel J. Math. \textbf{183} (2011), 417--444.
		DOI~\href{https://doi.org/10.1007/s11856-011-0055-z}{\nolinkurl{10.1007/s11856-011-0055-z}}.
		
		\bibitem{GV}
		A.~Garc\'ia Iglesias and C.~Vay,
		\emph{Finite-dimensional pointed or copointed Hopf algebras over affine racks},
		J. Algebra \textbf{397} (2014), 379--406.
		DOI~\href{https://doi.org/10.1016/j.jalgebra.2013.09.009}{\nolinkurl{10.1016/j.jalgebra.2013.09.009}}.
		
		\bibitem{Grana}
		M.~Gra\~na, \emph{A freeness theorem for Nichols algebras},
		J. Algebra \textbf{231} (2000), 235--257.
		DOI~\href{https://doi.org/10.1006/jabr.2000.8363}{\nolinkurl{10.1006/jabr.2000.8363}}.
		
		
		\bibitem{HeckARS}
		I.~Heckenberger,
		\emph{Classification of arithmetic root systems},
		Adv. Math. \textbf{220} (2009), 59--124.
		DOI~\href{https://doi.org/10.1016/j.aim.2008.08.005}{\nolinkurl{10.1016/j.aim.2008.08.005}}.
		
		\bibitem{HLV}
		I.~Heckenberger, A.~Lochmann and L.~Vendramin,
		\emph{Braided racks, Hurwitz actions and Nichols algebras with many cubic relations},
		Transform. Groups \textbf{17} (2012), 157--194.
		DOI~\href{https://doi.org/10.1007/s00031-012-9176-7}{\nolinkurl{10.1007/s00031-012-9176-7}}.
		Numbering as in \href{https://arxiv.org/abs/1103.4526v2}{arXiv:1103.4526v2}.
		
		\bibitem{HSroots}
		I.~Heckenberger and H.-J.~Schneider,
		\emph{Root systems and Weyl groupoids for Nichols algebras},
		Proc. Lond. Math. Soc. (3) \textbf{101} (2010), 623--654.
		DOI~\href{https://doi.org/10.1112/plms/pdq001}{\nolinkurl{10.1112/plms/pdq001}}.
		Numbering as in \href{https://arxiv.org/abs/0807.0691}{arXiv:0807.0691}.
		
		\bibitem{HS}
		I.~Heckenberger and H.-J.~Schneider,
		\emph{Hopf Algebras and Root Systems},
		Math. Surveys Monogr., vol.~247, Amer. Math. Soc., 2020.
		DOI~\href{https://doi.org/10.1090/surv/247}{\nolinkurl{10.1090/surv/247}}.
		
		\bibitem{HV}
		I.~Heckenberger and L.~Vendramin,
		\emph{A classification of Nichols algebras of semisimple Yetter--Drinfeld modules over non-abelian groups},
		J. Eur. Math. Soc. \textbf{19} (2017), 299--356.
		DOI~\href{https://doi.org/10.4171/JEMS/667}{\nolinkurl{10.4171/JEMS/667}}.
		
		\bibitem{HVtwo}
		I.~Heckenberger and L.~Vendramin,
		\emph{The classification of Nichols algebras over groups with finite root system of rank two},
		J. Eur. Math. Soc. \textbf{19} (2017), 1977--2017.
		DOI~\href{https://doi.org/10.4171/JEMS/711}{\nolinkurl{10.4171/JEMS/711}}.
		Numbering as in \href{https://arxiv.org/abs/1311.2881v2}{arXiv:1311.2881v2}.
		
		\bibitem{KS}
		M.~Kapranov and V.~Schechtman,
		\emph{Shuffle algebras and perverse sheaves},
		Pure Appl. Math. Q. \textbf{16} (2020), 573--657.
		DOI~\href{https://doi.org/10.4310/PAMQ.2020.v16.n3.a9}{\nolinkurl{10.4310/PAMQ.2020.v16.n3.a9}}.
		Numbering as in \href{https://arxiv.org/abs/1904.09325v2}{arXiv:1904.09325v2}.
		
		\bibitem{MB}
		M.~Kapranov and V.~Schechtman,
		\emph{Parabolic induction and perverse sheaves on
			$W\backslash\mathfrak h$},
		Adv. Math. \textbf{398} (2022), Art.~108200.
		DOI~\href{https://doi.org/10.1016/j.aim.2022.108200}{\nolinkurl{10.1016/j.aim.2022.108200}}.
		Numbering as in \href{https://arxiv.org/abs/2006.04285v2}{arXiv:2006.04285v2}.
		
		\bibitem{PROB}
		M.~Kapranov and V.~Schechtman,
		\emph{PROBs and perverse sheaves I. Symmetric products},
		Selecta Math. (N.S.) \textbf{31} (2025), Art.~23.
		DOI~\href{https://doi.org/10.1007/s00029-025-01016-x}{\nolinkurl{10.1007/s00029-025-01016-x}}.
		Numbering as in \href{https://arxiv.org/abs/2102.13321v1}{arXiv:2102.13321v1}.
		
		\bibitem{Kharchenko}
		V.~K.~Kharchenko,
		\emph{A quantum analog of the Poincar\'e--Birkhoff--Witt theorem},
		Algebra Logic \textbf{38} (1999), 259--276.
		DOI~\href{https://doi.org/10.1007/BF02671731}{\nolinkurl{10.1007/BF02671731}}.
		
		\bibitem{Masuoka}
		A.~Masuoka,
		\emph{Construction of quantized enveloping algebras by cocycle deformation},
		Arab. J. Sci. Eng. Sect. C \textbf{33} (2008), 387--406.
		\href{https://arxiv.org/abs/0804.2517}{arXiv:0804.2517}.
		arXiv DOI~\href{https://doi.org/10.48550/arXiv.0804.2517}{\nolinkurl{10.48550/arXiv.0804.2517}}.
		
		\bibitem{MS}
		A.~Milinski and H.-J.~Schneider,
		\emph{Pointed indecomposable Hopf algebras over Coxeter groups},
		Contemp. Math. \textbf{267} (2000), 215--236.
		DOI~\href{https://doi.org/10.1090/conm/267/04272}{\nolinkurl{10.1090/conm/267/04272}}.
		
		\bibitem{MilnorMoore}
		J.~W.~Milnor and J.~C.~Moore,
		\emph{On the structure of Hopf algebras},
		Ann. of Math. (2) \textbf{81} (1965), 211--264.
		DOI~\href{https://doi.org/10.2307/1970615}{\nolinkurl{10.2307/1970615}}.
		
		\bibitem{Muger}
		M.~M\"uger,
		\emph{On the structure of modular categories},
		Proc. Lond. Math. Soc. (3) \textbf{87} (2003), 291--308.
		DOI~\href{https://doi.org/10.1112/S0024611503014187}{\nolinkurl{10.1112/S0024611503014187}}.
		
		\bibitem{NNW}
		D. Naidu, D. Nikshych and S. Witherspoon,
		\emph{Fusion subcategories of representation categories
			of twisted quantum doubles of finite groups},
		Int. Math. Res. Not. \textbf{2009} (2009), 4183--4219.
		DOI~\href{https://doi.org/10.1093/imrn/rnp084}{\nolinkurl{10.1093/imrn/rnp084}}.
		
		\bibitem{Nichols}
		W.~D.~Nichols,
		\emph{Bialgebras of type one},
		Comm. Algebra \textbf{6} (1978), 1521--1552.
		DOI~\href{https://doi.org/10.1080/00927877808822306}{\nolinkurl{10.1080/00927877808822306}}.
		
		\bibitem{NZ}
		W.~D.~Nichols and M.~B.~Zoeller,
		\emph{A Hopf algebra freeness theorem},
		Amer. J. Math. \textbf{111} (1989), 381--385.
		DOI~\href{https://doi.org/10.2307/2374514}{\nolinkurl{10.2307/2374514}}.
		
		\bibitem{Ostrik}
		V.~Ostrik,
		\emph{Module categories, weak Hopf algebras and modular invariants},
		Transform. Groups \textbf{8} (2003), 177--206.
		DOI~\href{https://doi.org/10.1007/s00031-003-0515-6}{\nolinkurl{10.1007/s00031-003-0515-6}}.
		\href{https://arxiv.org/abs/math/0111139}{arXiv:math/0111139}.
		
		\bibitem{Rosso}
		M.~Rosso,
		\emph{Quantum groups and quantum shuffles},
		Invent. Math. \textbf{133} (1998), 399--416.
		DOI~\href{https://doi.org/10.1007/s002220050249}{\nolinkurl{10.1007/s002220050249}}.
		
		\bibitem{Scharfschwerdt}
		B. Scharfschwerdt,
		\emph{The Nichols Zoeller theorem for Hopf algebras
			in the category of Yetter Drinfeld modules},
		Comm. Algebra \textbf{29} (2001), 2481--2487.
		DOI~\href{https://doi.org/10.1081/AGB-100002402}{\nolinkurl{10.1081/AGB-100002402}}.
		
		\bibitem{Schauenburg}
		P.~Schauenburg,
		\emph{A characterization of the Borel-like subalgebras of quantum enveloping algebras},
		Comm. Algebra \textbf{24} (1996), 2811--2823.
		DOI~\href{https://doi.org/10.1080/00927879608825714}{\nolinkurl{10.1080/00927879608825714}}.
		
		\bibitem{Sch}
		C.~Schnell,
		\emph{An overview of Morihiko Saito's theory of mixed Hodge modules},
		in \emph{Representation Theory, Automorphic Forms \& Complex Geometry,
			A Tribute to Wilfried Schmid}, International Press, 2020, pp.~27--80.
		Numbering as in \href{https://arxiv.org/abs/1405.3096v1}{arXiv:1405.3096v1}.
		arXiv DOI~\href{https://doi.org/10.48550/arXiv.1405.3096}{\nolinkurl{10.48550/arXiv.1405.3096}}.
		
		\bibitem{TaftWilson}
		E.~J.~Taft and R.~L.~Wilson,
		\emph{On antipodes in pointed Hopf algebras},
		J. Algebra \textbf{29} (1974), 27--32.
		DOI~\href{https://doi.org/10.1016/0021-8693(74)90107-0}{\nolinkurl{10.1016/0021-8693(74)90107-0}}.
		
		\bibitem{Witherspoon}
		S.~J.~Witherspoon,
		\emph{The representation ring of the quantum double of a finite group},
		J. Algebra \textbf{179} (1996), 305--329.
		DOI~\href{https://doi.org/10.1006/jabr.1996.0014}{\nolinkurl{10.1006/jabr.1996.0014}}.
		
		\bibitem{Wolf}
		K.~Wolf, \emph{Yetter--Drinfeld modules over Nichols systems and their reflections},
		Ph.D. thesis, Philipps-Universit\"at Marburg, 2022.
		DOI~\href{https://doi.org/10.17192/z2022.0119}{\nolinkurl{10.17192/z2022.0119}}.
		\href{https://open.uni-marburg.de/server/api/core/bitstreams/1b0c0f81-201d-47cc-a6f5-fa4fcc9f013d/content}{Full text}.
		
		
		
		\bibitem{Xiong}
		R.~Xiong,
		\emph{Pre-Nichols algebras and generation of pointed Hopf algebras
			in positive characteristic},
		2026. \href{https://arxiv.org/abs/2610.25242v1}{arXiv:2610.25242v1}.
		arXiv DOI~\href{https://doi.org/10.48550/arXiv.2610.25242}{\nolinkurl{10.48550/arXiv.2610.25242}}.
		
		\bibitem{XiongFinite}
		R.~Xiong,
		\emph{Finite-dimensional pre-Nichols algebras over finite groups},
		2026. \href{https://arxiv.org/abs/2612.22198}{arXiv:2612.22198}.
		
		\bibitem{Yetter}
		D.~N.~Yetter,
		\emph{Quantum groups and representations of monoidal categories},
		Math. Proc. Cambridge Philos. Soc. \textbf{108} (1990), 261--290.
		DOI~\href{https://doi.org/10.1017/S0305004100069139}{\nolinkurl{10.1017/S0305004100069139}}.
	\end{thebibliography}
\end{document}